\documentclass[12pt]{article}
\ifdefined\pdfminorversion\pdfminorversion=7\fi
\ifdefined\pdfsuppresswarningpagegroup\pdfsuppresswarningpagegroup=1\fi
\usepackage[T1]{fontenc}
\usepackage[utf8]{inputenc}
\usepackage{lmodern}
\usepackage{amsmath,amssymb,amsthm,mathtools,bm}
\usepackage{aliascnt,array,booktabs,enumitem,graphicx,microtype,xcolor,xurl}
\usepackage{setspace}
\usepackage[round,authoryear]{natbib}
\usepackage[bookmarksdepth=2,colorlinks=true,allcolors=black,linkcolor=blue,citecolor=blue]{hyperref}
\usepackage[capitalize,noabbrev]{cleveref}
\crefdefaultlabelformat{#2\textcolor{blue}{#1}#3}
\newcommand{\MainCref}[1]{\Cref{#1}}
\newcommand{\MainEqref}[1]{equation~\eqref{#1}}
\newcommand{\SuppCref}[1]{\Cref{#1}}
\newcommand{\SuppEqref}[1]{equation~\eqref{#1}}
\theoremstyle{plain}
\newtheorem{theorem}{Theorem}[section]
\newaliascnt{proposition}{theorem}
\newtheorem{proposition}[proposition]{Proposition}
\aliascntresetthe{proposition}
\newaliascnt{lemma}{theorem}
\newtheorem{lemma}[lemma]{Lemma}
\aliascntresetthe{lemma}
\newaliascnt{corollary}{theorem}
\newtheorem{corollary}[corollary]{Corollary}
\aliascntresetthe{corollary}
\theoremstyle{definition}
\newaliascnt{definition}{theorem}

\aliascntresetthe{definition}
\newaliascnt{assumption}{theorem}
\newtheorem{assumption}[assumption]{Assumption}
\aliascntresetthe{assumption}
\theoremstyle{definition}
\newaliascnt{remark}{theorem}
\newtheorem{remark}[remark]{Remark}
\aliascntresetthe{remark}
\numberwithin{equation}{section}

\crefname{theorem}{Theorem}{Theorems}
\Crefname{theorem}{Theorem}{Theorems}
\crefname{proposition}{Proposition}{Propositions}
\Crefname{proposition}{Proposition}{Propositions}
\crefname{lemma}{Lemma}{Lemmas}
\Crefname{lemma}{Lemma}{Lemmas}
\crefname{corollary}{Corollary}{Corollaries}
\Crefname{corollary}{Corollary}{Corollaries}
\crefname{assumption}{Assumption}{Assumptions}
\Crefname{assumption}{Assumption}{Assumptions}
\crefname{definition}{Definition}{Definitions}
\Crefname{definition}{Definition}{Definitions}
\crefname{remark}{Remark}{Remarks}
\Crefname{remark}{Remark}{Remarks}

\newcommand{\E}{\mathbb{E}}
\newcommand{\argmin}{\operatorname*{arg\,min}}
\newcommand{\Cov}{\operatorname{Cov}}
\newcommand{\Var}{\operatorname{Var}}

\newcommand{\cS}{\mathcal{S}}

\newcommand{\veps}{\varepsilon}
\newcommand{\btheta}{\bm{\theta}}
\newcommand{\bB}{\bm{B}}
\newcommand{\bA}{\bm{A}}
\newcommand{\bD}{\bm{D}}

\newcommand{\fall}[2]{\left(#1\right)_{#2}}
\newcommand{\norm}[1]{\left\lVert#1\right\rVert}
\newcommand{\oinf}[1]{\left\lVert#1\right\rVert_{\infty,\mathrm{op}}}
\newcommand{\mnorm}[1]{\left\lVert#1\right\rVert_{\max}}

\allowdisplaybreaks
\title{\bfseries Covariance Estimation in Spatial Functional Data: From Sparse to Dense Sampling}
\author{Qirui Hu\textsuperscript{1,2} \and Holger Dette\textsuperscript{2}}
\date{}
\begin{document}
\maketitle
\footnotetext[1]{School of Statistics and Data Science, Shanghai University of Finance and Economics}
\footnotetext[2]{Department of Mathematics, Ruhr University Bochum}
\begingroup
\renewcommand{\thefootnote}{}
\footnotetext[0]{Email: \texttt{huqirui@mail.sufe.edu.cn}\qquad \texttt{holger.dette@rub.de}}
\endgroup
\begin{abstract}
Covariance estimation for spatial functional data depends on both the number of measurements within each curve and the information supplied by spatial replication. We investigate this interaction under irregular temporal sampling and a general spatial sampling framework that accommodates increasing-domain asymptotics with or without spatial infill. We construct spline-based and kernel-based estimators of the covariance within individual curves (within-site covariance) and the covariance between curves separated by a given spatial lag (cross-site covariance), allowing the latter to vary over the spatial domain. We establish uniform convergence rates for all  estimators. These rates distinguish variability arising from temporal sampling from variability due to spatial replication.
We characterize sparse-to-dense temporal phase transitions in the leading terms of these rates and investigate  how these transitions are affected by spatial dependence, spatial sampling density, and the extent to which pairs of different curves  share the same spatial locations.
In particular, for expanding domains of comparable volume, spatial infill can reduce the contribution of temporal sampling to the estimation error even when the effective number of spatial replicates remains of the same order.
For independent curves, the bounds  for  within-site covariance estimation recover the classical rates up to logarithmic factors. Our theory accommodates different forms of spatial dependence and explicitly accounts for the effect of estimating the mean. Simulations illustrate the interaction between spatial and temporal sampling. Applications to environmental data highlight the effects of unequal numbers of observations per site and the choice of the mean used for centering.
\end{abstract}

\clearpage
\setstretch{1.1}
\setlength{\abovedisplayskip}{0pt}
\setlength{\abovedisplayshortskip}{0pt}

\section{Introduction}\label{sec:intro}
Covariance functions describe the second-order dependence structure
within individual curves and between curves observed at different
spatial locations. Their estimation is central to functional principal component analysis, prediction, and the comparison of spatially varying trajectories. In environmental monitoring, temperature, pollution, and water-quality curves are often measured at irregular times across a spatial network. More measurements within each curve provide more time pairs, while additional sites provide more curves. These two forms of replication need not improve the accuracy  of covariance estimation at the same rate when nearby curves are dependent.

For independent functional observations, \citet{YaoMullerWang2005} developed methods for sparse longitudinal data, and \citet{HallMullerWang2006} studied how the sampling plan affects functional principal component estimation.
For covariance estimation, the uniform convergence rates exhibit
a phase transition from a sparse sampling regime, in which both
the number of curves and the number of observations per curve
determine the rate, to a dense sampling regime, in which the
rate is governed by the number of curves
\citep{LiHsing2010,ZhangWang2016}. Related transitions arise in mean estimation and simultaneous inference \citep{CaiYuan2011,CaiHu2025mean}. Sup-norm and non-asymptotic analyses further distinguish the effects of the observation design and loss criterion \citep{BergerHermannHolzmann2025,GuoLiQiaoWang2025,bergerholzmann2026}.

For functional time series, linear-process and weak-dependence methods provide tools for dependent curves \citep{Bosq2000,HoermannKokoszka2010}. Related work addresses frequency-domain analysis and mean inference \citep{PanaretosTavakoli2013,ChenSong2015,hu2024statistical}, structural breaks and relevant hypotheses for discretely observed curves \citep{CaiHu2024FTSBreaks,CaiHu2025RelevantFTS}, and simultaneous inference for the long-run covariance of densely observed curves \citep{CaiHu2026LongRunCov}. Locally stationary functional processes allow second-order structure to vary over rescaled time \citep{vanDelftEichler2018,vandelftdette2024,DetteWu2026}.

In a regularly spaced time series, each curve has at most one successor at a given lag. On a spatial network, the number of partners near a given displacement can vary considerably across sites.
 Existing methods include functional kriging and spatial principal components \citep{DelicadoGiraldoComasMateu2010,GiraldoDelicadoMateu2011,GromenkoEtAl2012,MartinezHernandezGenton2020,KuenzerHoermannKokoszka2021}; see also \citet{KonerStaicu2023}.

\citet{DetteHu2026mean} studied mean estimation and sparse-to-dense transitions for spatial functional data. For covariance estimation, \citet{HsingBrownThelen2016} investigated local intrinsic stationarity under dense fixed-domain sampling, and \citet{LahiriMcElroyWeinberg2025} considered local covariance for scalar spatial processes. \citet{ZhangLi2022}  obtained sparse-to-dense \(L^2\) rates for tensor-spline covariance estimators under stationarity, isotropy and point-process sampling. In contrast to this work, we  derive uniform convergence rates for the within-site covariance and for the covariance between curves separated by a fixed lag vector. The latter may depend on the direction of the lag and on the location of the first site. Our bounds are uniform over the two time arguments and, for the spatial-spline estimator, also over the rescaled location of the first site.

Covariance estimation uses products of observations rather than individual measurements. Different products may share an observation or a curve and are therefore generally dependent, even when the curves are independent. For the estimation of the covariance between curves separated by a given spatial lag (cross-site covariance), individual sites
may occur in a large number of different pairs.   Consequently, the total number of spatial pairs alone does not adequately describe the amount of information available  for estimation.

To illustrate how temporal sampling affects covariance
estimation, consider
 $m_n$ independent curves with a common covariance function of temporal smoothness $q$. Suppose the numbers of observations per curve are comparable, with average $\bar N_n$, and each curve is observed at least twice. With the true mean used for centering, the leading terms in our uniform error bound for the tensor-product spline estimator are, up to logarithmic factors,
$ \left(m_n\bar N_n^2\right)^{-q/(2q+2)} + m_n^{-1/2}.$
The first term reflects the limited number of observed time pairs. The second reflects variation between curves and remains even if entire curves are observed. The terms have the same polynomial order when $\bar N_n\asymp m_n^{1/(2q)}$.

To study how spatial dependence affects this transition,
we use tensor-product splines to estimate both the covariance
within individual curves (within-site covariance) and the
covariance between curves separated by a given spatial lag
(cross-site covariance).
When the  covariance varies with location, we combine the time splines with a spatial kernel to estimate it at a fixed  point or with spatial splines to estimate it throughout the region. For all four estimators, our uniform bounds separate approximation error from sampling variation. Under a suitable concentration condition on quadratic
forms, spatial dependence reduces the effective number
of curves governing the curve-level variance term,
whereas the variance terms arising from temporal sampling
do not involve a spatial dependence factor.

Consequently, spatial infill can improve covariance estimation in the sparse temporal regime by increasing the number of observed time pairs, even when the effective number
of spatial curves increases only marginally. In particular,
increasing spatial sampling density can shift the temporal
phase-transition boundary towards smaller numbers of observations
per curve. For cross-site covariance estimation, this boundary
additionally depends on the distribution of spatial pairs across
sites and, in the locally stationary setting, on the extent of
spatial localization. We obtain complementary bounds for fields
admitting local approximations and for independent curves under
marginal tail conditions. In each case, we also quantify the effect
of estimating the mean.

The rest of the paper is organized as follows. Section~\ref{sec:problem} introduces the statistical framework and covariance estimators, and Section~\ref{sec:theory} gives their uniform rates and sampling transitions. Sections~\ref{sec:simulation} and~\ref{sec:applications} present simulations and applications. Proofs and additional numerical results are collected in the supplementary material.

\section{Statistical framework and methodology}\label{sec:problem}

The random fields, spatial sites, observation counts,
time designs, mean and covariance functions, and noise
scales may depend on $n$. We suppress this dependence
in the notation whenever there is no ambiguity. All
constants in the moment, localization and smoothness
conditions below are uniform in $n$.

Let
$\cS_n=\prod_{r=1}^d\left[0,L_{r,n}\right]$,
$V_n=|\cS_n|$, and $L_n=V_n^{1/d}$.  At $m_n$ deterministic spatial sites $S_i\in\cS_n$, $1\le i\le m_n$, and  time points $T_{ij}\in\left[0,1\right]$, we observe
\begin{equation}\label{eq:observation}
Y_{ij}=m\left(S_i,T_{ij}\right)+X\left(S_i,T_{ij}\right)
      +\sigma\left(S_i,T_{ij}\right)\veps_{ij},
\qquad 1\le j\le N_i.
\end{equation}
Here, $m$ denotes the mean function, $X$ is a jointly
measurable centered latent random field, and $\sigma$
is a deterministic scale function allowing for heteroskedastic measurement errors. For $s=(s_1, \ldots ,s_d)^\top$ we define the rescaled spatial coordinate
\begin{align*}
U\left(s\right)=\left(s_1/L_{1,n},\ldots,s_d/L_{d,n}\right)^\top,
\qquad U_i=U\left(S_i\right)\in\left[0,1\right]^d
\end{align*}

and  distinguish three settings for the second-order
structure of the latent field $X$.
\begin{description}
\item[(C1)] {\it Spatially homogeneous within-site covariance}:
There exists a covariance function
$G:[0,1]^2\to\mathbb R$ such that for all $s\in\mathcal S_n$ and $t,t'\in[0,1]$: $
\operatorname{Cov}\{X(s,t),X(s,t')\}
=G(t,t')$.
\item[(C2)] {\it Second-order spatial stationarity}:
There exists a covariance  function $C$ such that
$
\operatorname{Cov}\{X(s,t),X(s+h,t')\}
=C(h,t,t')
$
for all $s,h\in\mathbb R^d$ with
$s,s+h\in\mathcal S_n$, $t,t'\in[0,1]$.
\item[(C3)]{\it   Local second-order spatial stationarity}:
For a fixed lag $h_0\in\mathbb R^d$, let $\mathcal H_0$ be a fixed neighborhood of $h_0$. There exists a function $C_{\mathrm{loc}}$ on $[0,1]^d\times\mathcal H_0\times[0,1]^2$ such that
$$
\operatorname{Cov}\{X(s,t),X(s+h,t')\}
=
C_{\mathrm{loc}}\{U(s),h,t,t'\}
+O(L_n^{-1}),
$$
uniformly over $t,t'\in[0,1]$, lags $h\in\mathcal H_0$, and spatial locations $s$
such that $s,s+h\in\mathcal S_n$.
\end{description}

Condition (C1) requires only that the covariance
structure of individual curves is invariant with respect
to their spatial location. No stationarity assumption is imposed on the covariance between curves observed at different spatial locations.
Condition (C2)
additionally requires that the covariance between two
curves depends on their spatial locations only through
their displacement. Condition (C3) relaxes this restriction
by allowing the covariance structure to vary with the
rescaled spatial location.
In particular, (C2) implies (C1) with
$G(t,t')=C(0,t,t')$ and is a special case of (C3) in
which $C_{\mathrm{loc}}$ does not depend on its first
argument.
Note that stationarity in (C2) and local stationarity in
(C3) refer exclusively to the spatial argument;
no stationarity is assumed in the functional-time
argument. We do not impose spatial isotropy in (C2) or (C3).

Under (C1) and (C2), we assume a common mean function
$m(s,t)=m(t)$. Under (C3), we allow the mean function
to vary with the rescaled spatial location, that is,
\[
m(s,t)=M\{U(s),t\}+O(L_n^{-1}),
\]
uniformly over $s\in \cS_n$ and $t\in[0,1]$, where
$M:[0,1]^{d+1}\to\mathbb R$ is a sufficiently smooth
function.
Related covariance estimation problems have been studied for functional data \citep{LiHsing2010}, spatial functional data  under the assumption of stationarity and isotropy \citep{ZhangLi2022}, and locally stationary random fields \citep{LahiriMcElroyWeinberg2025}.

The corresponding estimation targets considered in
this paper are
\begin{align}
\label{targ1}
\text{under (C1)~~:~~}&G(t,t'),\\
\label{targ2}
\text{under (C2)~~:~~}&C(h_0,t,t'),\\
\label{targ3}
\text{under (C3)~~:~~}&C_{\mathrm{loc}}(u,h_0,t,t').
\end{align}
Under (C2), we assume that $h_0\ne 0$ in \eqref{targ2}, noting
that the covariance at lag zero, $C(0,t,t')=G(t,t')$, is already covered by \eqref{targ1}. Under (C3), we also allow $h_0=0$. In this case $C_{\mathrm{loc}}\{U(s),0,t,t'\}$ approximates the within-site covariance at $s$ up to an error of order $L_n^{-1}$. Both estimators of \eqref{targ3} use pairs of distinct sites, even at lag zero. Estimation at zero therefore relies on continuity in the lag at zero and on the availability of sufficiently many pairs of nearby sites.
For any admissible lag under (C3), we consider both estimation at a fixed interior point $u_0\in(0,1)^d$ and estimation of the entire spatially varying covariance surface over $[0,1]^d$.
For later use, we write
$ C_{ik}(t,t') = \operatorname{Cov}\{X(S_i,t),X(S_k,t')\} $
and  collect the sampling conditions below.

\begin{assumption}\label{ass:sampling}\leavevmode
\begin{enumerate}[label=(\roman*),ref=\theassumption(\roman*),leftmargin=2.2em]
\item\label[assumption]{ass:time}
The counts $N_i$ are deterministic.  The observation times  $T_{ij}$ are mutually independent with common density $f_T$, where $0<c_f\le f_T\le C_f<\infty$ on $\left[0,1\right]$, and are independent of the process $X$.  The errors $\veps_{ij}$ are i.i.d., centered, have variance one, and are independent of $X$ and the $T_{ij}$.
\item\label[assumption]{ass:design}
For $\delta_n>0$, partition $\mathbb R^d$ into cubes
  $\Delta_{n,\ell}=\prod_{r=1}^d\left[\ell_r\delta_n,\left(\ell_r+1\right)\delta_n\right)$, $\ell\in\mathbb Z^d$.  Every cube intersecting $\cS_n$ contains exactly one observed site in its intersection with $\cS_n$.  Consequently,
  \begin{align*}
  m_n\asymp\prod_{r=1}^d\left(1+\frac{L_{r,n}}{\delta_n}\right).
  \end{align*}

\item\label[assumption]{ass:full-dimensional}
There are constants $0<c_L<C_L<\infty$ such that
$c_L\le L_{r,n}/L_n\le C_L$ for every coordinate $r$ and all sufficiently large $n$.
\end{enumerate}
\end{assumption}

Throughout this paper we assume that  $V_n\to\infty$ and either $\delta_n\asymp1$ or $\delta_n\to0$; in particular, $\delta_n=O\left(1\right)$. We refer to $\delta_n\asymp1$ and $\delta_n\to0$
as the sparse and dense spatial sampling regimes,
respectively.
Under \Cref{ass:full-dimensional}, the product is of order $V_n\delta_n^{-d}$.  Part (i) gives a standard independent observation-time design, and Conditions (ii)-(iii) describe spatial sampling density and domain growth. The general convergence result in Theorem~\ref{thm:direct-oracles}  only requires Assumption~\ref{ass:time}. Parts~(ii) and~(iii) will be used to relate the spatial dependence factors and the number of observed sites to the mesh size and the volume of the observation domain.

For covariance smoothing, let $\bB_c(t)$ be the vector corresponding to the normalized B-spline basis on $J_c$ quasi-uniform interior knots. Its dimension is denoted by $K_c$  and  equals $J_c$ plus the fixed spline order \citep{deBoor2001}. The basis functions $B_{c,a}(t)$ are nonnegative and satisfy $\sum_{a=1}^{K_c} B_{c,a}(t)=1$ for every $t\in[0,1]$. Write $\bB_c^{(2)}(t,t')=\bB_c(t)\otimes\bB_c(t')$. Each feasible estimator first fits the mean and then smooths residual products.  Under (C1) and (C2), we pool observations across sites and estimate the common mean function by an ordinary least-squares spline fit. Under (C3), we estimate the
mean function by either a kernel-weighted time-spline
fit or a joint spatial--temporal spline fit.

Write $R_{ij}=Y_{ij}-m(S_i,T_{ij})$. For distinct observations $(i,j)\ne(k,j')$,
 Assumption~\ref{ass:sampling}(i) gives
$ \mathbb E\{R_{ij}R_{kj'}\mid T_{ij},T_{kj'}\}
       = C_{ik}(T_{ij},T_{kj'}).$ Using $j=j'$ at the same site would add the measurement error variance.
Under (C1) or (C2), the right-hand side equals
$G(T_{ij},T_{ij'})$ if $i=k$ and $j\ne j'$.  In practice, we replace $R_{ij}$ by $\hat  R_{ij}=Y_{ij}-\hat  m(S_i,T_{ij})$, where  $\hat m$ is an estimate of the mean function.
Under (C1), the within-site covariance is common across sites, and  all off-diagonal time pairs can be pooled to estimate a single surface.
The within-site estimator of the function $G$ in \eqref{targ1} is given by
\begin{equation} \label{det0}
 \hat G_{J_c}\left(t,t'\right)
=\bB_c^{\left(2\right)}\left(t,t'\right)^\top\hat\btheta_{G,J_c},
\end{equation}
where
\begin{align*}
\hat\btheta_{G,J_c}
=\argmin_{\btheta\in\mathbb R^{K_c^2}}
\sum_{i=1}^{m_n}
\sum_{\substack{1\leq j,j'\leq N_i\\j\ne j'}}
\left\{
 \hat R_{ij}\hat R_{ij'}-\bB_c^{\left(2\right)}\left(T_{ij},T_{ij'}\right)^\top\btheta
\right\}^2.
\end{align*}
Note that the estimator \eqref{det0} is symmetric (provided that the
least-squares solution is unique), but not necessarily positive
semidefinite. A positive semidefinite modification may be desirable
for subsequent applications, such as functional principal component
analysis or prediction, and can be obtained from the spectral
decomposition of $\hat  G_{J_c}$ by setting all negative
eigenvalues to zero while retaining the eigenfunctions
\citep{LiXiaoLuo2020}. The convergence results below refer to the original, unconstrained estimator.

To estimate cross-covariance \eqref{targ2} at the point  $h_0$, let $\mathcal K_h$ be a nonnegative bounded Lipschitz continuous kernel with
compact support, bounded away from zero in a neighborhood
of the origin,  and define for a bandwidth $\rho_n\downarrow0$ the weights
\begin{align} \label{det2}
W_{ik}\left(h_0\right)
=\mathcal K_h\!\left(\frac{S_k-S_i-h_0}{\rho_n}\right),
\qquad i\ne k
\end{align}
and the weighted least squares estimator  $\hat\btheta_{h_0,J_c}$ as the minimizer of
\begin{align} \label{det1}
\sum_{i\ne k}W_{ik}\left(h_0\right)
\sum_{j=1}^{N_i}\sum_{j'=1}^{N_k}
\left\{
\hat R_{ij}\hat R_{kj'}
-\bB_c^{\left(2\right)}\left(T_{ij},T_{kj'}\right)^\top\btheta
\right\}^2
\end{align}
(note that the bandwidth $\rho_n$ controls the range of displacements used in the fit). We restrict attention to sampling designs and bandwidths
for which sufficiently many spatial pairs have positive
weights; see  \Cref{sec:theory} for the corresponding conditions.
The estimator of the function $C$ in \eqref{targ2} is then defined by
 \begin{equation}\label{eq:lag-estimator}
\hat C_{h_0,J_c}\left(t,t'\right)
=\bB_c^{\left(2\right)}\left(t,t'\right)^\top\hat\btheta_{h_0,J_c}
\end{equation}
and we denote by  $\mathcal P_n(h_0,\rho_n)$  the set of ordered
pairs $(i,k)$ of distinct sites with $W_{ik}(h_0)>0$.
The ordering of the sites is important since, under (C2), we have $C(h,t,t')=C(-h,t',t)$, and for $h\ne 0$ the function $C(h,\cdot,\cdot)$ need not be symmetric.

To estimate the covariance \eqref{targ3}  at a point $u_0$ under local spatial stationarity as assumed in  (C3),  we give greater weight to pairs whose first site is nearby. A spatial-spline fit instead estimates how covariance varies across the domain.
More specifically, fix  a bandwidth $a_n\downarrow0$  and let $\mathcal K_u$ be a nonnegative bounded Lipschitz kernel, supported on a fixed bounded neighborhood of zero and bounded below near zero.
For a fixed interior point $u_0\in(0,1)^d$,  define the weight
\begin{align} \label{det3}
W_i\left(u_0\right)=\mathcal K_u\!\left(\frac{U_i-u_0}{a_n}\right),
\end{align}
and denote by   $\hat\btheta_{u_0,h_0,J_c}$ the minimizer of the function \eqref{det1}, where the weights $W_{ik}\left(h_0\right)$ are replaced by $W_i(u_0)W_{ik}\left(h_0\right)$. Finally, the local kernel estimator  of \eqref{targ3} is defined by
 \begin{equation}\label{eq:lag-estimator-loc}
\hat C_{u_0,h_0,J_c}(t,t')= \bB_c^{\left(2\right)}\left(t,t'\right)^\top\hat\btheta_{u_0,h_0,J_c}
\end{equation}
and we denote by  $\mathcal P_n^{\mathrm{loc}}(u_0,h_0,a_n,\rho_n)$
 the set of ordered pairs $(i,k)$ of distinct sites
with $W_i(u_0)W_{ik}(h_0)>0$. To estimate the full spatial surface, we combine spatial and temporal B-spline bases. More specifically, let $\bA_{J_s}(u)=\left(A_{1,J_s}(u),\ldots,A_{K_s,J_s}(u)\right)^\top$
denote a $d$-dimensional tensor-product
B-spline basis constructed from univariate B-spline bases
with $J_s$ quasi-uniform interior knots in each spatial
coordinate. Its dimension satisfies $K_s\asymp J_s^d$ and  the basis functions $A_{a,J_s}(u)$ are
nonnegative and satisfy
$\sum_{a=1}^{K_s}A_{a,J_s}(u)=1$
for every $u\in[0,1]^d$.
 We define the spatial-spline estimator  by
\begin{align} \label{det4}
\hat C_{h_0,J_s,J_c}^{\mathrm{sp}}\left(u,t,t'\right)
=\bD_{J_s,J_c}\left(u,t,t'\right)^\top
\hat\btheta_{h_0,J_s,J_c}^{\mathrm{sp}}
\end{align}
 where   $
\bD_{J_s,J_c}\left(u,t,t'\right)
=\bA_{J_s}\left(u\right)\otimes\bB_c\left(t\right)\otimes\bB_c\left(t'\right) $ denotes  the joint spatial-temporal tensor-product basis and  the parameter vector $\hat\btheta_{h_0,J_s,J_c}^{\mathrm{sp}}$ minimizes the fixed-lag weighted least-squares criterion \eqref{det1} with
$\bB_c^{\left(2\right)}\left(T_{ij},T_{kj'}\right)$ replaced by
$\bD_{J_s,J_c}(U_i,T_{ij},T_{kj'} )
.$

\section{Uniform convergence rates}\label{sec:theory}

We first derive uniform convergence rates for the four estimators in Section~\ref{sec:problem} when the mean is known. The bounds distinguish variation due to the sampling of time pairs from variation between curves. We study how the relative size of these contributions changes with temporal sampling and spatial infill. Section~\ref{sec:feasible} quantifies the additional error incurred by estimating the mean. Supremum norms are calculated over  $\left[0,1\right]^2$ for temporal covariance surfaces and over $\left[0,1\right]^{d+2}$ for the spatial-spline surface.

\subsection{General assumptions}\label{sec:common-rates}
Write $\fall{N}{r}=N(N-1)\cdots(N-r+1)$ and $M_{r,n}=\sum_{i=1}^{m_n}\fall{N_i}{r}$ for $1\le r\le4$. We use the averages $\bar N_n=M_{1,n}/m_n$ and $\bar N_{r,n}=M_{r,n}/m_n$ for $r=2,3,4$.
The quantity $M_{2,n}$ is the number of ordered within-site time pairs and we assume that $M_{2,n}>0$ whenever
within-site covariance is estimated.  The quantities $M_{2,n}$, $M_{3,n}$ and $M_{4,n}$ arise when considering products of two covariance scores involving two, three or four distinct observation times
at the same spatial site.

For a set $P \subseteq \{1, \ldots , m_n\}^2$ of ordered pairs of distinct sites with nonnegative weights $w_{ik}^{\left(P\right)}$, we define the total time-pair weight, weighted pair counts, and nominal effective size by
\begin{align}
\label{def:lag-meff}
M_n^{(P)}&=\sum_{i\ne k}w_{ik}^{\left(P\right)}N_iN_k,~
D_i^{\left(P\right)}=\sum_{k\ne i}\left\{w_{ik}^{\left(P\right)}+w_{ki}^{\left(P\right)}\right\}N_iN_k,~
H_P=\frac{\left\{M_n^{(P)}\right\}^2}{\sum_i\left(D_i^{\left(P\right)}\right)^2},
\end{align}
where  we set $w_{ik}^{(P)}=0$ if $(i,k)\notin P$.
For fixed-lag cross-site covariance estimation, $P$ is the set $\mathcal P_n(h_0,\rho_n)$. In this case we take  $w_{ik}^{\left(P\right)}= W_{ik}\left(h_0\right)$, where $W_{ik}\left(h_0\right)$ is defined in \eqref{det2},
and use  the notations $M_n(h_0)$, $D_i(h_0)$ and $H_{h_0}$. For local-kernel estimation, $P$ is given by $\mathcal P_n^{\mathrm{loc}}(u_0,h_0,a_n,\rho_n)$.
In this case we take  $w_{ik}^{\left(P\right)}=W_i\left(u_0\right)W_{ik}\left(h_0\right)$, where $W_i\left(u_0\right)$ is defined in \eqref{det3}
 and we use  the notations $M_n(u_0,h_0)$, $D_i(u_0, h_0)$ and $H_{u_0,h_0}$ in \eqref{def:lag-meff}.  In both cases we assume that $M_n^{(P)}>0$.

 Since $\sum_i D_i^{( P)}=2{M_n^{(P)}}$, the Cauchy–Schwarz inequality yields $H_{P}\leq m_n/4$, with equality if all sites have the same load. Thus, up to a constant factor, $H_{ P}$ can be interpreted as the effective number of spatial sites contributing to the variance bounds derived below. For approximately balanced site weights, $H_{ P}\asymp m_n$, irrespective of the total number of spatial pairs. By contrast, concentration of pair weights on a small subset of sites reduces $H_{ P}$, reflecting the limited spatial replication provided by pairs sharing common sites.

For $q\in\mathbb N_0$ and $\nu\in\left(0,1\right]$, we define   $C^{q,\nu} ( [0,1 ]^2 )$  as the isotropic H\"older class with smoothness $q+\nu$ and norm
\begin{align*}
\norm{g}_{C^{q,\nu}}
=\sum_{|\alpha|\le q}\norm{D^\alpha g}_\infty
+\max_{|\alpha|=q}\sup_{x\ne y}
\frac{|D^\alpha g\left(x\right)-D^\alpha g\left(y\right)|}{\norm{x-y}_2^\nu}.
\end{align*}

\begin{assumption}\label{ass:cov-smooth} ~~

\begin{itemize}
 \item[(a)]
For the within-site covariance target (C1), the covariance
function satisfies $G\in C^{q_G,\nu_G} ( [0,1]^2 )$, where $q_G^\ast=q_G+\nu_G>0$.
 \item[(b)]  For the stationary cross-covariance target (C2), in  a fixed neighborhood of the  lag $h_0$, the function $C(h,t,t')$ is H\"older continuous of order $\gamma_h\in\left(0,1\right]$ in its first argument uniformly over $t,t'$ and satisfies  $C(h,\cdot,\cdot)\in C^{q_C,\nu_C}([0,1]^2)$ uniformly over these lags, where $q_C^\ast=q_C+\nu_C >0 $.

\item[(c)] For local-kernel estimation under scenario (C3),
in a fixed neighborhood of the point $(u_0,h_0)$,
the function $C_{\mathrm{loc}}$ is H\"older continuous of order
$(\gamma_u,\gamma_h)$ with respect to the arguments $(u,h)$
uniformly over $t,t'$ and satisfies
$C_{\mathrm{loc}}(u,h,\cdot,\cdot)\in
C^{q_L,\nu_L}([0,1]^2)$ uniformly over these locations and lags,
where $q_L^*=q_L+\nu_L>0$.

\item[(d)] For both locally stationary covariance estimators
under scenario (C3), the functions
$C_{ik}(t,t')=\operatorname{Cov}\{X(S_i,t),X(S_k,t')\}$
are uniformly bounded in the $C^{q_L,\nu_L}([0,1]^2)$ norm
over the respective pair domains and satisfy the
approximation condition in (C3).

\end{itemize}
The time-spline order exceeds the smoothness index
$q_G^*$, $q_C^*$, or $q_L^*$, as appropriate for the
covariance target under consideration.

\end{assumption}

\begin{assumption}\label{ass:spatial-spline-cov}
For fixed $h_0$, the map $\left(u,t,t'\right)\mapsto C_{\mathrm{loc}}\left(u,h_0,t,t'\right)$ belongs to an anisotropic H\"older class with spatial smoothness
$q_{u,C}^\ast=q_{u,C}+\nu_{u,C}>0$ and time-covariance smoothness $q_L^\ast$.  The spatial and temporal spline orders exceed the corresponding smoothness indices.
Moreover, there exist constants $C_h,\eta_h>0$ such that
for all $h$ satisfying $\left\|h-h_0\right\|_2\leq\eta_h$,
\[
\sup_{u\in[0,1]^d}\sup_{t,t'\in[0,1]}
|C_{\mathrm{loc}}(u,h,t,t')
-C_{\mathrm{loc}}(u,h_0,t,t')|
\leq C_h\left\|h-h_0\right\|_2^{\gamma_h}.
\]
\end{assumption}

\begin{assumption}
\label{countbalance}
\leavevmode
\begin{enumerate}[label=(\alph*),ref=\theassumption(\alph*),leftmargin=2.2em]
\item\label[assumption]{ass:counts}
For within-site covariance estimation, assume that
$m_n\max_i(N_i)_2/M_{2,n}$ is uniformly bounded for
all sufficiently large $n$.
\item\label[assumption]{ass:balanced}
There exist  constants $0<c_N<C_N<\infty$ such that
$c_N\bar N_n\le N_i\le C_N\bar N_n$ for every $i$.
\end{enumerate}
\end{assumption}

  \Cref{ass:counts} prevents one curve from dominating the
within-site fit. Note that this is not implied by \Cref{ass:balanced},  since a large proportion of sites
may contain only one observation and thus contribute no
within-site covariance products. Together, conditions (a) and (b) imply $M_{2,n}\asymp m_n\bar N_n^2$ and
$M_{r,n}\lesssim m_n\bar N_n^r$ for $r=3,4$. These relations will be used to simplify the convergence
rates  and to derive the phase-transition boundaries.
In the following, we use the index $\iota$ to distinguish
between the four covariance estimators introduced in Section~\ref{sec:problem}.
For each estimator $\iota$, Table~\ref{tab:rate-components}  summarizes the required
smoothness assumptions, the order $b_\iota$ of the deterministic
approximation error, and the scaling factor $\varkappa_\iota$
arising from the inversion of the Gram matrix associated
with the corresponding least-squares problem.
To express the logarithmic factors in the subsequent
convergence bounds, we also define $
S_n(p)=\mathrm{e}+m_n+M_{1,n}+p,$
where $p$ denotes the dimension of the corresponding score
vector, including evaluations on a spatial grid when required.

\begin{table}[t]
\centering
\caption{Smoothness assumptions, deterministic bias $b_\iota$
and inverse-Gram scale $\varkappa_\iota$ for the four estimators.}
\label{tab:rate-components}
\setlength{\tabcolsep}{3pt}
\small
\resizebox{\linewidth}{!}{%
\begin{tabular}{@{}ccccc@{}}
\toprule
Target & Estimator & Assumptions & $\varkappa_\iota$ & bias  $b_\iota$\\
\midrule
$G(t,t')$
& Within-site $\hat G_{J_c}$
& \ref{ass:cov-smooth}(a)
& $J_c^2$
& $J_c^{-q_G^\ast}$\\
$C(h_0,t,t')$
& Fixed lag $\hat C_{h_0,J_c}$
& \ref{ass:cov-smooth}(b)
& $J_c^2$
& $J_c^{-q_C^\ast}+\rho_n^{\gamma_h}$\\
$C_{\rm loc}(u_0,h_0,t,t')$
& Local kernel $\hat C_{u_0,h_0,J_c}$
& \ref{ass:cov-smooth}(c),(d)
& $J_c^2$
& $J_c^{-q_L^\ast}+a_n^{\gamma_u}
   +\rho_n^{\gamma_h}+L_n^{-1}$\\
$C_{\rm loc}(u,h_0,t,t')$
& Spatial spline $\hat C_{h_0,J_s,J_c}^{\rm sp}$
& \ref{ass:cov-smooth}(d), \ref{ass:spatial-spline-cov}
& $J_s^dJ_c^2$
& $J_s^{-q_{u,C}^\ast}+J_c^{-q_L^\ast}
   +\rho_n^{\gamma_h}+L_n^{-1}$\\
\bottomrule
\end{tabular}}
\end{table}

\subsection{Upper bounds with effective sample size}\label{sec:direct}

In this section we first derive uniform convergence rates  for the  estimators $\hat G_{J_c}$, $\hat C_{h_0,J_c}$, $\hat C_{u_0,h_0,J_c}$, and  $\hat C_{h_0,J_s,J_c}^{\rm sp}$  introduced in Section \ref{sec:problem}, where the residuals $\hat R_{ij}=Y_{ij}-\hat m(S_i,T_{ij}) $ are replaced by  their oracle counterparts $R_{ij}=Y_{ij}-m(S_i,T_{ij})$.
All weights, bases and tuning parameters are unchanged, and the oracle versions  of the estimators are denoted  by $\hat G_{J_c}^\circ $, $\hat C_{h_0,J_c}^\circ$, $\hat C_{u_0,h_0,J_c}^\circ $, and  $\hat C_{h_0,J_s,J_c}^{{\rm sp},\circ}$.
Convergence rates for the feasible estimators are given in \Cref{sec:feasible}.

Unlike mean estimation, covariance estimation requires
control of quadratic rather than linear functions of
the observed random field. To this end, we impose the
following concentration condition on its finite-dimensional
distributions.

\begin{assumption}\label{ass:direct-process}
The centered field $X$ has uniformly bounded variance.
For every finite random vector $Z$ obtained by evaluating
the field at deterministic space-time points at the sampled
sites, with covariance matrix $\Sigma$, one of the following conditions  holds uniformly in its
dimension, evaluation points and sample size:
\begin{enumerate}[label=(\roman*),leftmargin=2.2em]
\item  On the range of $\Sigma$, $U=\Sigma^{\dagger/2}Z$ satisfies
$\Pr\left\{|f\left(U\right)-\E f\left(U\right)|>x\right\}\le2\exp\left(-x^2/K^2\right)$ for every convex
one-Lipschitz function $f$ and $x>0$, where $\Sigma^{\dagger/2}$ denotes the positive square root of the Moore-Penrose inverse and $K>0$ is a universal constant.
\item $Z=L\xi$, where $L$ is deterministic and the random vector  $\xi$ has  independent, centered coordinates with variance one and uniformly bounded sub-Gaussian norms. The sequence of innovations may be infinite: for each component $Z_j=\sum_r L_{jr}\xi_r$, we require $\sum_r L_{jr}^2<\infty$, so the sum converges in mean square.
\end{enumerate}
The errors are uniformly sub-Gaussian and the noise scale is bounded.
\end{assumption}

Condition (ii) permits non-Gaussian innovations and unrestricted temporal
rank. Condition (i) also includes nonlinear fields; a polynomially dependent,
unbounded example is given in \SuppCref{prop:direct-model} of the online supplement.
Both conditions imply joint linear sub-Gaussian concentration and a
covariance-relative Hanson--Wright bound
\citep{Adamczak2015,RudelsonVershynin2013}.

To quantify the effect of spatial dependence in the resulting
concentration bounds, we introduce a covariance envelope
$\kappa_{ik}=\kappa_{ki}\in[0,1]$, with $\kappa_{ii}=1$,
such that
$$
\sup_{t,t'}|\Cov\left\{X\left(S_i,t\right),X\left(S_k,t'\right)\right\}|\le C\kappa_{ik},
$$
and put
$$
 \Theta_1=\max_i\sum_k\kappa_{ik},\qquad
 \Theta_2=\max_i\sum_k\kappa_{ik}^2 .
$$
For each spatial site $S_i$, we define the sigma field
$\mathcal F_i=\sigma\{X(S_i,t):t\in[0,1]\}$.
If there exists a non-increasing function
$\beta_X:[0,\infty)\to[0,1]$ such that
$\beta(\mathcal F_i,\mathcal F_k)
\leq \beta_X\left(\left\|S_i-S_k\right\|_2\right) $ ($i\ne k $),
where $\beta$ denotes the coefficient of absolute regularity,
then the uniform fourth moment bound implied by
Assumption~\ref{ass:direct-process} and a standard covariance inequality yield the envelope
$\kappa_{ik}=\beta_X\left(\left\|S_i-S_k\right\|_2\right)^{1/2}$ for $i\ne k$.
For this choice, $\Theta_1$ is the dependence factor
used in \cite{DetteHu2026mean} for mean estimation.
A directly verified covariance envelope may yield
smaller dependence factors. For all four covariance
estimators, $\Theta_2\leq\Theta_1$ controls the spatial
dependence contribution to the variance bound, whereas
the operator-norm remainder involves $\Theta_1$.

To illustrate how the dependence factors $\Theta_1$ and
$\Theta_2$ reflect the spatial sampling design, consider
first independent curves, for which we may take
$\Theta_1=\Theta_2=1$, irrespective of their spatial locations.
Now suppose that the covariance envelope is of the form
$\kappa_{ik}=k\left(\left\|S_i-S_k\right\|_2\right)$  ($i\neq k$), where
$k:[0,\infty)\to[0,1]$ is a fixed non-increasing function,
bounded away from zero in a neighborhood of the origin,
and satisfies $ \int_0^\infty r^{d-1}k(r)\,dr<\infty.$
Under parts (ii) and (iii) of Assumption~\ref{ass:sampling},
we then have $
\Theta_1\asymp\Theta_2\asymp\delta_n^{-d}, $ $
m_n/\Theta_1\asymp
m_n/\Theta_2\asymp V_n.$ Thus, in contrast to the case of independent curves,
the effective spatial sample sizes associated with this
covariance envelope are determined by the volume of the
observation domain rather than by the number of observed
curves.

While the two dependence factors have the same order
for the summable covariance envelopes considered above,
they may differ substantially under slower spatial decay.
To illustrate this, consider a regular spatial lattice
with constant spacing and a covariance envelope of the form
$ \kappa_{ik} \asymp
    \left(1+\left\|S_i-S_k\right\|_2\right)^{-\alpha},$ where  $
    d/2<\alpha<d.
$
In this case, we have $ \Theta_1 \asymp L_n^{d-\alpha},$ and  $
    \Theta_2 \asymp 1.$
Thus, although the covariance envelope is not summable,
it is square-summable. Consequently, for a given spatial pair design, the curve-level variance bounds for covariance estimation have the same order as under spatial independence,
whereas the corresponding bound for mean estimation
involves a diverging dependence factor.
However, the remainder arising from the operator-norm
part of the quadratic concentration inequality still
depends on $\Theta_1$.

The uniform convergence rates for all four estimators considered in Section \ref{sec:problem} have a common
structure, with estimator-specific quantities reflecting the
temporal sampling design, the spatial dependence and the
distribution of pair weights. We introduce these quantities
before stating the main result.
For the oracle version $\hat G^\circ_{J_c}$ of  the within-site estimator  \eqref{det0}, define
\begin{align}
\label{det10a}
 V_G={}&\frac{J_c^{-2}M_{2,n}+J_c^{-3}M_{3,n}+J_c^{-4}M_{4,n}
 +J_c^{-4}\sum_{i\ne k}\left(N_i\right)_2\left(N_k\right)_2\kappa_{ik}^2}{M_{2,n}^2},\\
 \label{det10b}
 V_{G,0}={}&\frac{J_c^{-2}M_{2,n}+J_c^{-3}M_{3,n}}{M_{2,n}^2},\qquad
 \lambda_G=\max_i\frac{\left(N_i\right)_2}{M_{2,n}},\qquad
 \lambda_{o,G}=\max_{i:N_i\ge2}\frac{N_i-1}{M_{2,n}}.
\end{align}
For the oracle versions $\hat C^\circ_{h_0,J_c}$ and $\hat C^\circ_{u_0,h_0,J_c}$ of the  estimators \eqref{eq:lag-estimator} and \eqref{eq:lag-estimator-loc}
recall the notations ${M_n^{(P)}}$ and $D_i^{\left(P\right)}$ from
\eqref{def:lag-meff}, where $P$ is either   ${\mathcal P_n(h_0,\rho_n)}$ or  $\mathcal P_n^{\mathrm{loc}}(u_0,h_0,a_n,\rho_n)$,   and define
\begin{align*}
 V_P&=V_{P,0}+\frac{J_c^{-4}\Theta_2\sum_i\left(D_i^{(P)}\right)^2}{\left\{M_n^{(P)}\right\}^2},~
 \lambda_P=\max_i\frac{D_i^{\left(P\right)}}{{M_n^{(P)}}},~
 \lambda_{o,P}=\max_{i:N_i>0}\frac{D_i^{\left(P\right)}}{N_i{M_n^{(P)}}}, \\
  V_{P,0}&=\frac{J_c^{-2}\sum_{i\ne k}N_iN_k\left(w_{ik}^{\left(P\right)}+w_{ki}^{\left(P\right)}\right)^2
       +J_c^{-3}\sum_{i:N_i>0}\left(D_i^{\left(P\right)}\right)^2/N_i}{{\left\{M_n^{(P)}\right\}^2}}.
\end{align*}
The two terms in $V_{ P,0}$ account for the reuse
of two or one temporal observations, respectively, whereas
the remaining term in $V_{P}$ accounts for products
involving four distinct observations.
For the oracle version $\hat C_{h_0,J_s,J_c}^{\mathrm{sp},\circ}$  of the estimate \eqref{det4} these constants are denoted by $V_{\rm sp},V_{{\rm sp},0},\lambda_{\rm sp},\lambda_{o,\rm sp}$ and are obtained as follows. Let $A_{a,J_s}$
denote the  $a$th component of the  vector
$\bA_{J_s}$ in \eqref{det4}. We   replace the weights $w_{ik}^{\left(P\right)}$ by
$w_{ik}^{\left(P\right)}A_{a,J_s}\left(U_i\right)$ in all four pair formulas, including the corresponding site totals, retaining the original normalizing weight
$M_n^{(P)}$.
Incoming weights use $A_{a,J_s}\left(U_k\right)$, so both sites enter the loads. The total at site $i$ for basis function $a$ is
\begin{align}
  \label{det7}
D_{i,a}(h_0)
=  \sum_{k\ne i}N_iN_k\{W_{ik}(h_0)A_{a,J_s}(U_i)+W_{ki}(h_0)A_{a,J_s}(U_k)\}.
\end{align}
Take the maximum separately over $a$ in each of the four formulas to obtain
$V_{\rm sp},V_{{\rm sp},0},\lambda_{\rm sp},\lambda_{o,\rm sp}$.
The following result provides uniform convergence rates for the oracle estimators.

\begin{theorem}\label{thm:direct-oracles}

Suppose that Assumptions~\ref{ass:time} and~\ref{ass:direct-process} hold and that the covariance target satisfies the smoothness conditions in Table~\ref{tab:rate-components}.
For the spatial-spline estimator, additionally assume that
the eigenvalues of the spatial Gram matrix
$$
Q_s={M_n(h_0)}^{-1}\sum_{i\ne k} W_{ik}(h_0)N_iN_k
\bA_{J_s}(U_i)\bA_{J_s}(U_i)^\top
$$
are of
order $J_s^{-d}$.
With $p=K_c^2$ for temporal fits and
$p=K_sK_c^2$ for spatial splines, set $\ell=\log\left(\mathrm{e}+p\right)$.  Let $ \hat C_\iota^\circ $
denote the  oracle estimator given by  $\hat G_{J_c}^\circ $, $\hat C_{h_0,J_c}^\circ$, $\hat C_{u_0,h_0,J_c}^\circ $ or  $\hat C_{h_0,J_s,J_c}^{{\rm sp},\circ}$ for the corresponding
target $C_\iota $ given by   $ G$, $ C({h_0}, \cdot, \cdot) $, $C_{\rm loc} (u_0,h_0, \cdot, \cdot )$ or  $C_{\rm loc} (u,h_0, \cdot, \cdot )$, respectively, and denote by  $b_\iota$ and $\varkappa_\iota$ the corresponding quantities in
\Cref{tab:rate-components}. If
$$
 \varkappa_\iota\left\{\sqrt{V_{\iota,0}\ell}+\lambda_{o,\iota}\ell\right\}=o\left(1\right),
$$
then
\begin{equation}\label{eq:direct-oracle}
 \left\|\hat C_\iota^\circ-C_\iota\right\|_\infty
 =O_p\left\{b_\iota+\varkappa_\iota\sqrt{V_\iota\ell}
                 +\varkappa_\iota\Theta_1\lambda_\iota\ell\right\}.
\end{equation}
\end{theorem}

In \eqref{eq:direct-oracle}, $b_\iota$ bounds the approximation error; the other two terms bound the random error. For the within-site estimator $\hat G_{J_c}^\circ $, the term $V_{G,0}$ in \eqref{det10b} counts products that reuse observed times. The last sum in $V_G$ in \eqref{det10a} compares different curves and depends on their spatial covariances through $\kappa_{ik}^2$.

 \Cref{thm:direct-oracles} gives two distinct guarantees for the estimators of the  locally stationary covariance in scenario (C3), namely, with $P=\mathcal P_n^{\mathrm{loc}}\left(u_0,h_0,a_n,\rho_n\right)$,
\begin{align*}
\left\|\hat C_{u_0,h_0,J_c}^{\circ}
-C_{\mathrm{loc}}\left(u_0,h_0,\cdot,\cdot\right)\right\|_\infty&=O_p\left\{
J_c^{-q_L^\ast}+a_n^{\gamma_u}+\rho_n^{\gamma_h}+L_n^{-1}{}+J_c^2\sqrt{V_P\ell}+J_c^2\Theta_1\lambda_P\ell
\right\}
\end{align*}
for estimation at a fixed  point $u_0$ and
\begin{align*}
\left\|\hat C_{h_0,J_s,J_c}^{\mathrm{sp},\circ}
-C_{\mathrm{loc}}\left(\cdot,h_0,\cdot,\cdot\right)\right\|_\infty
&=O_p\left\{J_s^{-q_{u,C}^\ast}+J_c^{-q_L^\ast}+\rho_n^{\gamma_h}+L_n^{-1}{}+J_s^dJ_c^2\left(\sqrt{V_{\rm sp}\ell}+\Theta_1\lambda_{\rm sp}\ell\right)\right\}
\end{align*}
for the spatial-spline estimator. The terms $a_n^{\gamma_u}$ and $J_s^{-q_{u,C}^\ast}$ describe the different spatial approximation errors, while $L_n^{-1}$ is the local-stationarity error.

Under the conditions of \Cref{thm:direct-oracles} and \Cref{countbalance}, we obtain for the oracle estimator in scenario (C1)
$$
\left\|\hat  G^\circ-G\right\|_\infty =O_p\left\{ J_c^{-q_G^*}  + \sqrt{\frac{\ell}{m_n} \left(
\Theta_2+
\frac{J_c}{\bar N_n}
+\frac{J_c^2}{\bar N_n^2} \right)} +\frac{J_c^2\Theta_1\ell}{m_n}
\right\}.
$$
For the fixed-lag and local-kernel estimators, balanced counts simplify the same oracle bound to
$$
 \left\|\hat C_\iota^\circ-C_\iota\right\|_\infty
 =O_p\!\left\{b_\iota+
 \sqrt{\frac{\ell}{H_P}
        \left(\Theta_2+\frac{J_c}{\bar N_n}
                          +\frac{J_c^2}{\bar N_n^2}\right)}
 +J_c^2\Theta_1\lambda_P\ell\right\}.
$$
For the spatial-spline estimator, the square-root term
in the preceding bound, with $H_P=H_{h_0}$,
is multiplied by $J_s^{d/2}$, provided that $
\max_{1\leq a\leq K_s}
\sum_{i=1}^{m_n}D_{i,a}^2(h_0)
\lesssim
J_s^{-d}\sum_{i=1}^{m_n}D_i^2(h_0).$
Thus, for all four estimators, the variance terms arising
from temporal sampling do not involve a spatial dependence
factor, whereas the term associated with variation between
spatial curves involves $\Theta_2$. The operator-norm
remainder depends on $\Theta_1$.

Suppose that the load $D_i^{(P)}$ at each participating
site is at most a constant times the average over these
sites. Then \eqref{def:lag-meff} shows that $H_P$ is of
the order of the number of participating sites and that
$\lambda_P\lesssim H_P^{-1}$. Under the count balance
condition in Assumption~\ref{ass:balanced}, we also have
$\lambda_{o,P}\lesssim \left(H_P\bar N_n\right)^{-1}$.
Thus $H_{h_0}\asymp m_n$ if a positive fraction of all
sites contribute to the fixed-lag fit, whereas
$H_{u_0,h_0}\asymp m_na_n^d$ if the local pairs involve
$\asymp m_na_n^d$ sites.
The calculations in parts (i), (ii) and (iv) of \SuppCref{prop:regular-design-verification} establish
these relations and the preceding bound on the spatial
spline weights for regular lattice designs under suitable
conditions on the lag bandwidth and the spatial sampling
density.

\paragraph*{Denser temporal sampling}\label{sec:dense-support}
Denser temporal sampling permits a smaller remainder.
To see this we denote by $\mathcal I_{\iota,n}$ the index set of sites
contributing to the  estimator $\iota$, that is, $
\mathcal I_{G,n} =\{i:N_i\geq 2\} $ under scenario (C1) and
$ \mathcal I_{  P,n} =\{i:D_i^{(P)}>0\} $,  where $P$ is either   $\mathcal P_n(h_0,\rho_n)$ or  $\mathcal P_n^{\mathrm{loc}}(u_0,h_0,a_n,\rho_n)$.
The spatial spline uses the fixed-lag pair set.

\begin{corollary}\label{cor:direct-support}
In \Cref{thm:direct-oracles}, replace the condition $\varkappa_\iota\left\{\sqrt{V_{\iota,0}\ell}+\lambda_{o,\iota}\ell\right\}=o(1)$ by
\begin{align}
\label{det5}
     J_c\log\left(\mathrm e+m_n+p\right)
 =O\left(\min_{i\in\mathcal I_{\iota,n}}N_i\right)~
\text{and} ~  \varkappa_\iota\left\{\sqrt{V_{\iota,0}\ell}+\zeta_n\right\}=o(1),
\end{align}
where $\zeta_n=(\mathrm e+m_n+p)^{-4}$. Then
\begin{equation}\label{eq:direct-support}
 \left\|\hat C_\iota^\circ-C_\iota\right\|_\infty
 =O_P\left[b_\iota+\varkappa_\iota\sqrt{V_\iota\ell}
 +\varkappa_\iota\left\{\frac{\Theta_1\lambda_\iota}{J_c^2}
                 +\frac{\lambda_{o,\iota}}{J_c}\right\}\ell
 +\varkappa_\iota\zeta_n\right].
\end{equation}

\end{corollary}

Under part (b) of Assumption~\ref{countbalance}, the  first condition in \eqref{det5} reduces to $J_c\log(\mathrm e+m_n+p)=O\left(\bar N_n\right)$.
For the within-site, fixed-lag and local-kernel estimators, let
$H=m_n,H_{h_0}$ and $H_{u_0,h_0}$, respectively, and denote
the corresponding temporal smoothness indices by
$q=q_G^*,q_C^*$ and $q_L^*$.
Under the preceding regularity conditions on the site loads,
the remainder in \eqref{eq:direct-support} is of order $
  O_p\left\{\ell\left(\Theta_1+J_c/\bar N_n\right)/H
+J_c^2\zeta_n\right\}.$
Suppose that $\Theta_1\asymp\Theta_2\asymp\theta$ and
$\theta\ell/H\to 0$. Choosing $
 J_c\asymp\left(H/(\theta\ell)\right)^{1/(2q)}, $
we obtain the principal dense-time rate
$O_p\{(\theta\ell/H)^{1/2}\}$ for all $q>0$,
apart from the additional spatial approximation errors
specified in Table~\ref{tab:rate-components}, provided that
\[
 \bar N_n\gtrsim \log(e+m_n+p)
 \left(\frac{H}{\theta\ell}\right)^{1/(2q)}.
\]

This sampling condition is stronger than the phase transition boundary for the leading terms discussed in
\eqref{eq:common-time-transition} below.  The corresponding constrained rates for the covariance
estimators and the first-stage mean estimators are given
in \SuppCref{app:support-rates} of the online supplement.
For independent whole curves, the same dense bound for $G$ requires
only uniform marginal sub-Gaussian tails, with arbitrary within-curve
dependence; \SuppCref{prop:support-inputs} in the online supplement also treats nonlinear fields
built from overlapping independent inputs.
\begin{corollary}\label{cor:whole-unit-support}
 Let  Assumptions~\ref{ass:sampling}(i), \ref{ass:cov-smooth}(a), and  Assumption~\ref{countbalance} be satisfied and assume that the noise scale is bounded and that the errors are uniformly sub-Gaussian.
Suppose the whole curves are mutually independent, jointly
measurable, and satisfy
$\sup_{i,t}\left\|X\left(S_i,t\right)\right\|_{\psi_2}\le C$.
Put $\ell=\log S_n\left(K_c^2\right)$. If
$$
 \sqrt{\frac{\ell}{m_n}
       \left(\frac{J_c}{\bar N_n}+\frac{J_c^2}{\bar N_n^2}\right)}
 +\frac{\ell}{m_n}\left(1+\frac{J_c\ell}{\bar N_n}\right)^2=o\left(1\right),
$$
then
$$
 \left\|\hat G^\circ-G\right\|_\infty=O_p\left[J_c^{-q_G^*}
 +\sqrt{\frac{\ell}{m_n}
       \left(1+\frac{J_c}{\bar N_n}+\frac{J_c^2}{\bar N_n^2}\right)}+\frac{\ell}{m_n}
       \left(1+\frac{J_c\ell}{\bar N_n}\right)^2
 +S_n\left(K_c^2\right)^{-8}
 \right].
$$

\end{corollary}

For arbitrary counts, \SuppCref{thm:whole-unit-within} gives a bound in terms of the individual curve weights. For $\bar N_n\asymp J_c$, the additional term is of order
$O(\ell^3/m_n)$. For every fixed positive
smoothness, it is smaller than the principal rate under the polynomial
growth conditions in \SuppCref{cor:whole-unit-rates} of the online supplement.
The same calculation applies to all three pair estimators when their
curves are functions of independent inputs with the weighted graph
bounds in \SuppCref{prop:whole-unit-graph}.

As an alternative to Assumption~\ref{ass:direct-process}, we consider
random fields that admit exponentially accurate local $L^4$ approximations,
including certain bounded nonlinear fields.
For balanced designs, \SuppCref{app:additional-theory} of the online supplement
summarizes the bounds for all four oracle estimators.
The leading terms have the same form as in the bounds following
Theorem~\ref{thm:direct-oracles}, but the spatial dependence factor changes
and the remainder depends on the number of sites in a spatial block.
\SuppCref{app:local-results} gives the general bounds and their proofs.

\subsection{Phase transitions}\label{sec:transitions}
To see when variation between curves begins to govern the rate, consider the leading terms of the bounds in \Cref{sec:direct} for regular, balanced designs. Let $q$ denote the temporal smoothness index of the
covariance function, that is, $q_G^*$, $q_C^*$ or $q_L^*$,
depending on the estimation target. Throughout this section, $\ell$ denotes a common upper bound
on the logarithmic factors at the chosen resolutions.
Taking $H=m_n$ for within-site estimation and $H=H_P$ for the fixed-lag and local-kernel estimators, we obtain
\begin{equation}\label{eq:common-principal}
 J_c^{-q}+
 \sqrt{\frac{\ell}{H}
 \left(\Theta_2+\frac{J_c}{\bar N_n}+\frac{J_c^2}{\bar N_n^2}\right)}.
\end{equation}

In \eqref{eq:common-principal}, the term
$\Theta_2\ell/H$
represents variation between the random curves,
which remains even if the complete curves are observed.
The term $
\ell
\left(J_c/\bar N_n
+J_c^2/\bar N_n^2\right)/H
$
accounts for the additional variation due to
finite temporal sampling. For the cross-site estimators, \eqref{eq:common-principal}  uses the simplified
variance bounds following Theorem~\ref{thm:direct-oracles}. In particular, a larger
number of partners per site can reduce the contribution of products sharing both observations in $V_{P,0}$, even when the order of $H_P$ remains unchanged. The following discussion of phase transitions refers to the simplified
upper bound in \eqref{eq:common-principal}.  Table~\ref{tab:phase-factors} gives the corresponding
dependence factors. For fields with local approximations, see
\SuppCref{app:additional-theory} of the online supplement.

\begin{table}[htbp]
\centering
\caption{Dependence factors in \eqref{eq:common-principal}
for the covariance targets in \Cref{tab:rate-components}.}
\label{tab:phase-factors}
\begin{tabular}{@{}llc@{}}
\toprule
Target & Core condition & Dependence factor\\
\midrule
Within-site or cross-site
  & \Cref{ass:direct-process}
  & $\Theta_2$\\
Within-site $G$
  & \Cref{cor:whole-unit-support}
  & $1$\\
\bottomrule
\end{tabular}
\end{table}
For the spatial-spline estimator, the temporal calculation
below keeps $J_s$ fixed and uses $H=H_{h_0}/J_s^d$.
The spatial bias $J_s^{-q_{u,C}^\ast}$ is added separately.
Since $\Theta_2\geq 1$, the term proportional to
$J_c/\bar N_n$ is dominated by the sum of the other
two terms under the square root in
\eqref{eq:common-principal}.
Balancing the approximation error against the quadratic
time-sampling term therefore gives
\begin{equation}
 r_{t,0}
 =
 \left(\frac{\Theta_2\ell}{H}\right)^{1/2}
 +
 \left(\frac{\ell}
 {H\bar N_n^2}\right)^{q/(2q+2)}.
 \label{eq:common-time-rate}
\end{equation}
The two terms have the same order when
\begin{equation}
 \bar N_n
 \asymp
 \Theta_2^{-1/2}
 \left(\frac{H}{\Theta_2\ell}\right)^{1/(2q)}.
 \label{eq:common-time-transition}
\end{equation}
Below this sampling scale, the time-sampling term dominates.
Above it, the between-curve term determines the order of
$r_{t,0}$, which is then
$(\Theta_2\ell/H)^{1/2}$.

An important consequence of \eqref{eq:common-time-transition} concerns the effect of
spatial infill. For within-site covariance estimation
under Assumption~\ref{ass:direct-process} and a fixed summable radial covariance
envelope as considered in Section~\ref{sec:direct}, we have
$H=m_n\asymp V_n\delta_n^{-d}$ and
$\Theta_2\asymp\delta_n^{-d}$.
Consequently, up to logarithmic factors, the principal
rate in \eqref{eq:common-time-rate} becomes
$$
V_n^{-1/2}
+
\left(\frac{\delta_n^d}{V_n\bar N_n^2}\right)^{q/(2q+2)},
$$
with a phase-transition boundary at
$\bar N_n\asymp\delta_n^{d/2}V_n^{1/(2q)}$.
Thus, spatial infill improves the sparse-time term
without changing the order of the dense-time term.
Depending on the relative rates of domain expansion
and spatial infill, the phase-transition boundary may
even converge to zero, in which case all feasible
temporal sampling frequencies lie in the dense-time
regime of the principal bound.

For spatially varying covariance functions with spatial
smoothness $s$, we next optimize the spatial and temporal
smoothing parameters jointly. In this calculation,
$H=H_{h_0}$ denotes the global effective size before
spatial localization.
More precisely, writing $(w,s)=(a_n,\gamma_u)$ for the
local-kernel estimator and $(w,s)=(J_s^{-1},q_{u,C}^*)$
for the spatial-spline estimator, we obtain from \eqref{eq:common-principal},
up to constants, the expression
\[
 w^s+J_c^{-q}
 +\left\{\frac{\ell}{Hw^d}
 \left(\Theta_2+\frac{J_c^2}{\bar N_n^2}\right)
 \right\}^{1/2}.
\]
Choosing $w\asymp r^{1/s}$ and $J_c\asymp r^{-1/q}$,
both approximation errors are of order $r$.
Requiring the stochastic term to be of order at most $r$
yields the principal rate
\begin{align}
r_{s,0}&=\left(\frac{\Theta_2\ell}{H}\right)^{s/(2s+d)}
+\left(\frac{\ell}
{H\bar N_n^2}\right)^{sq/(2sq+dq+2s)}.
\label{eq:common-space-rate}
\end{align}
The two terms are of the same order if
\begin{align}
\bar N_n
&\asymp
\Theta_2^{-1/2}
\left(\frac{H}{\Theta_2\ell}
\right)^{s/\{q(2s+d)\}}.
\label{eq:common-space-transition}
\end{align}
 For the local-kernel estimator,
this calculation requires regular pair-incidence conditions
in the neighborhoods of both sites, ensuring that
$H_{u_0,h_0}\asymp H_{h_0}a_n^d$.

If the spatial bandwidth $a_n$ is prescribed
rather than optimized, the temporal expressions
\eqref{eq:common-time-rate} and
\eqref{eq:common-time-transition} apply with
$H=H_{u_0,h_0}$ and spatial bias $a_n^{\gamma_u}$
added separately.

Comparing \eqref{eq:common-time-transition} and
\eqref{eq:common-space-transition}, we observe that
$s/\{q(2s+d)\}<1/(2q)$.
Thus, if $H/(\Theta_2\ell)\to\infty$,
joint spatial and temporal smoothing shifts the temporal
phase-transition boundary towards smaller sampling
frequencies, provided that the effective spatial sizes
and dependence factors are comparable.
In particular, under the spatial infill regime discussed
in Section~\ref{sec:direct} and regular pair designs with $H_{h_0}\asymp m_n$ and $\Theta_2\asymp\delta_n^{-d}$, the boundary
in \eqref{eq:common-space-transition} becomes
$\bar N_n\asymp
\delta_n^{d/2}V_n^{s/\{q(2s+d)\}}, $
up to logarithmic factors.

The rates in \eqref{eq:common-time-rate} and
\eqref{eq:common-space-rate} describe the principal
terms of the oracle bounds. They also give the orders
of the complete bounds if the corresponding Gram matrix
conditions hold and the remaining terms are no larger.
In particular, under the regular-design conditions on
the maximal site loads, balancing the approximation
errors against the operator-norm remainder in
Theorem~\ref{thm:direct-oracles} yields the additional rate contributions
$$
\left(\frac{\Theta_1\ell}{H}\right)^{q/(q+2)}
~\text{and}~
\left(\frac{\Theta_1\ell}{H}\right)^{
sq/(sq+dq+2s)}
$$
for temporal smoothing alone and for joint spatial
and temporal smoothing, respectively. Here $H$ is the effective size in \eqref{eq:common-principal} for the first term and $H_{h_0}$ for the second. At the dense-time resolutions, these additional terms
are absorbed by the principal rates if $
\Theta_1
\left(\Theta_2\ell/H\right)^{1/2-1/q}/\Theta_2
=O(1)$
for temporal smoothing, and if $
\Theta_1
\left(\Theta_2\ell/H\right)^{
\frac{s}{2s+d}(1-2/q)}/\Theta_2
=O(1)$
for joint spatial and temporal smoothing.
If $\Theta_1\asymp\Theta_2$ and
$\Theta_2\ell/H\to0$, both conditions hold
for $q\geq2$.
Under the stronger temporal sampling conditions
of \Cref{cor:direct-support}, the principal dense-time rates
can also be attained for $0<q<2$, for example when $\Theta_1\asymp\Theta_2$, \eqref{det5} holds at the dense-time resolutions and the other remainders are no larger than the principal terms.

For cross-site covariance estimation, the lag
approximation error $\rho_n^{\gamma_h}$ and, in the
locally stationary setting, the error $L_n^{-1}$
must also be controlled.
Under the alternative process assumptions in
Section~\ref{sec:direct}, additional truncation or block
remainders have to be considered; see
\SuppCref{cor:whole-unit-rates} and \SuppCref{prop:log-rate-balances}.
For independent curves and $q=2$, the principal
within-site covariance rates are, up to logarithmic
factors, $\left(m_n\bar N_n^2\right)^{-1/3}$ in the sparse-time
regime and $m_n^{-1/2}$ in the dense-time regime,
with transition at $\bar N_n\asymp m_n^{1/4}$.
These are the polynomial orders obtained by
\cite{ZhangWang2016}; see also
\citet[Remark~4]{GuoLiQiaoWang2025}.

\subsection{From oracle to feasible residuals}\label{sec:feasible}

We now return to the estimators in \Cref{sec:problem}. How accurately must we estimate the mean to preserve the oracle rate? For each fit, we measure the largest error in the estimated mean over the sites used in that fit:
\begin{align*}
e_{\mu,\iota,n}
=\max_{i\in\mathcal I_{\iota,n}}\sup_{t\in\left[0,1\right]}
\left|\hat m(S_i,t)-m(S_i,t)\right|.
\end{align*}

Under (C1) and (C2), this is $\left\|\hat m-m\right\|_\infty$. Under (C3), we include both sites of every pair. Replacing the mean in a product of two residuals gives two terms linear in the estimation error and one quadratic term. To control the linear terms, we bound the weighted sums of the absolute oracle residuals for each basis function.

\begin{assumption}\label{ass:residual-mass}
For each estimator $\iota$, index the ordered residual pairs by $p\in\mathcal P_\iota$, with weights $w_{\iota,p}$, total weight $M_\iota$, design vectors $d_{\iota,p}$, and oracle residuals $\left(R_{p,1},R_{p,2}\right)$. Uniformly over the four estimators,
\begin{align*}
\max_a\frac{\varkappa_\iota}{M_\iota}
\sum_{p\in\mathcal P_\iota}w_{\iota,p}|d_{\iota,p,a}|
\left\{|R_{p,1}|+|R_{p,2}|+1\right\}=O_p\left(1\right).
\end{align*}
\end{assumption}

\begin{proposition}\label{prop:residual-replacement}
Suppose $e_{\mu,\iota,n}=o_p(1)$, \Cref{ass:residual-mass} holds, and the empirical Gram inverse has row-sum norm $O_p(\varkappa_\iota)$. If the oracle error is $O_p(R_{\iota,n})$, then
\begin{align*}
\norm{\hat C_\iota-C_\iota}_\infty
=O_p\left\{R_{\iota,n}+e_{\mu,\iota,n}+e_{\mu,\iota,n}^2\right\}.
\end{align*}

\end{proposition}

If $R_{\iota,n}\to0$ and $e_{\mu,\iota,n}=O_p(R_{\iota,n})$, the feasible estimator retains the oracle upper bound.
Moreover, the proof of Proposition~\ref{prop:residual-replacement}  shows that
if $e_{\mu,\iota,n}=o_p(R_{\iota,n})$, the difference
between the two estimators is negligible at that rate.

Under \Cref{thm:direct-oracles}, \Cref{ass:residual-mass} follows if $\varkappa_\iota\left\{\sqrt{V_\iota\ell}+\Theta_1\lambda_\iota\ell\right\}=O(1)$. Under \Cref{cor:direct-support}, it suffices that {the sum of the terms following $b_\iota$ in \eqref{eq:direct-support}} is $O(1)$. For fields with local approximations, \SuppCref{lem:residual-support-derived} gives a sufficient condition in terms of the score envelope, pair counts and spline resolutions.

To check whether $e_{\mu,\iota,n}=O_p(R_{\iota,n})$, compare the mean and covariance rates for the same fit. Under \Cref{ass:direct-process}, the rate for the estimated mean is
obtained by multiplying the score bound in \SuppEqref{eq:direct-mean-min} by the
corresponding inverse Gram matrix scale $\kappa_\mu$ and
adding the approximation bias (see \SuppCref{secS5.4} of the
online supplement).
For fields with local approximations, \SuppCref{app:additional-theory} gives the rates for the pooled, local and spatial-spline mean fits. For independent curves, see \SuppCref{lem:whole-unit-mean} and \SuppCref{cor:whole-unit-feasible}. In particular, if the terms other than the approximation bias in \Cref{cor:whole-unit-support} are bounded, estimating the mean adds $O_p(e_{\mu,G,n}+e_{\mu,G,n}^2)$ under the conditions of \SuppCref{lem:whole-unit-mean}.

\renewcommand{\floatpagefraction}{.8}
\renewcommand{\topfraction}{.85}
\renewcommand{\bottomfraction}{.8}
\renewcommand{\textfraction}{.12}

\section{Simulation study}\label{sec:simulation}\label{sec:sim-design}
We investigate how the spatial and temporal sampling designs affect the accuracy of the covariance estimators. We consider $m_n=400$, $900$, $1600$, $2500$, $3600$, $6400$ and $10000$ sites. For each covariance surface, we calculated the sup-norm error as the maximum absolute error on a regular $101\times101$ grid on $[0,1]^2$. All reported estimation  errors are averages over $1000$ replications.

\subsection{Stationary covariance}\label{sec:sim-results}

In dimension $d=2$, we generated data from model \eqref{eq:observation} with $m(s,t)=2\sin(\pi t)$, $\sigma(s,t)=0.3$, independent uniform observation times on $[0,1]$ and independent standard normal errors. The observation times, errors and process $X$ were mutually independent. At site $S_i$ we set $X(S_i,t)=\sum_{r=1}^4\xi_{ir}\phi_r(t)$, where
$$
 (\phi_1(t),\ldots,\phi_4(t))=\sqrt{2}\{\sin(2\pi t),\cos(2\pi t),\sin(4\pi t),\cos(4\pi t)\}.
$$
The four vectors $(\xi_{1r},\ldots,\xi_{m_n,r})^\top$, $r=1,\ldots,4$, are independent Gaussian vectors with mean zero. We investigated five scenarios denoted by (D0) - (D4) and  specified
by   $\Cov(\xi_{ir},\xi_{kr})=\lambda_r\rho_{a,r}(h)$, where $\lambda_r=2^{-r}$ and $h=S_k-S_i$. More specifically, writing $x=\|h\|_2/\alpha_r$, we considered the correlation functions
\begin{gather*}
 \text{(D0)}~ \rho_{0,r}(h)=\mathbf 1(h=0),\quad
 \text{(D1)}~ \rho_{1,r}(h)=\mathrm{e}^{-x},\quad
 \text{(D2)}~ \rho_{2,r}(h)=\mathrm{e}^{-x^2},\\
 \text{(D3)}~ \rho_{3,r}(h)=\left(1+\sqrt{3}x\right)\mathrm{e}^{-\sqrt{3}x},\quad
 \text{(D4)}~ \rho_{4,r}(h)=\exp\left[-\left\{(h_1/a_{1r})^2+(h_2/a_{2r})^2\right\}^{1/2}\right].
\end{gather*}
Here $(\alpha_1,\ldots,\alpha_4)=(0.4,0.6,0.8,1.0)$ and $(a_{1r},a_{2r})$ equals $(0.3,0.8)$, $(0.4,1.0)$, $(0.5,1.2)$ and $(0.6,1.4)$ for $r=1,\ldots,4$, respectively.
In (D0) the curves are independent. In (D1)--(D4) we used exponential, Gaussian, Mat\'ern-$3/2$ and anisotropic exponential correlations, respectively. The covariance within a site is $G(t,t')=\sum_{r=1}^4\lambda_r\phi_r(t)\phi_r(t')$. At lag $h_0=(1,0)^\top$ the cross-covariance is given by  $C_a(h_0,t,t')=\sum_{r=1}^4\lambda_r\rho_{a,r}(h_0)\phi_r(t)\phi_r(t')$.

For each $m_n$, the sites formed a $\sqrt{m_n}\times\sqrt{m_n}$ grid with one corner at the origin.
In the sparse space regime, neighboring sites were one unit apart and the area of the spatial domain was of order $m_n$.
In the dense space regime, the distance between neighboring sites was $m_n^{-1/4}$ and the area was of order $m_n^{1/2}$. To select the smoothing parameters, we set $m_{\mathrm{cal},n}=\sqrt{m_n}$ in the dense space regime under (D1)--(D4) and $m_{\mathrm{cal},n}=m_n$ otherwise. This choice matches the order of $m_n/\Theta_2$ (see \SuppCref{prop:process-models} of the online supplement).
In the sparse time regime we drew $N_i$ uniformly from the integers between $\left\lfloor 2m_n^{1/5}\right\rfloor$ and $\left\lfloor 4m_n^{1/5}\right\rfloor$. In the dense time regime the limits were $\left\lfloor 1.5m_n^{1/2}\right\rfloor$ and $\left\lfloor 2.5m_n^{1/2}\right\rfloor$. The counts were independent of the process, observation times and errors.  The terms sparse and dense temporal
sampling refer to the two sampling designs considered
in this simulation study. Their position relative to
the phase-transition boundary in \eqref{eq:common-time-transition} depends on the
spatial sampling design and the dependence structure
of the random field.  For illustration, take $q=2$ in \eqref{eq:common-time-transition}. For within-site
covariance estimation, the transition boundary is of order $m_n^{1/4}$ on the sparse grid and under independence on
either grid, up to logarithmic factors. On the dense grid
under (D1)--(D4), we have $V_n\asymp m_n^{1/2}$ and
$\delta_n=m_n^{-1/4}$, yielding a transition boundary of
order $m_n^{-1/8}$. Consequently, both temporal sampling
designs eventually lie in the dense-time regime of the
principal bound in this setting.

The estimators \eqref{det0} and \eqref{eq:lag-estimator} use cubic B-splines with equally spaced knots.
In the sparse time regime the numbers of interior knots are $J_m=\left\lceil 0.5\left(m_{\mathrm{cal},n}\bar N_n\right)^{1/5}\right\rceil$ and $J_c=\left\lceil 0.5\left(m_{\mathrm{cal},n}\bar N_n^2\right)^{1/6}\right\rceil$. In the dense time regime we set $J_m=J_c=\left\lceil m_{\mathrm{cal},n}^{1/4}\right\rceil$.
For \eqref{eq:lag-estimator} we used a product of triangular kernels with bandwidth $\rho_n=\left(m_{\mathrm{cal},n}\bar N_n\right)^{-2/9}$ in the sparse time regime and $\rho_n=m_{\mathrm{cal},n}^{-1/4}$ in the dense time regime.

\begin{figure}[htbp]
\centering
\includegraphics[width=\textwidth]{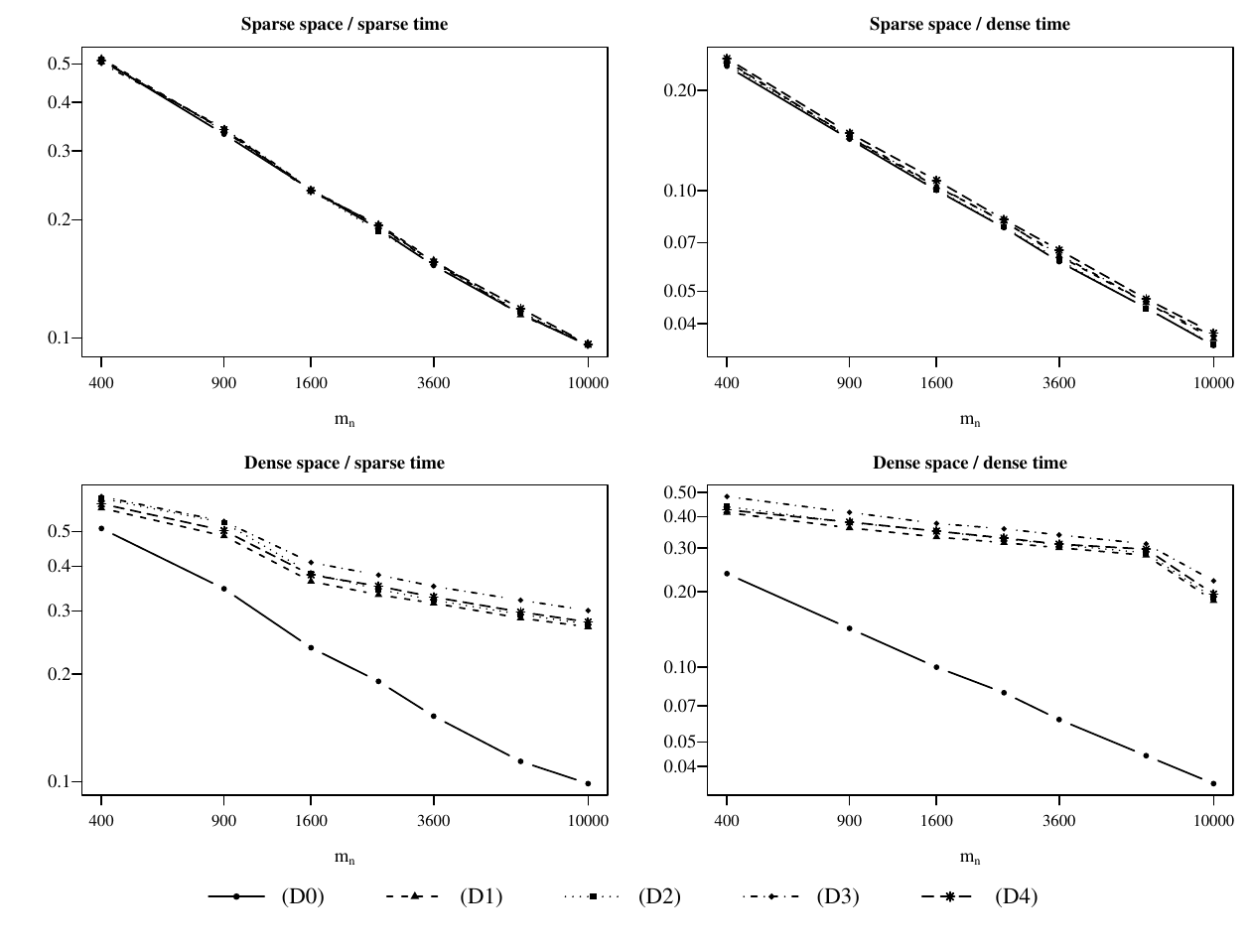}
\caption{Simulated sup-norm errors for the within-site covariance estimator \eqref{det0} under scenarios (D0)--(D4).}\label{fig:sim-within}\label{fig:cov-Ni-m-calibration}
\end{figure}

The errors of the within-site estimator decrease as the number of sites increases in all five scenarios (\Cref{fig:sim-within}). On the sparse grid the errors under (D1)--(D4) are close to those for independent curves. On the dense grid the errors under (D1)--(D4) decrease more slowly than under independence, particularly for densely observed curves. As the grid becomes finer, neighboring curves become more strongly correlated. This behavior is consistent with the results in
Section~\ref{sec:transitions}. Under (D1)--(D4), the effective spatial
sample size on the dense grid increases only at the
rate $m_n^{1/2}$. Consequently, the contribution of
the between-curve variation becomes more pronounced
as the number of observations per curve increases.

\begin{figure}[htbp]
\centering
\includegraphics[width=\textwidth]{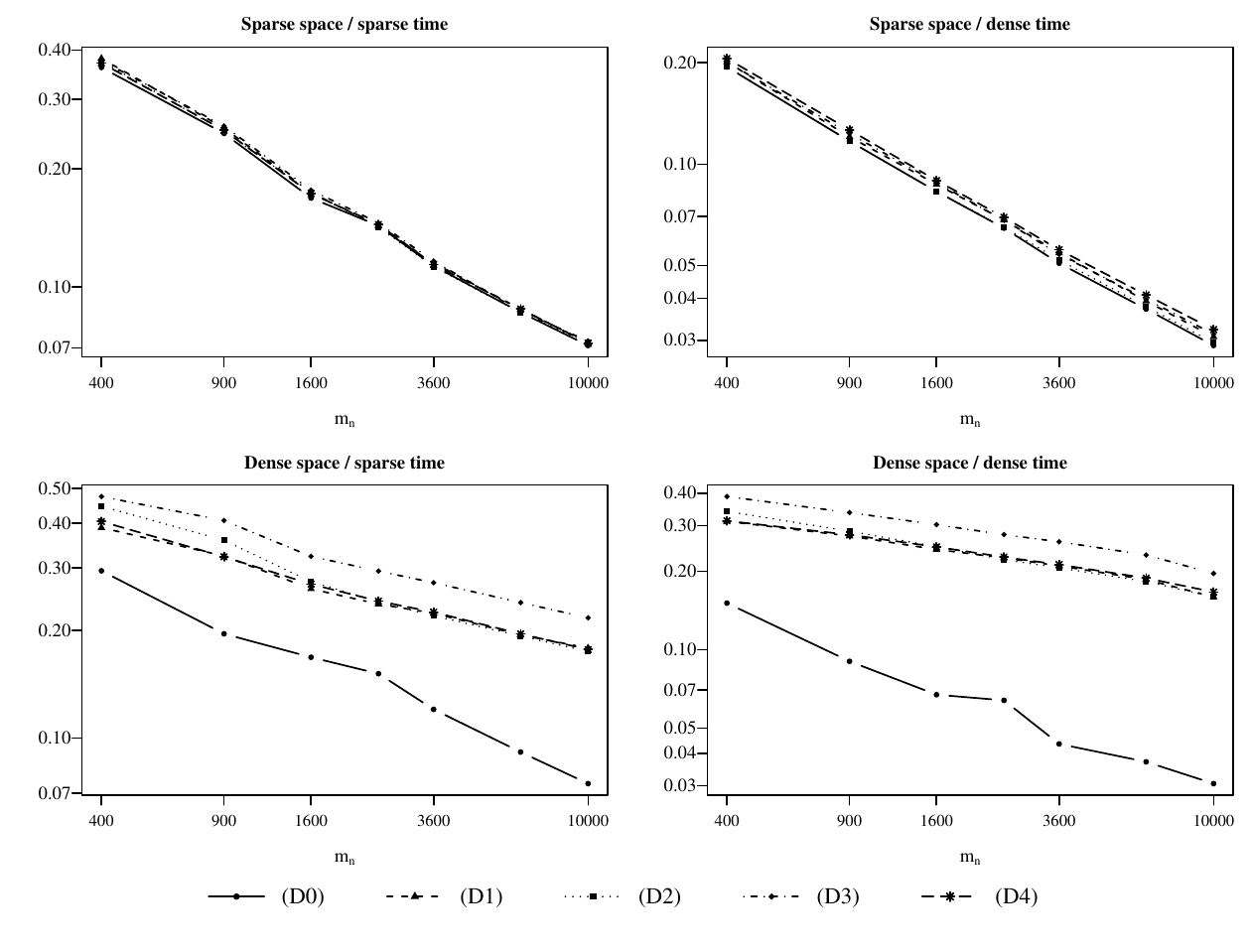}
\caption{Simulated sup-norm errors for the fixed-lag estimator \eqref{eq:lag-estimator} at $h_0=(1,0)^\top$ under scenarios (D0)--(D4).}\label{fig:sim-lag}
\end{figure}

\Cref{fig:sim-lag} shows the corresponding results for estimating the covariance at lag $h_0=(1,0)^\top$. Under (D0) this covariance is zero. Under (D1)--(D4), more frequent observations per curve substantially reduce the error on the sparse grid. On the dense grid the reduction is small for large $m_n$. \Cref{tab:sim-primary,tab:sim-lag} in the online supplement give the numerical values for the within-site and fixed-lag estimators, respectively.

\subsection{Locally stationary covariance}\label{sec:sim-local}
We used the spatial and temporal sampling designs, basis functions and measurement error distribution of \Cref{sec:sim-results}. We allowed the mean and covariance to vary with location by setting
$$
 M(u,t)=2\sin(\pi t)+0.75(u_1-1/2)\cos(2\pi t),~
 \lambda_r(u)=2^{-r}\{1+0.4(u_1+u_2-1)\}.
$$
Thus $\Cov(\xi_{ir},\xi_{kr})=\{\lambda_r(U_i)\lambda_r(U_k)\}^{1/2}\rho_{a,r}(S_k-S_i)$ in scenario (D$a$). Replacing $\lambda_r$ by $\lambda_r(u)$ in $C_a(h_0,t,t')$ gives the local covariance. At the center $u_0=(0.5,0.5)^\top$ it agrees with the stationary covariance.

For the local-kernel estimator \eqref{eq:lag-estimator-loc} we used triangular kernels. We smoothed the mean and covariance over space using the same bandwidth $\rho_n$ as for the lag in Section~\ref{sec:sim-results}. In the rules for $J_m$ and $J_c$ we replaced $m_{\mathrm{cal},n}$ by $m_{\mathrm{cal},n}\rho_n^2$.
We centered both curves in each pair using the mean estimated at $u_0$ and calculated the sup-norm error at $(u_0,h_0)$.

\begin{figure}[htbp]
\centering
\includegraphics[width=\textwidth]{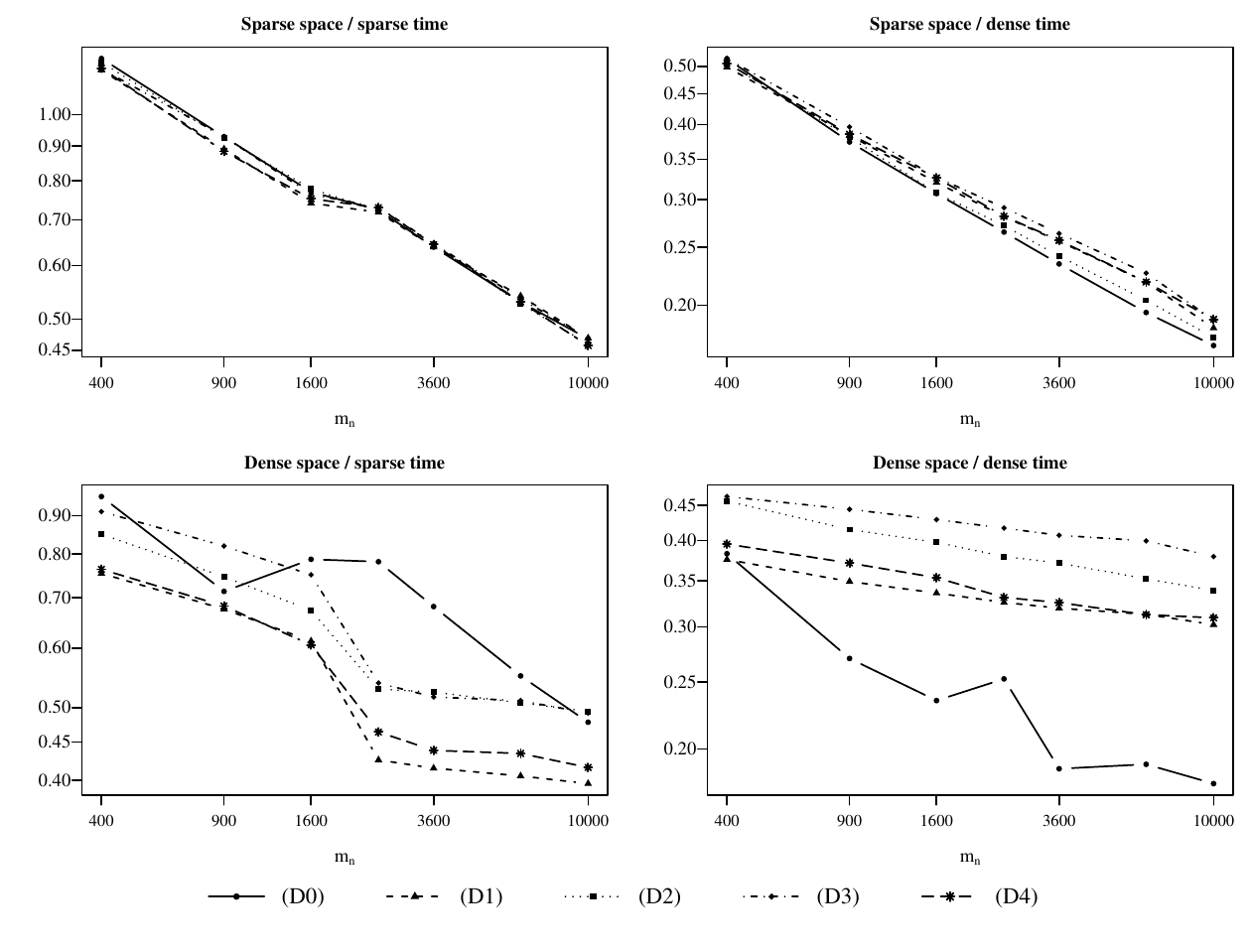}
\caption{Simulated sup-norm errors for the local-kernel estimator \eqref{eq:lag-estimator-loc} at $u_0=(0.5,0.5)^\top$ and lag $h_0=(1,0)^\top$ under scenarios (D0)--(D4).}\label{fig:sim-local}\label{fig:sim-local-center}
\end{figure}

With $400$ sites the local-kernel estimator is more accurate on the dense grid in all five scenarios (\Cref{fig:sim-local}). As the number of sites increases, the errors generally decrease faster on the sparse grid. At $10000$ sites the sparse grid gives smaller errors in all cases except (D1) and (D4) with sparse temporal sampling (see  \SuppCref{tab:sim-local} in the online supplement).

\SuppCref{tab:local-methods} in the online supplement compares the local-kernel and spatial-spline estimators over $25$ locations under (D1).
Additional simulations reported in \SuppCref{app:simulations-meff} of the online supplement investigate the sensitivity
of the estimators to the distributions of the random
coefficients and measurement errors. The distribution
of the random coefficients mainly affects the
within-site estimator on the sparse grid, whereas
the distribution of the measurement errors has little
effect on the accuracy of the three estimators.

\section{Applications}\label{sec:applications}
\label{sec:application-design}
We examine how differences between sites vary over the year in three environmental data sets (\Cref{tab:application-summary}). North Atlantic sea-surface temperatures are observed almost daily on a dense regular grid. California ozone concentrations are recorded about as often, but at irregularly spaced monitoring stations. The third example, California stream nitrate, is sparse in both space and time.
Although $91$ sites contribute to the covariance estimator, the site with the largest number of observations alone accounts for $28\times27=756$ of the $2478$ ordered pairs ($30.5\%$). This illustrates the role of the maximal site weight $\lambda_G$ in \eqref{det10b} and motivates Assumption~\ref{ass:counts}.
We present this analysis in \SuppCref{app:nitrate} of the online supplement.

\begin{table}[!ht]
\centering
\caption{Spatial and temporal sampling in the three data sets. See \Cref{sec:common-rates} for the definition of $M_{r,n}$.}\label{tab:application-summary}
\resizebox{\linewidth}{!}{%
\begin{tabular}{lllrrrr}
\toprule
Data set & Period & Spatial design & $m_n$ & $N_i$: min/med/max & $M_{1,n}$ & $M_{2,n}$\\
\midrule
OISST & 2023 & $0.5^\circ$ grid & 2565 & 364/364/364 & 933660 & 338918580\\
AQS ozone & 2023 & Irregular monitors & 131 & 304/355/363 & 45925 & 16074728\\
WQP nitrate & 2021--2023 & Stream sites & 122 & 1/3/28 & 439 & 2478\\
\bottomrule
\end{tabular}}
\end{table}

We rescaled the day of the year to $[0,1]$ and fitted a common mean curve for each data set. The sea-surface temperature curves are observed on a common grid of $364$ days. Although our theoretical results are
formulated for random observation times, similar convergence bounds can be obtained for sufficiently dense and regular deterministic time designs using arguments analogous to those in the proof of Corollary~\ref{cor:direct-support}.

We then applied the regularized and symmetrized version
of \eqref{det0} described in \SuppCref{app:common-fit} of the online supplement. Its diagonal estimates the mean
squared deviation of the underlying curves from the
regional mean on each day.
This quantity reflects both
variation about the site-specific means and differences
between these means.

\subsection{North Atlantic sea-surface temperature}\label{sec:application-results}
We used daily North Atlantic sea-surface temperatures from NOAA OISST v2.1 for 2023 \citep{NOAAOISSTv21,HuangEtAl2021OISST}. We selected every second grid point in each direction over $30.125^\circ$--$49.625^\circ$N and $79.875^\circ$--$40.375^\circ$W. The 2565 ocean cells with at least 360 observations shared the same 364 dates. We used cubic splines with 14 interior knots for the mean and four interior knots in each time argument for the second moment.

\begin{figure}[htbp]
\centering
\includegraphics[width=.96\textwidth]{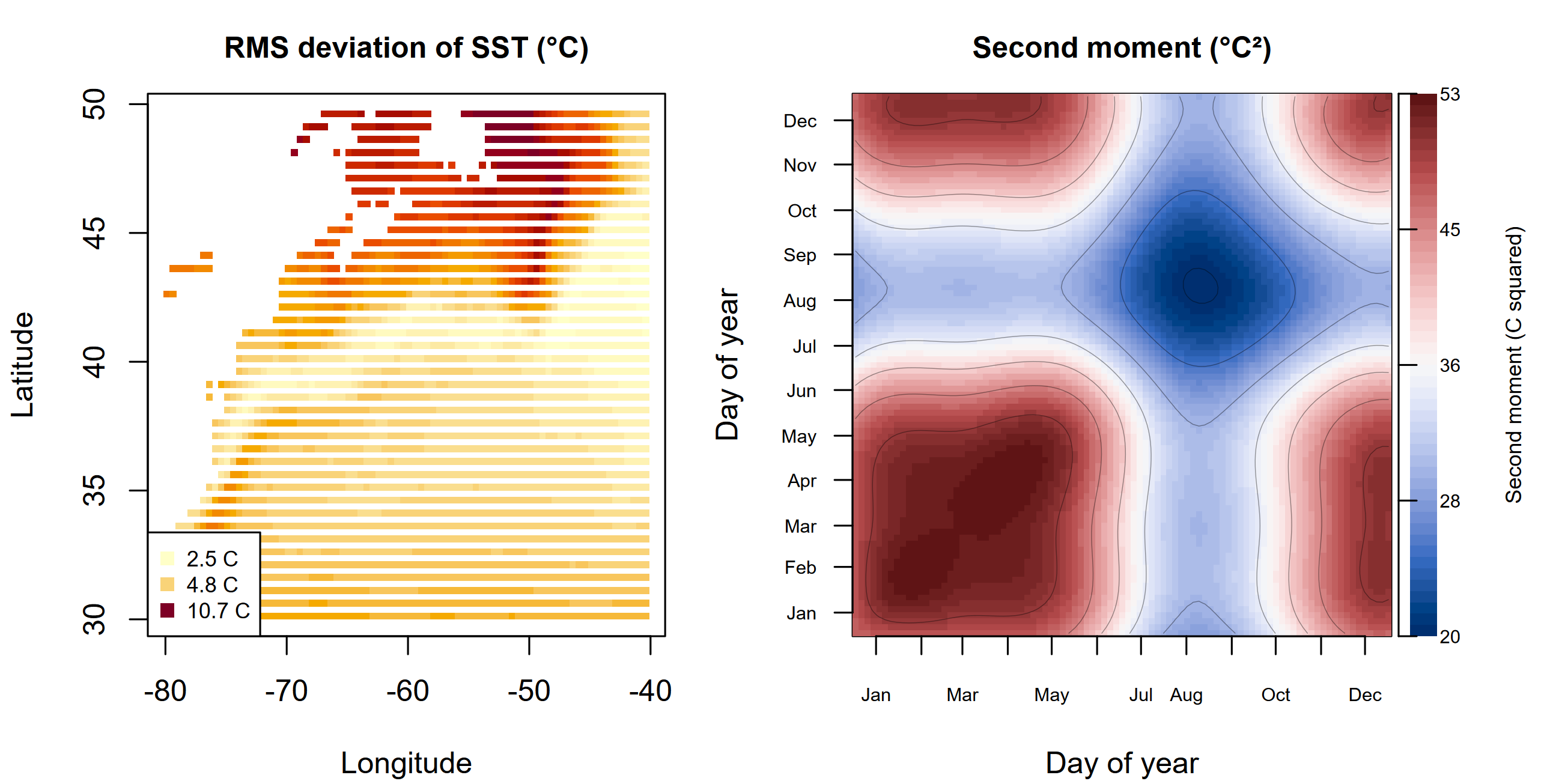}
\caption{North Atlantic sea-surface temperature (SST) in 2023. Left: grid cells colored by the root mean squared (RMS) deviation from the fitted North Atlantic mean. Right: estimated second moment of the deviations for each pair of days.}\label{fig:supp-application-oisst}
\end{figure}

The estimated mean squared deviation from the North Atlantic mean is largest in April ($53.2\ {^\circ\mathrm C}^2$) and smallest in August ($19.7\ {^\circ\mathrm C}^2$), with an annual average of $40.7\ {^\circ\mathrm C}^2$ (right panel in  \Cref{fig:supp-application-oisst}). The fitted surface is positive throughout, consistent with persistent differences between warmer and colder regions.

To study how temperatures in neighboring cells vary together, we formed 2498 pairs of cells at the same latitude and $0.5^\circ$ apart in longitude. We used the same temporal bases as for the within-site fit.  For \eqref{eq:lag-estimator} we subtracted the fitted North Atlantic mean from both temperatures and gave each pair equal weight. The resulting pooled cross-moment includes both the covariance and the product of the two cell means' deviations from the regional mean. For \eqref{eq:lag-estimator-loc} we estimated the mean at each cell and the covariance at three locations studied by \citet{DetteHu2026mean}: the Gulf Stream (GS, $38^\circ\mathrm{N},68^\circ\mathrm{W}$), the Labrador Current (LC1, $48^\circ\mathrm{N},52^\circ\mathrm{W}$) and the Sargasso Sea (SS1, $32.5^\circ\mathrm{N},60^\circ\mathrm{W}$).

Both local fits used the biweight kernel $\{1-(r/225)^2\}^2\mathbf 1\{r<225\}$, where $r$ denotes great-circle distance in kilometers. For the mean we measured distance from each observation site to the cell where we fitted the mean. For the covariance we measured it from the western cell of each pair to the location of interest.

\begin{figure}[htbp]
\centering
\includegraphics[width=.98\textwidth]{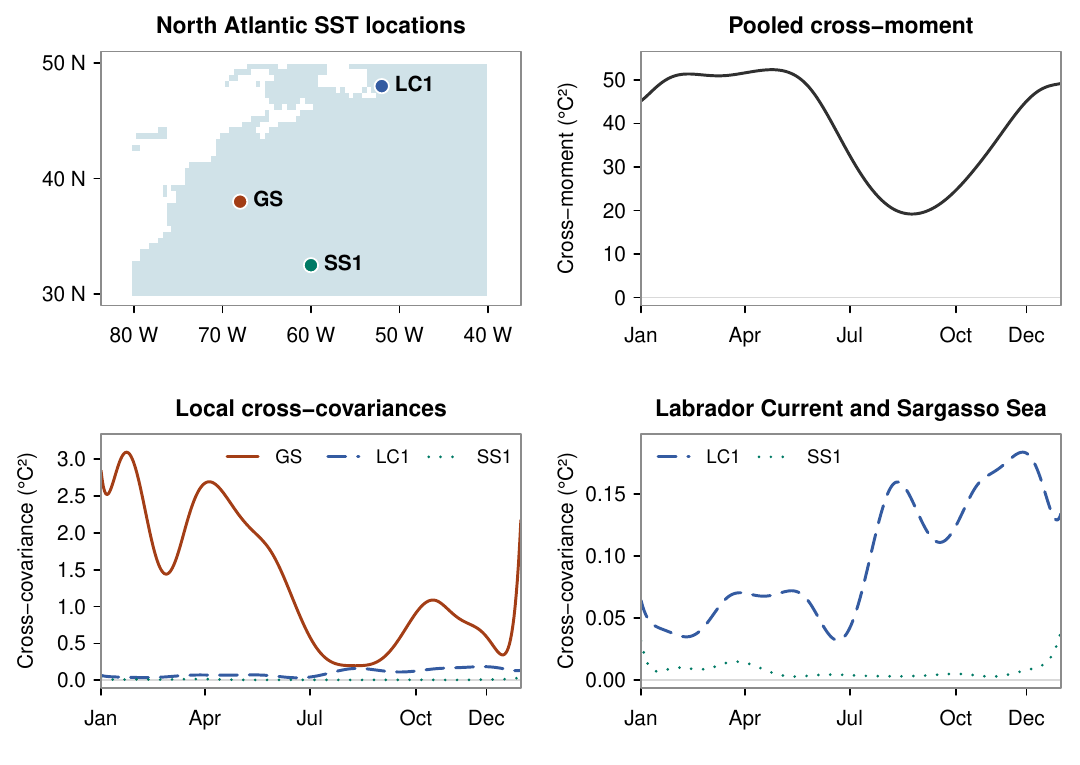}
\caption{North Atlantic SST in 2023. Upper left: the $0.5^\circ$ grid and the three selected locations. Upper right: pooled same-day cross-moment about the North Atlantic mean at a lag of $0.5^\circ$ east. Lower left: local cross-covariances at the same lag for the Gulf Stream (GS), Labrador Current (LC1) and Sargasso Sea (SS1). Lower right: LC1 and SS1 on an expanded scale. }\label{fig:oisst-annual-lag}
\end{figure}

The pooled same-day cross-moment for the North Atlantic ranges from $19.20\ {^\circ\mathrm C}^2$ in late August to $52.34\ {^\circ\mathrm C}^2$ in late April (upper right panel in \Cref{fig:oisst-annual-lag}).
The pooled cross-moment is much larger than the local cross-covariances.
 The two estimates differ in both the centering and the
spatial weighting of the observations. Consequently, the
difference between the pooled cross-moment and the local
cross-covariances cannot be attributed to spatial variation in the covariance structure alone.

Among the three locations, the Gulf Stream has the largest estimated covariance throughout the year. It peaks at $3.10\ {^\circ\mathrm C}^2$ in January and falls to $0.20\ {^\circ\mathrm C}^2$ in August. In the Labrador Current the estimate reaches its maximum of $0.18\ {^\circ\mathrm C}^2$ in November, whereas in the Sargasso Sea it remains below $0.04\ {^\circ\mathrm C}^2$ throughout the year.

\subsection{California ground-level ozone}
We used the 2023 daily records from the U.S. Environmental Protection Agency's Air Quality System (AQS) \citep{USEPAAirData2026}. The response was the daily maximum 8-hour average ozone concentration in parts per billion (ppb). We selected California records for the 2015 ozone standard (AQS parameter 44201). We required at least 75\% daily completeness and excluded records flagged for exceptional events. When a monitor had several records on the same day, we used the largest value.

We retained the 131 monitors with at least 300 valid days. We used the same numbers of interior knots for the mean and second moment as in the North Atlantic analysis.

\begin{figure}[htbp]
\centering
\includegraphics[width=.96\textwidth]{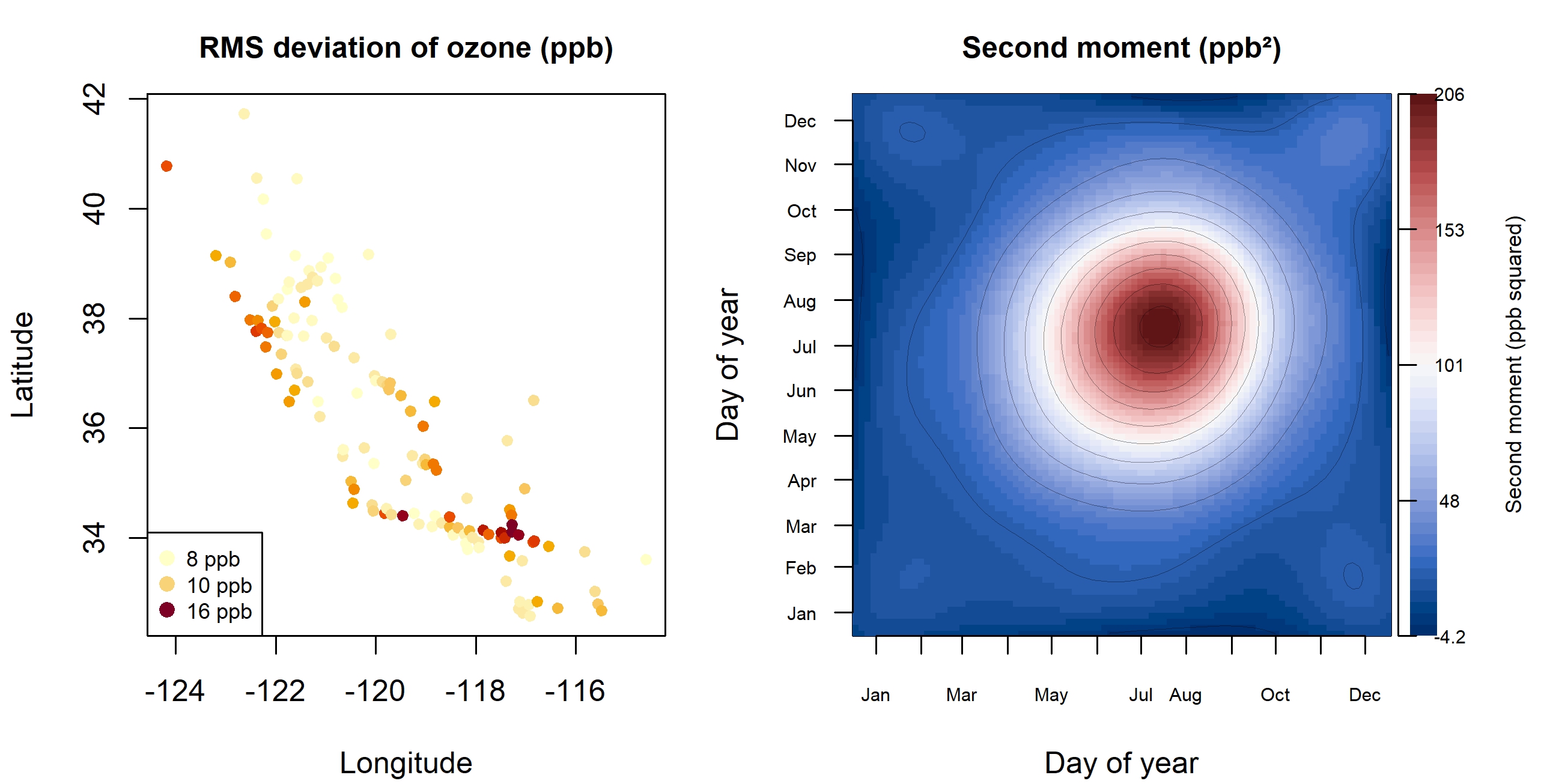}
\caption{California ozone in 2023. Left: monitoring stations colored by the root mean squared deviation from the fitted statewide mean. Right: estimated second moment of the deviations for each pair of days.}\label{fig:supp-application-aqs}
\end{figure}

In contrast to sea-surface temperatures in the North Atlantic, ozone concentrations varied most across monitoring stations in summer (right panel in \Cref{fig:supp-application-aqs}). The estimated mean squared deviation from the statewide mean rose from $8.6\ \mathrm{ppb}^2$ in winter to $205.7\ \mathrm{ppb}^2$ in late July and then declined. For some pairs of winter and summer days the estimated second moment was slightly negative.

\section{Discussion}\label{sec:discussion}
For spatial functional data, the gain from observing a curve more often depends on how many times it is already observed. With sparse temporal sampling, additional observations provide more pairs of times for estimating covariance. With dense sampling, effective spatial replication determines the leading term in our upper bound, provided the remaining terms are no larger.
In particular, spatial infill can improve the contribution of temporal sampling to the convergence rate even when the effective number of spatial replicates remains of the same order.
 For cross-site covariance, even a large number of pairs may represent relatively few curves if the same sites occur repeatedly. The feasible bounds also account for the error in the fitted mean.

Whether the sampling thresholds in our upper bounds are optimal remains open. Matching lower bounds would have to account for both the spatial design and the number of observations per curve. Heavy-tailed curves or observation times that depend on the field would require different bounds for residual products. Simultaneous confidence bands would require a distributional approximation that accounts for shared sites and estimation of the mean. We leave these questions for future research.

\section*{Acknowledgements}
The work of the authors has been partially supported by the Deutsche Forschungsgemeinschaft (DFG): TRR 391 \textit{Spatio-temporal Statistics for the Transition of Energy and Transport} (520388526), and Research Unit 5381 \textit{Mathematical Statistics in the Information Age} (460867398).

\section*{Declaration of AI use}
For this work, generative AI tools were used to edit language, search the literature, develop code, and help check the authors' mathematical arguments. Before incorporating any AI-assisted material into the manuscript or code, the authors verified it. They take full responsibility for the work.

\bibliographystyle{abbrvnat}
\bibliography{ref}

\clearpage
\setcounter{page}{1}
\renewcommand{\thepage}{S.\arabic{page}}
\setcounter{section}{0}
\setcounter{figure}{0}
\setcounter{table}{0}
\renewcommand{\theHsection}{S.\arabic{section}}
\renewcommand{\theHfigure}{S.\arabic{figure}}
\renewcommand{\theHtable}{S.\arabic{table}}
\renewcommand{\theHequation}{\theHsection.\arabic{equation}}
\renewcommand{\theHtheorem}{\theHsection.\arabic{theorem}}
\renewcommand{\thesection}{S.\arabic{section}}
\renewcommand{\thefigure}{S.\arabic{figure}}
\renewcommand{\thetable}{S.\arabic{table}}
\section*{Supplementary material}
\Cref{app:additional-theory} discusses local approximations and the effect of estimating the mean. \Cref{app:simulations} gives additional numerical results. The technical lemmas and proofs are in \Cref{app:technical,app:local-results,app:direct}.

\section{Additional theoretical discussion}\label{app:additional-theory}

\paragraph*{Fields with local approximations}
An alternative to \MainCref{ass:direct-process} is to approximate $X_n(s,t)$
by a function $X_n^{[r]}(s,t)$ of inputs within distance $r$ of $s$.
Under \Cref{ass:process}, inputs in disjoint regions are independent and
$\sup_{n,s,t}\left\|X_n(s,t)-X_n^{[r]}(s,t)\right\|_4\le C\mathrm e^{-cr}$.
This condition, together with the structural and moment assumptions
there, covers linear fields with Gaussian or bounded innovations and
certain bounded nonlinear fields. The same assumption also allows
independent curves.

For the local approximations, the spatial dependence factor is
$$
 \Theta_n=\max_i\sum_k\exp\left\{-c\left\|S_i-S_k\right\|_2/3\right\}.
$$
Under \MainCref{ass:sampling}, $\Theta_n\asymp\delta_n^{-d}$ and
$m_{\mathrm{eff},n}=m_n/\Theta_n\asymp V_n$. For independent curves
we take $\Theta_n=1$. The quantity $B_n(p)$ defined in \Cref{app:local-results}
bounds the number of sites in a spatial block. For bounded pair lengths,
$B_n(p)\lesssim 1+\delta_n^{-d}\{\log S_n(p)\}^d$, where
$S_n(p)=\mathrm e+m_n+M_{1,n}+p$ as in \MainCref{sec:common-rates}.

\paragraph*{Rates for balanced designs}
Consider the four oracle estimators under the respective conditions of
\Cref{thm:within,thm:lag,thm:local-kernel,thm:local-spline}.
Let $H_\iota=m_n,H_{h_0},H_{u_0,h_0}$ and $H_{h_0}/J_s^d$ for the
within-site, fixed-lag, local-kernel and spatial-spline estimators,
respectively. Write $p=K_c^2$ for the first three fits and $p=K_sK_c^2$
for spatial splines, and let $\ell=\log(\mathrm e+p)$.
The approximation errors $b_\iota$ are given in \MainCref{tab:rate-components}.
Suppose the counts satisfy \MainCref{countbalance}. For pairs, assume
$\max_i D_i^{(P)}/M_n^{(P)}=O(H_P^{-1})$ and, for spatial splines,
impose the coordinate condition in \Cref{cor:pair-collision-reduction}.
Then
$$
 \left\|\hat C_\iota^\circ-C_\iota\right\|_\infty
 =O_p\left\{b_\iota+
 \sqrt{\frac{\ell}{H_\iota}
 \left[\theta_{\rm d}+\theta_{\rm s}
 \left(\frac{J_c}{\bar N_n}+\frac{J_c^2}{\bar N_n^2}\right)\right]}
 +\frac{J_c^2 B_n(p)\ell}{H_\iota}\right\}.
$$
The variance term in \MainEqref{eq:common-principal} corresponds to
$(\theta_{\rm d},\theta_{\rm s})=(\Theta_2,1)$.
The last term comes from grouping sites into spatial blocks.
Under \Cref{ass:process}, the following factors apply to both within-site
and cross-site covariance. In the principal rates and transition
formulas of \MainCref{sec:transitions}, replace $H$ by $H/\theta_{\rm s}$
and $\Theta_2$ by $\theta_{\rm d}/\theta_{\rm s}$.
For $\Theta_n\asymp\delta_n^{-d}$, the last column gives the order of
$\bar N_n$ at the within-site transition, up to logarithmic factors.
\begin{center}
\begin{tabular}{@{}lccc@{}}
\toprule
Bound & $\theta_{\rm d}$ & $\theta_{\rm s}$ & Within-site transition\\
\midrule
Separated & $\Theta_n$ & $1$ & $\delta_n^{d/2}V_n^{1/(2q_G^\ast)}$\\
Coarse & $\Theta_n$ & $\Theta_n$ & $V_n^{1/(2q_G^\ast)}$\\
\bottomrule
\end{tabular}
\end{center}
In the separated bound, $\Theta_n$ enters only the between-curve
component of the variance. Under spatial infill, the two within-site
bounds give the same leading term for dense temporal sampling. For the derivations and the case of weighted input
graphs, see \hyperref[sec:local-input]{\textcolor{black}{\emph{Dependence factors}}}
in \Cref{app:local-results}.
For $q_G^\ast=2$, \Cref{prop:log-rate-balances} gives conditions
under which the block term is no larger than the dense-time rate up to
logarithmic factors.

\phantomsection
\paragraph*{Effect of estimating the mean}\label{par:additional-mean}
The two stationary covariance estimators
(\textcolor{blue}{\ref{det0}}) and
(\textcolor{blue}{\ref{eq:lag-estimator}}) use the same pooled mean fit.
Under (C3), we estimate the mean by local smoothing or by spatial splines.
Write $q_m^\ast$ for temporal smoothness and $\gamma_\mu,q_{u,\mu}^\ast$
for spatial H\"older and spline smoothness. The mean fits use their own
resolutions $J_m,a_{\mu,n},J_{s,\mu}$, with $K_m\asymp J_m$ and
$K_{s,\mu}\asymp J_{s,\mu}^d$. Under the conditions of
\Cref{lem:first-stage-rates}, the uniform errors of the pooled, local
and spatial-spline fits are of orders $O_p(R_{\mu,n}^{\rm st})$,
$O_p(R_{\mu,n}^{\rm loc})$ and $O_p(R_{\mu,n}^{\rm sp})$, where
\begin{align*}
R_{\mu,n}^{\mathrm{st}}
&=J_m^{-q_m^\ast}
+\left[\frac{\Theta_n\log K_m}{m_n}
\left\{\frac{J_m}{\bar N_n}+
\frac{\bar N_{2,n}}{\bar N_n^2}\right\}\right]^{1/2}
+\frac{J_mB_n\left(K_m\right)\log K_m}{m_n},\\
R_{\mu,n}^{\mathrm{loc}}
&=J_m^{-q_m^\ast}+a_{\mu,n}^{\gamma_\mu}+L_n^{-1}
+\left[\frac{\ell_{\mu,n}}{m_{\mathrm{eff},n}a_{\mu,n}^d}
\left(1+\frac{J_m}{\bar N_n}\right)\right]^{1/2}
+\frac{J_mB_n\left(p_{\mu,n}\right)\ell_{\mu,n}}
{m_na_{\mu,n}^d},\\
R_{\mu,n}^{\mathrm{sp}}
&=J_{s,\mu}^{-q_{u,\mu}^\ast}+J_m^{-q_m^\ast}+L_n^{-1}
+\left[\frac{J_{s,\mu}^d\log\left(K_{s,\mu}K_m\right)}{m_{\mathrm{eff},n}}
\left(1+\frac{J_m}{\bar N_n}\right)\right]^{1/2}
\nonumber\\[-1mm]
&\qquad+
\frac{J_{s,\mu}^dJ_mB_n\left(K_{s,\mu}K_m\right)
\log\left(K_{s,\mu}K_m\right)}{m_n}.
\end{align*}
Here $\ell_{\mu,n}=\log K_m+\log\left(a_{\mu,n}^{-1}\right)$ and $p_{\mu,n}=K_m|\mathcal U_{\mu,n}|$, with $\mathcal U_{\mu,n}$ a regular $\left(a_{\mu,n}^{2d+2}/J_m\right)$-net of the fixed interior region containing the sites used in local-covariance pairs.

A local mean fit must cover the neighborhoods of both sites in each pair.
If the mean fitted at $u_0$ is used for both sites, add
$(Ca_n+\Delta_{h,n})^{\gamma_\mu}$ to $R_{\mu,n}^{\rm loc}$ unless
$Ca_n+\Delta_{h,n}=O(a_{\mu,n})$, with $\Delta_{h,n}$ as in
\Cref{lem:first-stage-rates}.

Let $r_\mu$ be the corresponding mean rate and $R_{\iota,n}$ the full
oracle rate. Under \Cref{cor:feasible-rates}, the feasible estimator has
error $O_p(R_{\iota,n}+r_\mu+r_\mu^2)$ when $r_\mu\to0$. In particular,
if $r_\mu=o(R_{\iota,n})$, replacing the true mean changes the estimate
by $o_p(R_{\iota,n})$. For the bounds based on whole curves and pairs,
see \Cref{cor:whole-unit-feasible}.

If the field has uniformly sub-Gaussian marginal tails and admits the
same local approximation, \Cref{prop:subgaussian-extension} leaves the
leading variance and approximation terms unchanged. The bounds acquire
an extra factor
$\log S_n\left(p_n\right)$ in the quadratic-score block terms and
$\sqrt{\log S_n\left(p_n\right)}$ in the first-stage block terms.

\section{Numerical details}\label{app:simulations}
\subsection{Simulation results}\label{app:simulations-m}
\Cref{tab:sim-primary,tab:sim-lag,tab:sim-local} report the errors plotted in Figures~\textcolor{blue}{\ref{fig:sim-within}}--\textcolor{blue}{\ref{fig:sim-local}}. All four tables give averages over $1000$ replications.

\begin{table}[htbp]
\centering
\caption{Simulated sup-norm errors for the within-site estimator (\textcolor{blue}{\ref{det0}}) under scenarios (D0)--(D4).}\label{tab:sim-primary}
\small

\setlength{\tabcolsep}{3pt}
\begin{tabular}{@{}l|l|l|*{6}{r|}r@{}}
\hline
\multicolumn{3}{c|}{Design}&\multicolumn{7}{c}{$m_n$}\\
\hline
Space & Time & Model & 400 & 900 & 1600 & 2500 & 3600 & 6400 & 10000\\
\hline
Sparse & Sparse & (D0) & 0.514 & 0.331 & 0.239 & 0.190 & 0.153 & 0.115 & 0.096 \\
 &  & (D1) & 0.517 & 0.339 & 0.237 & 0.195 & 0.158 & 0.114 & 0.097 \\
 &  & (D2) & 0.514 & 0.337 & 0.238 & 0.187 & 0.156 & 0.117 & 0.096 \\
 &  & (D3) & 0.502 & 0.343 & 0.240 & 0.193 & 0.156 & 0.116 & 0.096 \\
 &  & (D4) & 0.510 & 0.340 & 0.238 & 0.194 & 0.156 & 0.119 & 0.096 \\
\hline
Sparse & Dense & (D0) & 0.236 & 0.143 & 0.100 & 0.078 & 0.061 & 0.045 & 0.034 \\
 &  & (D1) & 0.245 & 0.145 & 0.103 & 0.081 & 0.064 & 0.046 & 0.036 \\
 &  & (D2) & 0.240 & 0.145 & 0.101 & 0.078 & 0.062 & 0.044 & 0.035 \\
 &  & (D3) & 0.243 & 0.145 & 0.104 & 0.081 & 0.065 & 0.046 & 0.037 \\
 &  & (D4) & 0.249 & 0.149 & 0.107 & 0.082 & 0.066 & 0.047 & 0.037 \\
\hline
Dense & Sparse & (D0) & 0.510 & 0.346 & 0.237 & 0.191 & 0.153 & 0.114 & 0.099 \\
 &  & (D1) & 0.581 & 0.486 & 0.363 & 0.333 & 0.315 & 0.286 & 0.271 \\
 &  & (D2) & 0.618 & 0.529 & 0.382 & 0.345 & 0.322 & 0.293 & 0.275 \\
 &  & (D3) & 0.626 & 0.534 & 0.410 & 0.378 & 0.351 & 0.321 & 0.301 \\
 &  & (D4) & 0.597 & 0.503 & 0.378 & 0.352 & 0.328 & 0.298 & 0.279 \\
\hline
Dense & Dense & (D0) & 0.237 & 0.143 & 0.100 & 0.079 & 0.062 & 0.044 & 0.034 \\
 &  & (D1) & 0.416 & 0.361 & 0.332 & 0.315 & 0.301 & 0.280 & 0.184 \\
 &  & (D2) & 0.440 & 0.379 & 0.351 & 0.326 & 0.309 & 0.287 & 0.189 \\
 &  & (D3) & 0.482 & 0.417 & 0.376 & 0.358 & 0.338 & 0.311 & 0.222 \\
 &  & (D4) & 0.426 & 0.381 & 0.351 & 0.329 & 0.311 & 0.297 & 0.196 \\
\hline
\end{tabular}
\end{table}

\begin{table}[htbp]
\centering
\caption{Simulated sup-norm errors for the estimator (\textcolor{blue}{\ref{eq:lag-estimator}}) at lag $(1,0)^\top$ under scenarios (D0)--(D4).}\label{tab:sim-lag}
\small

\setlength{\tabcolsep}{3pt}
\begin{tabular}{@{}l|l|l|*{6}{r|}r@{}}
\hline
\multicolumn{3}{c|}{Design}&\multicolumn{7}{c}{$m_n$}\\
\hline
Space & Time & Model & 400 & 900 & 1600 & 2500 & 3600 & 6400 & 10000\\
\hline
Sparse & Sparse & (D0) & 0.362 & 0.246 & 0.168 & 0.143 & 0.113 & 0.086 & 0.071 \\
 &  & (D1) & 0.381 & 0.254 & 0.174 & 0.143 & 0.115 & 0.088 & 0.072 \\
 &  & (D2) & 0.375 & 0.249 & 0.174 & 0.142 & 0.113 & 0.086 & 0.072 \\
 &  & (D3) & 0.377 & 0.257 & 0.176 & 0.145 & 0.116 & 0.087 & 0.073 \\
 &  & (D4) & 0.371 & 0.250 & 0.173 & 0.144 & 0.114 & 0.088 & 0.072 \\
\hline
Sparse & Dense & (D0) & 0.194 & 0.117 & 0.083 & 0.065 & 0.051 & 0.037 & 0.029 \\
 &  & (D1) & 0.201 & 0.121 & 0.087 & 0.068 & 0.054 & 0.039 & 0.031 \\
 &  & (D2) & 0.195 & 0.117 & 0.083 & 0.065 & 0.052 & 0.038 & 0.030 \\
 &  & (D3) & 0.201 & 0.123 & 0.088 & 0.068 & 0.054 & 0.040 & 0.031 \\
 &  & (D4) & 0.206 & 0.126 & 0.089 & 0.070 & 0.056 & 0.041 & 0.032 \\
\hline
Dense & Sparse & (D0) & 0.294 & 0.196 & 0.168 & 0.151 & 0.120 & 0.091 & 0.075 \\
 &  & (D1) & 0.388 & 0.323 & 0.262 & 0.237 & 0.224 & 0.195 & 0.179 \\
 &  & (D2) & 0.446 & 0.358 & 0.274 & 0.241 & 0.220 & 0.193 & 0.175 \\
 &  & (D3) & 0.475 & 0.407 & 0.323 & 0.294 & 0.272 & 0.240 & 0.217 \\
 &  & (D4) & 0.404 & 0.322 & 0.270 & 0.242 & 0.225 & 0.196 & 0.177 \\
\hline
Dense & Dense & (D0) & 0.151 & 0.090 & 0.067 & 0.064 & 0.043 & 0.037 & 0.031 \\
 &  & (D1) & 0.312 & 0.274 & 0.243 & 0.226 & 0.210 & 0.186 & 0.160 \\
 &  & (D2) & 0.341 & 0.285 & 0.249 & 0.222 & 0.206 & 0.183 & 0.160 \\
 &  & (D3) & 0.388 & 0.337 & 0.303 & 0.277 & 0.260 & 0.231 & 0.196 \\
 &  & (D4) & 0.313 & 0.277 & 0.249 & 0.227 & 0.212 & 0.189 & 0.167 \\
\hline
\end{tabular}
\end{table}

\begin{table}[htbp]
\centering
\caption{Simulated sup-norm errors for the local-kernel estimator (\textcolor{blue}{\ref{eq:lag-estimator-loc}}) at the center $u_0$ and lag $(1,0)^\top$ under scenarios (D0)--(D4).}\label{tab:sim-local}
\small

\setlength{\tabcolsep}{3pt}
\begin{tabular}{@{}l|l|l|*{6}{r|}r@{}}
\hline
\multicolumn{3}{c|}{Design}&\multicolumn{7}{c}{$m_n$}\\
\hline
Space & Time & Model & 400 & 900 & 1600 & 2500 & 3600 & 6400 & 10000\\
\hline
Sparse & Sparse & (D0) & 1.210 & 0.928 & 0.770 & 0.724 & 0.639 & 0.530 & 0.468 \\
 &  & (D1) & 1.164 & 0.890 & 0.741 & 0.718 & 0.639 & 0.541 & 0.469 \\
 &  & (D2) & 1.195 & 0.924 & 0.778 & 0.723 & 0.644 & 0.527 & 0.459 \\
 &  & (D3) & 1.169 & 0.929 & 0.764 & 0.731 & 0.646 & 0.536 & 0.469 \\
 &  & (D4) & 1.171 & 0.883 & 0.752 & 0.730 & 0.644 & 0.530 & 0.457 \\
\hline
Sparse & Dense & (D0) & 0.515 & 0.374 & 0.307 & 0.265 & 0.234 & 0.195 & 0.171 \\
 &  & (D1) & 0.499 & 0.384 & 0.320 & 0.281 & 0.256 & 0.219 & 0.183 \\
 &  & (D2) & 0.506 & 0.381 & 0.308 & 0.271 & 0.242 & 0.204 & 0.177 \\
 &  & (D3) & 0.515 & 0.396 & 0.327 & 0.291 & 0.263 & 0.226 & 0.189 \\
 &  & (D4) & 0.506 & 0.385 & 0.326 & 0.281 & 0.257 & 0.219 & 0.189 \\
\hline
Dense & Sparse & (D0) & 0.954 & 0.714 & 0.787 & 0.781 & 0.681 & 0.551 & 0.478 \\
 &  & (D1) & 0.754 & 0.676 & 0.613 & 0.426 & 0.415 & 0.405 & 0.396 \\
 &  & (D2) & 0.850 & 0.746 & 0.673 & 0.529 & 0.524 & 0.507 & 0.494 \\
 &  & (D3) & 0.911 & 0.820 & 0.751 & 0.539 & 0.516 & 0.511 & 0.491 \\
 &  & (D4) & 0.763 & 0.682 & 0.606 & 0.464 & 0.438 & 0.434 & 0.416 \\
\hline
Dense & Dense & (D0) & 0.383 & 0.270 & 0.235 & 0.252 & 0.187 & 0.190 & 0.178 \\
 &  & (D1) & 0.376 & 0.349 & 0.336 & 0.326 & 0.319 & 0.313 & 0.302 \\
 &  & (D2) & 0.456 & 0.415 & 0.398 & 0.379 & 0.371 & 0.352 & 0.339 \\
 &  & (D3) & 0.463 & 0.444 & 0.429 & 0.417 & 0.407 & 0.400 & 0.379 \\
 &  & (D4) & 0.395 & 0.371 & 0.354 & 0.331 & 0.325 & 0.313 & 0.309 \\
\hline
\end{tabular}
\end{table}

Under (D1) we compared the local-kernel and spatial-spline estimators
(\textcolor{blue}{\ref{eq:lag-estimator-loc}}) and
(\textcolor{blue}{\ref{det4}}) for the first five sample sizes.
In each replication we took the largest sup-norm error over the $25$ locations in $\{0.2,0.35,0.5,0.65,0.8\}^2$ for each estimator.
For (\textcolor{blue}{\ref{det4}}), we used cubic B-splines with $J_s=\left\lceil 0.2\,m_{\mathrm{cal},n}^{1/4}\right\rceil$. For $J_m$ and $J_c$ we replaced $m_{\mathrm{cal},n}\rho_n^2$ in the local-kernel rule of \MainCref{sec:sim-local} by $m_{\mathrm{cal},n}/(J_s+4)^2$. We evaluated the fitted mean at each site. The lag bandwidth for (\textcolor{blue}{\ref{det4}}) was $0.49$ on the sparse grid and $0.75m_n^{-1/4}$ on the dense grid.

On the sparse grid the spatial-spline estimator gives smaller errors at all five sample sizes when observations are sparse in time (\Cref{tab:local-methods}). With dense temporal sampling it gives smaller errors only at $m_n=2500$ and $3600$. On the dense grid the local-kernel estimator gives smaller errors at all five sample sizes for both temporal sampling designs.

\begin{table}[htbp]
\centering
\caption{Simulated sup-norm errors for the local-kernel and spatial-spline estimators over 25 locations at lag $(1,0)^\top$ under (D1).}\label{tab:local-methods}
\small

\setlength{\tabcolsep}{3.6pt}
\begin{tabular}{l|l|r|r|r|r|r}
\hline
\multicolumn{2}{l|}{} & \multicolumn{5}{c}{Number of sites $m_n$}\\
\cline{3-7}
Space--time&Estimator&400&900&1600&2500&3600\\
\hline
Sparse--Sparse&Local kernel&2.690&1.961&1.539&1.448&1.238\\
&Spatial spline&2.246&1.648&1.266&0.921&0.718\\
Sparse--Dense&Local kernel&0.907&0.658&0.543&0.471&0.423\\
&Spatial spline&1.020&0.781&0.576&0.453&0.369\\
Dense--Sparse&Local kernel&1.819&1.554&1.436&0.795&0.770\\
&Spatial spline&4.281&1.969&1.648&1.463&0.792\\
Dense--Dense&Local kernel&0.641&0.613&0.594&0.579&0.574\\
&Spatial spline&1.204&0.818&0.774&0.758&0.736\\
\hline
\end{tabular}
\end{table}

\subsection{California stream nitrate}\label{app:nitrate}
We obtained dissolved-nitrate concentrations at California stream sites for 2021--2023 from the National Water Information System through the Water Quality Portal (WQP) \citep{WQP2021}. We retained accepted measurements for U.S. Geological Survey parameter 00618, reported in mg/L as nitrogen, and averaged repeated measurements at the same site on the same day. The 122 sites contributed 439 observations, with 1--28 observations per site and a median of three.

We treated each site as a single seasonal curve, pairing observations by site regardless of year. We fitted a common seasonal mean to $\log(1+Y)$, where $Y$ denotes nitrate concentration. We used four cubic B-spline basis functions without interior knots for the mean and for each time argument of the second moment. All sites contributed to the mean fit. The 31 sites with a single observation contributed no pairs, leaving 2478 ordered pairs at 91 sites for the estimator in \MainEqref{det0}. Of these pairs, 1322 were formed from observations in different years.

Despite the relatively large number of contributing sites,
the site with the largest number of observations alone
accounts for $28\cdot 27=756$ of the 2478 ordered pairs
(30.5\%). This illustrates how heterogeneous observation
counts can lead to a substantial concentration of pair
weights at individual sites and motivates
\MainCref{ass:counts}.

\begin{figure}[htbp]
\centering
\includegraphics[width=.96\textwidth]{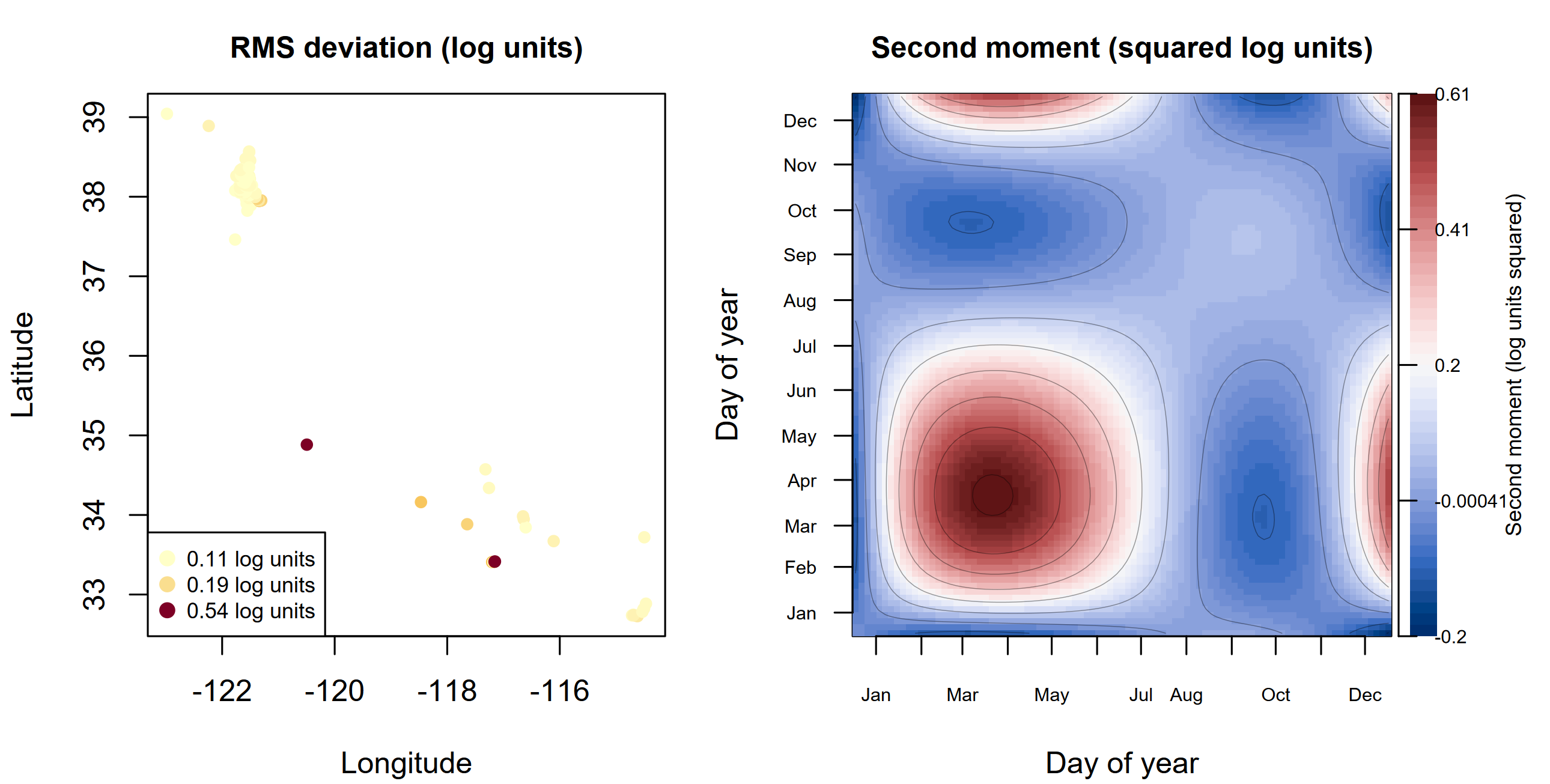}
\caption{California stream nitrate (WQP/USGS), 2021--2023. Left: sites colored by the root mean squared deviation from the fitted statewide mean. Right: estimated second moment of the deviations for each pair of days. Both panels use the $\log(1+Y)$ scale.}\label{fig:supp-application-wqp}
\end{figure}

\begin{samepage}
On the log scale, the estimated mean squared deviation from the statewide mean (\Cref{fig:supp-application-wqp}) falls from $0.612$ in early April to $0.053$ in mid-August. The surface ranges from $-0.205$ to $0.612$. Its diagonal is slightly negative in early January and again towards the end of the year.
\par
\end{samepage}

\subsection{Additional simulations}\label{app:simulations-meff}
We repeated the experiment under (D1) with $m_n=10000$ to study how the distributions of the coefficients and measurement errors affect the three estimators in \Cref{tab:sim-primary,tab:sim-lag,tab:sim-local}. We varied one distribution at a time, using Gaussian, uniform, Laplace and $t_5$ variables standardized to have mean zero and variance one. The Laplace and $t_5$ distributions are not sub-Gaussian.

To generate the coefficients $(\xi_{1r},\ldots,\xi_{m_n,r})^\top$ for each $r$, we applied a fixed linear transformation to independent random variables. In \Cref{tab:cov-sim-robustness-latent} we varied the distribution of these independent variables, keeping the covariance of the coefficients unchanged. The clearest difference occurs for the within-site estimator on the sparse grid. With sparse time sampling its error increases from $0.097$ to $0.140$ when we replace the Gaussian variables by standardized $t_5$ variables, whereas the fixed-lag error changes from $0.073$ to $0.074$.

\begin{table}[htbp]
\centering
\caption{Simulated sup-norm errors under (D1) for $m_n=10000$ and four distributions of the independent variables used to generate the coefficients. The measurement errors are Gaussian with standard deviation $0.3$.}\label{tab:cov-sim-robustness-latent}
\small

\setlength{\tabcolsep}{4.2pt}
\begin{tabular}{l|l|r|r|r|r}
\hline
Space--time&Estimator&Gaussian&Uniform&Laplace&$t_5$\\
\hline
Sparse--Sparse&Within-site&0.097&0.082&0.127&0.140\\
&Fixed lag&0.073&0.073&0.072&0.074\\
&Local kernel&0.461&0.462&0.473&0.472\\
Sparse--Dense&Within-site&0.036&0.031&0.046&0.053\\
&Fixed lag&0.031&0.031&0.031&0.031\\
&Local kernel&0.185&0.184&0.186&0.189\\
Dense--Sparse&Within-site&0.273&0.272&0.274&0.275\\
&Fixed lag&0.180&0.177&0.179&0.178\\
&Local kernel&0.395&0.392&0.390&0.390\\
Dense--Dense&Within-site&0.186&0.182&0.186&0.185\\
&Fixed lag&0.162&0.158&0.161&0.160\\
&Local kernel&0.299&0.302&0.301&0.305\\
\hline
\end{tabular}
\end{table}

In \Cref{tab:cov-sim-robustness-error-hom,tab:cov-sim-robustness-error-het} we varied the distribution of the measurement errors and kept the coefficients Gaussian. The errors of all three estimators changed little for either choice of $\sigma(s,t)$.

\begin{table}[htbp]
\centering
\caption{Simulated sup-norm errors under (D1) at $m_n=10000$. Measurement errors with constant standard deviation $0.3$ and Gaussian coefficients.}\label{tab:cov-sim-robustness-error-hom}
\small

\setlength{\tabcolsep}{4.2pt}
\begin{tabular}{l|l|r|r|r|r}
\hline
Space--time&Estimator&Gaussian&Uniform&Laplace&$t_5$\\
\hline
Sparse--Sparse&Within-site&0.096&0.096&0.097&0.097\\
&Fixed lag&0.072&0.072&0.072&0.073\\
&Local kernel&0.463&0.460&0.468&0.465\\
Sparse--Dense&Within-site&0.036&0.036&0.036&0.036\\
&Fixed lag&0.031&0.031&0.031&0.031\\
&Local kernel&0.186&0.182&0.184&0.183\\
Dense--Sparse&Within-site&0.272&0.270&0.271&0.272\\
&Fixed lag&0.177&0.178&0.177&0.178\\
&Local kernel&0.388&0.385&0.397&0.394\\
Dense--Dense&Within-site&0.185&0.183&0.185&0.185\\
&Fixed lag&0.160&0.158&0.162&0.161\\
&Local kernel&0.297&0.303&0.305&0.292\\
\hline
\end{tabular}
\end{table}

\begin{table}[htbp]
\centering
\caption{Simulated sup-norm errors under (D1) at $m_n=10000$. Measurement errors with standard deviation $0.3\{1+0.5\sin(\pi t)\}$ and Gaussian coefficients.}\label{tab:cov-sim-robustness-error-het}
\small

\setlength{\tabcolsep}{4.2pt}
\begin{tabular}{l|l|r|r|r|r}
\hline
Space--time&Estimator&Gaussian&Uniform&Laplace&$t_5$\\
\hline
Sparse--Sparse&Within-site&0.097&0.098&0.097&0.097\\
&Fixed lag&0.073&0.073&0.073&0.073\\
&Local kernel&0.469&0.471&0.472&0.472\\
Sparse--Dense&Within-site&0.035&0.036&0.036&0.036\\
&Fixed lag&0.031&0.031&0.031&0.031\\
&Local kernel&0.184&0.184&0.185&0.186\\
Dense--Sparse&Within-site&0.276&0.270&0.273&0.272\\
&Fixed lag&0.180&0.179&0.180&0.177\\
&Local kernel&0.392&0.396&0.394&0.389\\
Dense--Dense&Within-site&0.184&0.184&0.186&0.185\\
&Fixed lag&0.159&0.160&0.162&0.160\\
&Local kernel&0.301&0.302&0.299&0.298\\
\hline
\end{tabular}
\end{table}

To vary the number of observations per curve, we replaced $m_n$ by $m_{\mathrm{cal},n}$ in the two ranges for $N_i$ in \MainCref{sec:sim-results}. This reduces the number of observations per curve on the dense grid under (D1)--(D4).

\begin{figure}[htbp]
\centering
\includegraphics[width=.84\textwidth]{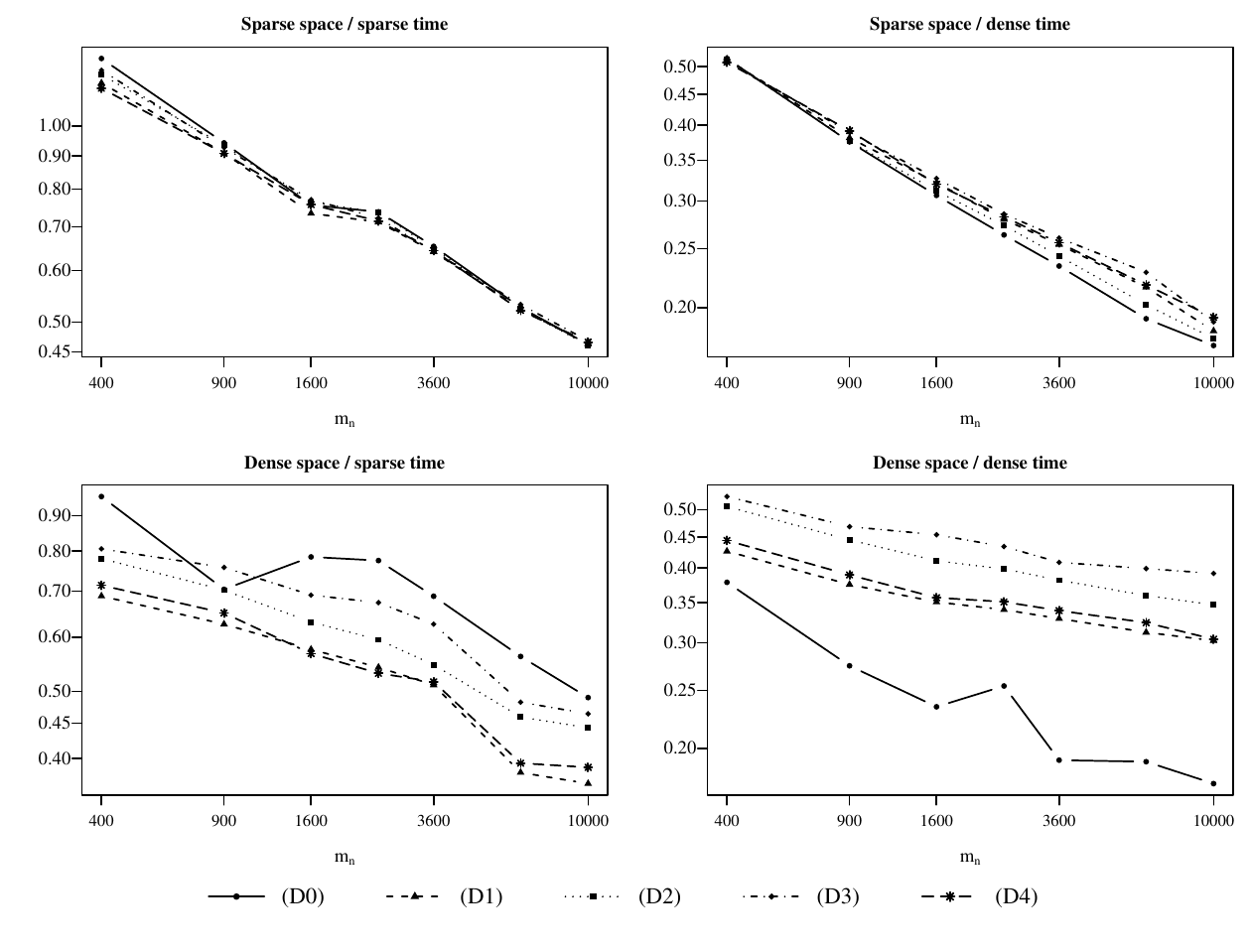}
\caption{Simulated sup-norm errors for the local-kernel estimator (\textcolor{blue}{\ref{eq:lag-estimator-loc}}) at $u_0=(0.5,0.5)^\top$ and $h_0=(1,0)^\top$ under (D0)--(D4), with the range of $N_i$ based on $m_{\mathrm{cal},n}$.}\label{fig:sim-local-counts}
\end{figure}

\Cref{fig:sim-local-counts} shows the results for the local-kernel estimator. On the dense grid with $10000$ sites, the effect of taking fewer observations per curve differed across estimators (\Cref{tab:sim-counts-ratios}). In the sparse time regime the local-kernel error decreased by about 6--10\%, whereas the within-site and fixed-lag errors increased by about 3--6\% and 1--2\%, respectively. In the dense time regime all changes were at most about 4\% in absolute value.

\begin{table}[htbp]
\centering
\caption{Ratios of simulated sup-norm errors on the dense grid with $10000$ sites. The numerator uses the ranges for $N_i$ based on $\sqrt{m_n}$ and the denominator those based on $m_n$.}\label{tab:sim-counts-ratios}
\small

\setlength{\tabcolsep}{5pt}
\begin{tabular}{l|l|r|r|r|r}
\hline
Time&Estimator&(D1)&(D2)&(D3)&(D4)\\
\hline
Sparse&Within-site&1.06&1.06&1.03&1.06\\
&Fixed lag&1.02&1.02&1.02&1.01\\
&Local kernel&0.93&0.90&0.94&0.93\\
Dense&Within-site&1.04&1.02&1.02&1.03\\
&Fixed lag&1.01&1.01&1.01&1.01\\
&Local kernel&1.00&1.02&1.03&0.98\\
\hline
\end{tabular}

\end{table}

\subsection{Estimation of the second moment within a site}\label{app:common-fit}
Let $m_0$ denote the population least-squares spline for the pooled observations and put $d_i(t)=m(S_i,t)-m_0(t)$. Under the common i.i.d. time design, the second moment about $m_0$, weighted by the number of ordered pairs at each site, is
\begin{equation}\label{eq:application-estimand-supp}
G_n^{\left(m_0\right)}\left(t,t'\right)=
\frac1{M_{2,n}}\sum_i\left(N_i\right)_2
\left\{C_{ii}\left(t,t'\right)+d_i\left(t\right)d_i\left(t'\right)\right\}.
\end{equation}
If $m(S_i,\cdot)=m_0$ and $C_{ii}=G$ at every site, this reduces to $G$. Differences between the site means and the regional mean contribute through $d_i(t)d_i(t')$.

Conditional on the observation times and treating $m_0$ as known, put
$$
 x_{ijk}=b_{ij}\otimes b_{ik},\qquad
 \eta_{ijk}=C_{ii}(T_{ij},T_{ik})+d_i(T_{ij})d_i(T_{ik}),
 \qquad j\ne k,
$$
where $b_{ij}=\bB_c(T_{ij})$. The corresponding spline coefficients solve
$$
 Q\btheta=r,\qquad
 Q=\frac1{M_{2,n}}\sum_i\sum_{j\ne k}x_{ijk}x_{ijk}^\top,\qquad
 r=\frac1{M_{2,n}}\sum_i\sum_{j\ne k}x_{ijk}\eta_{ijk}.
$$
When $Q$ is nonsingular, the fitted surface is $\bB_c^{(2)}(t,t')^\top Q^{-1}r$. If all sites share the same observation dates, this is the empirical tensor-spline projection of \eqref{eq:application-estimand-supp}. Averaging the normal equations over a common i.i.d. time design gives the population projection.

In the data analyses we replaced $\eta_{ijk}$ by $\hat R_{ij}\hat R_{ik}$, where $\hat R_{ij}=Y_{ij}-\hat m(S_i,T_{ij})$. We computed the two sums separately for each site using the identities
\begin{align*}
\sum_{j\ne k}\left(b_{ij}\otimes b_{ik}\right)\left(b_{ij}\otimes b_{ik}\right)^\top
&=
\left(\sum_jb_{ij}b_{ij}^\top\right)\otimes
\left(\sum_kb_{ik}b_{ik}^\top\right)
-\sum_j\left(b_{ij}\otimes b_{ij}\right)\left(b_{ij}\otimes b_{ij}\right)^\top,\\
\sum_{j\ne k}\left(b_{ij}\otimes b_{ik}\right)\hat R_{ij}\hat R_{ik}
&=
\left(\sum_jb_{ij}\hat R_{ij}\right)\otimes
\left(\sum_kb_{ik}\hat R_{ik}\right)
-\sum_j\left(b_{ij}\otimes b_{ij}\right)\hat R_{ij}^2.
\end{align*}
We replaced $Q$ by $Q+\lambda I$, where $\lambda=10^{-7}\max\{1,\operatorname{mean}|\operatorname{diag}(Q)|\}$.
With the knots determined by the observed times, we evaluated the symmetrized estimate $\left\{\hat G(t,t')+\hat G(t',t)\right\}/2$. Since the fit is not constrained to be positive semidefinite, its diagonal can be negative.

For the North Atlantic analysis, consider two cells $i$ and $k$ at the same
latitude, with cell $k$ half a degree east of cell $i$. With $m_0$ and $d_i$
as in \eqref{eq:application-estimand-supp}, the same-day cross-moment is
$$
 \E\{[X(S_i,t)+d_i(t)][X(S_k,t)+d_k(t)]\}
 = C_{ik}(t,t)+d_i(t)d_k(t).
$$

\section{Technical lemmas}\label{app:technical}
We use the observation model and \Cref{ass:design,ass:time}.
The local approximation arguments use \Cref{ass:process} and the score
quantities in \Cref{app:local-results}. The alternative
moment conditions are stated in \Cref{prop:subgaussian-extension}.

\begin{lemma}\label{app:projections}
For each criterion in \MainCref{sec:problem}, let $\hat Q$ and $\hat r^\circ$
be the weighted averages of the basis outer product and of the basis
times the oracle residual product, respectively. Put $Q=\E\hat Q$ and
$\theta=Q^{-1}\E\hat r^\circ$ when $Q$ is nonsingular.
Then $\E\left(\hat r^\circ-\hat Q\theta\right)=0$.
For independent $T_1,T_2$ with density $f_T$, the within-site, fixed-lag
and local-kernel fits have
the same time Gram matrix
$$
Q_{G,J_c}=\E\left\{\bB_c^{\left(2\right)}\left(T_1,T_2\right)\bB_c^{\left(2\right)}\left(T_1,T_2\right)^\top\right\}.
$$
Their population fits $G_{J_c}$, $C_{h_0,J_c}$ and $C_{u_0,h_0,J_c}$
are the $L^2(f_T\otimes f_T)$ tensor-spline projections of $G$ and of
the following two weighted covariances, respectively:
\begin{align*}
\bar C_n\left(h_0,t,t'\right)
&=\frac1{M_n(h_0)}\sum_{i\ne k}
W_{ik}\left(h_0\right)N_iN_k C_{ik}\left(t,t'\right),\\
\bar C_n\left(u_0,h_0,t,t'\right)
&=\frac1{M_n(u_0,h_0)}
\sum_{i\ne k}W_i\left(u_0\right)W_{ik}\left(h_0\right)N_iN_k C_{ik}\left(t,t'\right).
\end{align*}
In particular,
\begin{equation}\label{eq:G-orthogonality}
\E\!\left[\bB_c^{\left(2\right)}\left(T_1,T_2\right)
\left\{G\left(T_1,T_2\right)-G_{J_c}\left(T_1,T_2\right)\right\}\right]=0.
\end{equation}
For the spatial spline, the population normal equations are $\btheta_{h_0,J_s,J_c}^{\mathrm{sp}}=Q_{\mathrm{sp}}^{-1}r_{\mathrm{sp}}$ with
\begin{align*}
Q_{\mathrm{sp}}
&=\frac1{M_n(h_0)}\sum_{i\ne k}W_{ik}\left(h_0\right)N_iN_k
\left\{\bA_{J_s}\left(U_i\right)\bA_{J_s}\left(U_i\right)^\top\right\}\otimes Q_{G,J_c},\\
r_{\mathrm{sp}}
&=\frac1{M_n(h_0)}\sum_{i\ne k}W_{ik}\left(h_0\right)N_iN_k
\E\!\left[
\left\{\bA_{J_s}\left(U_i\right)\otimes\bB_c^{\left(2\right)}\left(T_1,T_2\right)\right\}
C_{ik}\left(T_1,T_2\right)
\right].
\end{align*}
\end{lemma}
\begin{proof}
Each product uses distinct observations. Conditional on the times,
its expectation is therefore $G$ or $C_{ik}$ at the two times.
Integration gives the stated normal equations, since the times in each
pair have joint density $f_T\otimes f_T$.
\end{proof}
\begin{lemma}\label{lem:shell-count}
Under \MainCref{ass:design}, uniformly in $i$ and integers $r\ge0$,
$$
\#\left\{k:r\le\left\|S_k-S_i\right\|_2<r+1\right\}
\le C\delta_n^{-d}\left(1+r\right)^{d-1}.
$$
More generally, for a fixed $k:\left[0,\infty\right)\to\left[0,1\right]$ with $k\left(0\right)=1$,
$$
 \max_i\sum_j k\left(\left\|S_i-S_j\right\|\right)
 \le C\delta_n^{-d}\sum_{r\ge0}\left(1+r\right)^{d-1}
                    \sup_{r\le x<r+1}k\left(x\right).
$$
If this series is finite, the row sum is $O\left(\delta_n^{-d}\right)$.
If, in addition, \MainCref{ass:full-dimensional} holds and $k$ is bounded
below by a positive constant near zero, the maximum row sum is of order
$\delta_n^{-d}$. For the exponential kernel of
\Cref{ass:process}, this gives
$\Theta_n\le C\delta_n^{-d}$, $m_{\mathrm{eff},n}\ge cV_n$, with
matching orders under full-dimensional expansion.
For independent curves, $\Theta_n=1$.
\end{lemma}
\begin{proof}
Distinct sites occupy distinct design cells. Cells meeting a shell lie
in its $O\left(\delta_n\right)$-enlargement, whose volume is at most
$C\left(1+r\right)^{d-1}$. Division by the cell volume and summation prove the
upper bounds. If $\delta_n\asymp1$, the diagonal term $k(0)=1$ gives
the matching lower bound. If $\delta_n\to0$, a fixed ball about a site
near the center of the expanding rectangle contains at least
$c\delta_n^{-d}$ complete occupied cells, even when its radius is
chosen small enough that $k$ is bounded away from zero throughout the ball. In general,
$m_n\asymp\prod_r\left(1+L_{r,n}/\delta_n\right)\gtrsim V_n\delta_n^{-d}$.
Together with the upper bound on $\Theta_n$, this gives
$m_{\mathrm{eff},n}\gtrsim V_n$. Under full-dimensional growth,
$m_n\asymp V_n\delta_n^{-d}$; the row-sum lower bound then gives the matching order.
\end{proof}

\begin{lemma}\label{lem:Bspline-basic}
For normalized fixed-order splines on a quasi-uniform mesh, $K_J\asymp J$ and the nonnegative basis vector has unit $\ell^1$ norm and at most $p$ nonzero entries. Its tensor square has unit $\ell^1$ norm and at most $p^2$ active entries. For $p\ge2$, the one-variable $\ell^1$ increment is at most $CJ|t-s|$; the tensor increment is at most $CJ\left(|t-s|+|t'-s'|\right)$.
\end{lemma}
\begin{proof}
Use partition of unity, local support and the B-spline derivative recurrence \citep{deBoor2001}: on each knot interval the sum of absolute derivatives is $O\left(J\right)$. For the tensor increment change one argument at a time.
\end{proof}

\begin{lemma}\label{lem:gram-pop}
Let $Q_{m,J}=\E\{\bB_J(T)\bB_J(T)^\top\}$ for $T\sim f_T$, and use the tensor Gram $Q_{G,J}$ from \Cref{app:projections}. Then
\begin{align*}
\lambda_{\min}\left(Q_{m,J}\right)&\asymp\lambda_{\max}\left(Q_{m,J}\right)\asymp J^{-1},
\qquad\oinf{Q_{m,J}^{-1}}\le CJ,\\
\lambda_{\min}\left(Q_{G,J}\right)&\asymp\lambda_{\max}\left(Q_{G,J}\right)\asymp J^{-2},
\qquad\oinf{Q_{G,J}^{-1}}\le CJ^2.
\end{align*}
\end{lemma}
\begin{proof}
The density bounds make the quadratic forms equivalent to the $L^2$ norm of the corresponding spline.  Quasi-uniform spline stability gives the eigenvalue orders.  The one-dimensional matrix $Q_{m,J}$ is uniformly banded after rescaling, so exponential off-diagonal decay of its inverse yields the first row-sum bound \citep{DemkoMossSmith1984}.  Independence of $T_1,T_2$ gives $Q_{G,J}=Q_{m,J}\otimes Q_{m,J}$; hence $\lVert Q_{G,J}^{-1}\rVert_\infty=\lVert Q_{m,J}^{-1}\rVert_\infty^2=O\left(J^2\right)$.
\end{proof}

\begin{lemma}\label{lem:spatial-inverse}
If the spatial Gram matrix $Q_s$ in \Cref{ass:spatial-spline-cov-design}
has eigenvalues of order $J_s^{-d}$, then
$\oinf{Q_s^{-1}}\lesssim J_s^d$ and
$\oinf{(Q_s\otimes Q_{G,J_c})^{-1}}\lesssim J_s^dJ_c^2$.
\end{lemma}
\begin{proof}
The symmetric matrix $J_s^dQ_s$ has spectrum in a fixed interval
$[c,C]\subset(0,\infty)$. By \citet[Theorem~3.4]{BenziRazouk2007}
with $f(z)=1/z$, its inverse entries decay exponentially in graph distance.
By local support, at most $O((1+r)^d)$ indices are within distance $r$
of any index. Summing and rescaling gives the first bound.
The second follows from \Cref{lem:gram-pop}.
\end{proof}

\begin{lemma}\label{app:within-scores}
In \Cref{app:projections}, let $\left\|Q^{-1}\right\|_\infty\le C\kappa$ in row-sum
norm, $g$ be the largest absolute entry of $\hat Q-Q$, and
$S=\hat r^\circ-\hat Q\theta$. On $\left\|Q^{-1}\left(\hat Q-Q\right)\right\|_\infty\le1/2$,
$$
 \left\|\hat Q^{-1}\right\|_\infty\le 2\left\|Q^{-1}\right\|_\infty,\qquad
 \left\|\hat Q^{-1}-Q^{-1}\right\|_\infty\le C\kappa^2 g ,
$$
and the fitted surface differs from its population projection by at most
$C\kappa\|S\|_\infty$ uniformly. If each basis coordinate has population
mass $O(\kappa^{-1})$ and a spline approximates the conditional product
means on the weighted support to within $b$, its distance from the
population projection is $O(b)$.
\end{lemma}
\begin{proof}
Fixed order gives $O(1)$ nonzero entries per row, so the perturbation
has row-sum norm $O(g)$ and the event has probability tending to one
if $\kappa g=o_p(1)$. The inverse bounds follow by the Neumann series
and the resolvent identity. Apply partition of unity to
$\hat\theta^\circ-\theta=\hat Q^{-1}S$.
For the approximating spline, the population normal equations have
error $O(b/\kappa)$ in each coordinate. Multiplication by $Q^{-1}$
and partition of unity give the last assertion.
\end{proof}

We use $S_n\left(p_n\right)$ from \MainCref{sec:common-rates}
and $b_n\left(p_n\right)$, $B_n\left(p_n\right)$, and $R_n$
from \Cref{app:local-results}. The approximation radius is
$r_n\left(p_n\right)=A\log S_n\left(p_n\right)$.

A score of coefficient mass $h$ is a linear combination of terms $R_\alpha$, $R_\alpha R_\beta$, and uniformly bounded functions of observation times, such that the sum of absolute coefficients is at most $h$ for every time realization. The products include squares ($\alpha=\beta$). Coefficients may have either sign. Projection functions used below are uniformly bounded by population Gram stability and bounded covariance targets.

\begin{lemma}\label{lem:innovation-moments}
Let $\left(\xi_\nu\right)$ satisfy the independent bounded-or-normal innovation condition in \Cref{ass:process}. If $A=A^\top$, $b$ is deterministic, and $\|A\|_F+\|b\|_2\le Ch$, then, for
$$
 Q=\xi^\top A\xi-\operatorname{tr} A+b^\top\xi,
$$
and every integer $k\ge2$,
\begin{equation}\label{eq:innovation-moment}
 \E|Q|^k\le k!\left(C_1h\right)^{k-2}C_2\Var Q.
\end{equation}
The constants are dimension-free. The result extends to the $L^2$ limits arising from finitely many observed values with infinite innovation expansions.
\end{lemma}
\begin{proof}
Write
$$
 Q=O+D,\quad O=\sum_{i\ne j}A_{ij}\xi_i\xi_j,
 \quad D=\sum_i U_i,
 \quad U_i=A_{ii}\left(\xi_i^2-1\right)+b_i\xi_i.
$$
Independence and centering give $\Cov\left(O,D\right)=0$ without symmetry. Thus
\begin{equation}\label{eq:variance-orthogonal}
 v_O=\Var O=2\left\|A-\operatorname{diag} A\right\|_F^2,\quad
 v_D=\sum_i\Var U_i,\quad \Var Q=v_O+v_D.
\end{equation}
Uniform fourth moments imply $v_O+v_D\le Ch^2$.

Let $A_0=A-\operatorname{diag} A$. Its diagonal vanishes and the innovations are independent, centered and uniformly sub-Gaussian. Integrating the Hanson--Wright bound of \citet[Theorem~1.1]{RudelsonVershynin2013} gives
$$
 \|O\|_k\le C\left(\sqrt{k}\left\|A_0\right\|_F+k\left\|A_0\right\|_{\rm op}\right)\le Ck\sqrt{v_O}.
$$
Since $\sqrt{v_O}\le Ch$ and $k^k\le \mathrm{e}^kk!$, $\E|O|^k\le k!\left(Ch\right)^{k-2}Cv_O$.

For a bounded innovation, $|U_i|\le C\left(|A_{ii}|+|b_i|\right)\le Ch$, so
$\E|U_i|^k\le\left(Ch\right)^{k-2}\Var U_i$.
For a normal innovation,
$\Var U_i=2A_{ii}^2+b_i^2$ and scalar Gaussian moments give
$\left\|U_i\right\|_k\le Ck\sqrt{\Var U_i}$; this gives the same factorial estimate. By independence and the power-series expansion of the moment-generating function,
$$
 \log\E \mathrm{e}^{tD}\le \frac{C v_Dt^2}{1-Ch|t|},\qquad |t|<\left(Ch\right)^{-1}.
$$
Take $t=c/h$ with sufficiently small fixed $c$. Because $v_D\le Ch^2$,
$$
 \E\cosh\left(tD\right)-1\le C v_D/h^2.
$$
Every coefficient of the even power series is nonnegative. Therefore, for even $k\ge2$,
$\E|D|^k\le k!\left(Ch\right)^{k-2}C v_D$.
Cauchy--Schwarz between the two adjacent even moments proves the same estimate for odd $k$. Finally use $|O+D|^k\le2^{k-1}\left(|O|^k+|D|^k\right)$ and \eqref{eq:variance-orthogonal}.

For infinite expansions, truncate the innovation indices. Independent sub-Gaussian linear sums converge in every fixed $L^q$ whenever their coefficient tails converge in $\ell^2$. Thus every finite sum of observed products converges in $L^k$, as well as in $L^2$. Passing to the limit preserves both sides of \eqref{eq:innovation-moment}.
\end{proof}

\begin{lemma}\label{lem:score-moments}\label{prop:bounded-block}
Under \Cref{ass:process}, every centered score $S$ of coefficient mass at most $h$ satisfies
\begin{equation}\label{eq:score-factorial}
 \E|S|^k\le k!\left(Ch\right)^{k-2}C\Var S,\qquad k\ge2.
\end{equation}
The same statement holds for the localized scores, with constants independent of the localization radius, the number of observations, and temporal rank.
\end{lemma}
\begin{proof}
In the linear-innovation case condition on all observation times in the score. The observed residuals have the representation $R_\alpha=l_\alpha^\top\xi$ with $\left\|l_\alpha\right\|_2\le C$. The centered conditional polynomial is $Q$ in Lemma~\ref{lem:innovation-moments}, because each product contributes a rank-one matrix with Frobenius norm at most $C$, multiplied by its coefficient. Hence $\|A\|_F+\|b\|_2\le Ch$.

In the bounded-field case condition on the observation times and on the latent field values in the score. The remaining polynomial is in independent measurement errors, with coefficients having the same bound: every latent value and every noise scale is bounded. In either case let $\mathcal A$ denote this conditioning sigma field and decompose
$$
 S=Q+U,\qquad Q=S-\E\left(S\mid\mathcal A\right),\quad U=\E\left(S\mid\mathcal A\right).
$$
The deterministic projection terms and all conditional residual means/covariances are bounded, so $|U|\le Ch$ and $\E U=0$. The preceding lemma gives
$$
 \E\left(|Q|^k\mid\mathcal A\right)
 \le k!\left(Ch\right)^{k-2}C\Var\left(S\mid\mathcal A\right).
$$
Also $\E|U|^k\le\left(Ch\right)^{k-2}\Var U$. Combining these estimates and using
$$
 \Var S=\E\Var\left(S\mid\mathcal A\right)+\Var\left\{\E\left(S\mid\mathcal A\right)\right\}
$$
proves \eqref{eq:score-factorial}.
\end{proof}

For a centered anchor score $Z_{i,a}$, let $l_{i,a}$ bound its
coefficient mass uniformly over the observation times, with
$\sup_{a\le p_n}\sum_i l_{i,a}\le C$.
\begin{lemma}\label{lem:score-localization}
Replace $X$ by $X^{\left[r\right]}$ in each score and center the new score separately. Write the result as $Z^{\left[r\right]}_{i,a}$. Then
\begin{align}
 \left\|Z_{i,a}\right\|_2+\left\|Z^{\left[r\right]}_{i,a}\right\|_2&\le Cl_{i,a},\label{eq:score-L2}\\
 \left\|Z_{i,a}-Z^{\left[r\right]}_{i,a}\right\|_2&\le C\mathrm{e}^{-cr}l_{i,a}.\label{eq:score-L2-error}
\end{align}
If
$$
 v=\max_a\sum_{i,j}|\Cov\left(Z_{i,a},Z_{j,a}\right)|,
$$
then the corresponding absolute covariance sum of the localized scores is at most $v+C\mathrm{e}^{-cr}$, and
\begin{equation}\label{eq:max-local-error}
 \max_a\left|\sum_i\left(Z_{i,a}-Z^{\left[r\right]}_{i,a}\right)\right|
 =O_p\left(\sqrt{p_n}\,\mathrm{e}^{-cr}\right).
\end{equation}
\end{lemma}
\begin{proof}
Uniform $L^4$ residual bounds hold at every deterministic time. For any two residuals,
$$
 \left\|R_\alpha R_\beta-R^{\left[r\right]}_\alpha R^{\left[r\right]}_\beta\right\|_2
 \le\left\|R_\alpha-R^{\left[r\right]}_\alpha\right\|_4\left\|R_\beta\right\|_4
 +\left\|R^{\left[r\right]}_\alpha\right\|_4\left\|R_\beta-R^{\left[r\right]}_\beta\right\|_4
 \le C\mathrm{e}^{-cr}.
$$
The same calculation covers squares; linear terms are easier. Integrating over independent random times, summing absolute coefficients, and centering proves \eqref{eq:score-L2}--\eqref{eq:score-L2-error}. For each pair of centered scores, the difference of covariances is at most $C\mathrm{e}^{-cr}l_{i,a}l_{j,a}$ by Cauchy--Schwarz. Sum over $i,j$. Finally each coordinate's summed error has $L^2$ norm at most $C\mathrm{e}^{-cr}$; summing its squared tail bound over $p_n$ coordinates proves \eqref{eq:max-local-error}.
\end{proof}

\begin{lemma}\label{prop:block-max}
Let $Z_{i,a}$, $a\le p_n$, be centered normalized linear, quadratic,
or bounded time-only scores. A score anchored at $i$ uses only the
observations at that anchor and its positive-weight partners. Suppose its
coefficient mass is bounded uniformly over the observation-time design by a deterministic $l_{i,a}$, with
$\sup_{a\le p_n}\sum_i l_{i,a}\le C$ and $\max_{i,a}l_{i,a}\le\lambda_n$. Define
$v_n=\max_a\sum_{i,j}|\Cov\left(Z_{i,a},Z_{j,a}\right)|$.
Under \Cref{ass:process},
\begin{equation}\label{eq:block-max}
\max_{a\le p_n}\left|\sum_iZ_{i,a}\right|
=O_p\left\{
\sqrt{v_n\log\left(\mathrm{e}+p_n\right)}
+B_n\left(p_n\right)\lambda_n\log\left(\mathrm{e}+p_n\right)
+S_n^{-5}\right\}.
\end{equation}
The last term is absent in the independent-site case.
\end{lemma}
\begin{proof}
In the local-input case, partition space into cubes of side $b_n$
and color their indices modulo four in each coordinate. A truncated
anchor score depends on observation variables at its anchor and partners,
and on inputs within distance $r_n$ of those sites. Distinct
same-color cubes have disjoint enlarged influence sets. Their block
scores are therefore independent. Each cube contains at most $B_n$
anchors, so each coordinate of a block has coefficient mass at most $B_n\lambda_n$.

By \Cref{lem:score-moments}, the block scores have factorial
moment bounds with this envelope. By
\Cref{lem:score-localization}, the sum of their variances in each color
is at most $v_n+CS_n^{-12}$. Expanding the moment generating functions
of the independent centered blocks yields
\begin{align*}
\log\E\exp\left(t\sum_r S_r\right)
\le
\frac{C\left(v_n+S_n^{-12}\right)t^2}
 {1-CB_n\lambda_n|t|},\qquad CB_n\lambda_n|t|<1.
\end{align*}
Chernoff's inequality, a union bound over coordinates and a sum over
the fixed $4^d$ colors give \eqref{eq:block-max} for the truncated
scores. The approximation lemma restores the original scores; since
$p_n\le S_n$, its remainder is $O_p\left(S_n^{-5}\right)$.

For independent curves and a bounded-color anchor--partner graph,
the same argument applies directly to individual anchors within each
color.  Otherwise use the physical blocks above with radius zero and
side length $8\left(1+R_n\right)$.  Both constructions give independent sums
within each color and require no approximation.
\end{proof}

For the following covariance bounds, $k_{ir}$ is the kernel defined in \Cref{app:local-results}.  Bounds conditional on observation times are uniform in their deterministic values.

\begin{lemma}\label{lem:two-set}
For four observation identifiers $\alpha,\beta,\gamma,\delta$ at sites $i,k,r,s$,
\begin{equation}\label{eq:two-set}
 |\Cov\left(R_\alpha R_\beta,R_\gamma R_\delta\mid T\right)|
 \le C\left(k_{ir}+k_{is}+k_{kr}+k_{ks}\right).
\end{equation}
This includes squares and coincident sites. Also
$|\Cov\left(R_\alpha,R_\gamma\mid T\right)|\le Ck_{ir}$.
\end{lemma}
\begin{proof}
Let $D$ be the minimum distance between the two sets of sites $\left\{i,k\right\}$ and $\left\{r,s\right\}$. If $D=0$, uniform fourth moments give the claimed bound, since one of the four kernels equals one. If $D>0$, replace all four field values by their radius-$D/3$ approximants. The two products then depend on independent input regions and independent measurement-error families, so their covariance is zero. Each product changes by at most $C\mathrm{e}^{-cD/3}$ in $L^2$, by the product calculation in Lemma~\ref{lem:score-localization}. Cauchy--Schwarz bounds the original covariance by $C\mathrm{e}^{-cD/3}$, which is no larger than a constant times the sum in \eqref{eq:two-set}. For linear variables use the same argument in $L^2$. For independent site curves, the products are independent whenever their site sets are disjoint, and otherwise the diagonal kernel gives the required bound.
\end{proof}

For the score arrays below, $p_n\le S_n$ and the inverse-Gram scale is at most a constant times $p_n$.  Their maximum normalized anchor mass is at least a constant times $m_n^{-1}$.  Hence the $S_n^{-5}$ approximation error is absorbed by the block term, both before and after Gram inversion.

\begin{lemma}\label{par:count-reductions}
Under \MainCref{ass:counts} and \MainCref{ass:balanced}, $M_2\asymp m_n\bar N_n^2$
and $M_r\lesssim m_n\bar N_n^r$, $r=3,4$.
For $J_c\to\infty$, $a_{G,n}(J_c)\asymp 1+J_c/\bar N_n+J_c^2/\bar N_n^2$.
\end{lemma}
\begin{proof}
For unbounded $\bar N_n$, count balance gives these orders directly.
For bounded $\bar N_n$, $M_2>0$ supplies a positive maximal
$\left(N_i\right)_2$, and leverage gives $M_2\asymp m_n$.
For bounded counts the two-index term dominates as $J_c\to\infty$;
for diverging counts all three factorial moments have their usual orders.
The identity
$\sum_i\left(N_i\right)_2^2=M_4+4M_3+2M_2$ and
$2a_i a_k\le a_i^2+a_k^2$ also bound symmetric nonnegative weighted cross-site sums by
their maximum row sum times $\sum_i a_i^2$.
\end{proof}

\begin{lemma}\label{lem:G-proj-gram}
Under \Cref{ass:counts,ass:time,ass:cov-smooth} for the within-site fit,
\begin{align*}
\norm{G-G_{J_c}}_\infty\le CJ_c^{-q_G^\ast}.
\end{align*}
For the Gram error in \eqref{eq:rQG},
\begin{align*}
\mnorm{\hat Q_{G,J_c}-Q_{G,J_c}}=O_p\left\{r_{Q,G,n}\left(J_c\right)\right\}.
\end{align*}
If $J_c^2r_{Q,G,n}\left(J_c\right)\to0$,
\begin{align*}
\oinf{\hat Q_{G,J_c}^{-1}}=O_p\left(J_c^2\right),
\quad
\oinf{\hat Q_{G,J_c}^{-1}-Q_{G,J_c}^{-1}}
=O_p\left\{J_c^4r_{Q,G,n}\left(J_c\right)\right\}.
\end{align*}
\end{lemma}
\begin{proof}
Apply \Cref{lem:gram-pop,app:within-scores} with coordinate mass
$O(J_c^{-2})$ and tensor-spline approximation error $O(J_c^{-q_G^\ast})$.
For overlapping coordinates $a,b$, let $\Psi_i^{ab}$ be the centered sum
of their products over the ordered pairs at site $i$.
At one site, two ordered off-diagonal pairs have $h=2,3,4$ distinct observation identifiers in exactly $2\left(N_i\right)_2$, $4\left(N_i\right)_3$, and $\left(N_i\right)_4$ cases: the second pair reuses both, one, or neither of the first pair's indices. Independent times with bounded densities give a support factor $O\left(J_c^{-h}\right)$. For the time-only Gram the disjoint-pair covariance vanishes. Hence
\begin{align*}
\Var\left(\Psi_i^{ab}\right)
\le C\left\{\left(N_i\right)_2J_c^{-2}+\left(N_i\right)_3J_c^{-3}\right\}.
\end{align*}
The $\Psi_i^{ab}$ are independent across sites and
$|\Psi_i^{ab}|/M_{2,n}\le C/m_n$ by \MainCref{ass:counts}.
Bernstein's inequality and a union bound over $O(K_c^2)$ nonzero
entries give \eqref{eq:rQG}, since $\Theta_n,B_n(K_c^2)\ge1$.
Apply \Cref{app:within-scores} with $\kappa=J_c^2$.
\end{proof}

Define the centered coordinate score
\begin{align*}
\zeta_{i,J_c}
=\sum_{j\ne k}\bB_c^{\left(2\right)}\left(T_{ij},T_{ik}\right)
\left\{R_{ij}R_{ik}-G_{J_c}\left(T_{ij},T_{ik}\right)\right\}.
\end{align*}
By \eqref{eq:G-orthogonality}, $\E\zeta_{i,J_c}=0$.

\begin{lemma}\label{lem:G-score-spatial}
For every score coordinate $a=\left(a_1,a_2\right)$,
\begin{align}
\sum_{i=1}^{m_n}\sum_{r=1}^{m_n}
\left|\Cov\left(\zeta_{i,J_c,a},\zeta_{r,J_c,a}\right)\right|
\le C\Theta_n\sum_{i=1}^{m_n}
\left\{\left(N_i\right)_2J_c^{-2}+\left(N_i\right)_3J_c^{-3}+\left(N_i\right)_4J_c^{-4}\right\}.
\label{eq:G-spatial-cov-sum}
\end{align}
\end{lemma}
\begin{proof}
At one site the count in the proof of \Cref{lem:G-proj-gram}, now with bounded conditional fourth moments, gives $C\sum_{h=2}^4\left(N_i\right)_h J_c^{-h}$.
At distinct sites $i,r$, all four observation identifiers are distinct.
Conditional on the times, \Cref{lem:two-set} bounds the product covariance
by $Ck_{ir}$.  The conditional means depend on disjoint time designs,
so their covariance is zero.  Integration over the four spline supports
therefore bounds the cross-site contribution by
$Ck_{ir}\left(N_i\right)_2\left(N_r\right)_2J_c^{-4}$.
Summing and using $2ab\le a^2+b^2$ gives
$$
CJ_c^{-4}\sum_{i,r}k_{ir}\left(N_i\right)_2\left(N_r\right)_2
\le C\Theta_nJ_c^{-4}\sum_i\left\{\left(N_i\right)_2\right\}^2.
$$
Finally,
$\left\{\left(N_i\right)_2\right\}^2=\left(N_i\right)_4+4\left(N_i\right)_3+2\left(N_i\right)_2$, and
$J_c^{-4}\le J_c^{-3}\le J_c^{-2}$.  These inequalities give
\eqref{eq:G-spatial-cov-sum}.
\end{proof}

Under \Cref{ass:counts,ass:balanced}, multiplication by
$J_c^4/M_{2,n}^2$ bounds the one-site contribution by
$C\left(1+J_c/\bar N_n+J_c^2/\bar N_n^2\right)/m_n$ and the cross-site
contribution by $C\Theta_n/m_n$, by \Cref{par:count-reductions}.
Thus the square-root term in \Cref{prop:whole-unit-block} for this fit is
$$
 \left\{\frac{\log K_c}{m_n}
 \left(\Theta_n+\frac{J_c}{\bar N_n}+
                     \frac{J_c^2}{\bar N_n^2}\right)\right\}^{1/2}.
$$
Only the variance input to \Cref{prop:block-max} changes; the block
remainder, Gram condition and mean-estimation term are unchanged.

\begin{lemma}\label{lem:G-score}
For every coordinate $a$,
\begin{equation}\label{eq:G-site-var}
\Var\left(\zeta_{i,J_c,a}\right)
\le C\left\{\left(N_i\right)_2J_c^{-2}+\left(N_i\right)_3J_c^{-3}+\left(N_i\right)_4J_c^{-4}\right\}.
\end{equation}
Under \Cref{ass:process} and \MainCref{ass:counts},
\begin{align}
\left\|\frac1{M_{2,n}}\sum_i\zeta_{i,J_c}\right\|_\infty
&=O_p\left\{
J_c^{-2}\left[
\frac{\Theta_n\log K_c}{m_n}a_{G,n}\left(J_c\right)
\right]^{1/2}
+
\frac{B_n\left(K_c^2\right)\log K_c}{m_n}
\right\}.
\label{eq:G-score-max}
\end{align}
\end{lemma}
\begin{proof}
The one-site calculation in \Cref{lem:G-score-spatial} gives
\eqref{eq:G-site-var}. All three score bounds
\eqref{eq:G-score-max}, \eqref{eq:pair-score}, and \eqref{eq:sp-score}
are applications of \Cref{prop:block-max} under their respective assumptions.
Their normalized absolute-covariance sums are bounded by constant
multiples of, respectively,
$$
 \frac{\Theta_n a_{G,n}}{m_nJ_c^4},\qquad
 \frac{a_{P,n}}{m_{P,n}J_c^4},\qquad
 \frac{a_{\mathrm{sp},n}}{m_{h_0,n}J_s^{2d}J_c^4}.
$$
Use $p_n=K_c^2,K_c^2,K_sK_c^2$, respectively. The maximum normalized
anchor mass is $O\left(m_n^{-1}\right)$ in the within-site case by leverage;
the pair-design conditions give the stated weighted pair-count envelopes in the
other two cases. The total mass is bounded, and \Cref{lem:score-moments}
applies to residual products and the bounded projection terms.
The square-root and envelope terms of \Cref{prop:block-max} give the
three displayed bounds.
\end{proof}

\begin{lemma}\label{lem:pair-collisions}
Suppress the design index $P$ in \MainCref{def:lag-meff} and set
\begin{align*}
H_2&=\sum_{i\ne k}N_iN_k\left(w_{ik}+w_{ki}\right)^2,\qquad
H_3=\sum_{i:N_i>0}\frac{D_i^2}{N_i},\qquad
H_4=\Theta_n\sum_iD_i^2.
\end{align*}
Under \Cref{ass:process} and \MainCref{ass:time}, the normalized
absolute-covariance sum of a temporal tensor score centered at its
population projection is bounded by
\begin{equation}\label{eq:pair-collision-envelope}
V_P\left(J_c\right)
=\frac{C}{M^2}\left(
J_c^{-2}H_2+J_c^{-3}H_3+J_c^{-4}H_4\right).
\end{equation}
The bound also holds for the centered squared-residual support scores.
For a Gram coordinate, the $H_4$ term is absent.
For a spatial coordinate $a$, replace $w_{ik}$ in $H_2,H_3,H_4$
by $w_{ik}A_{a,J_s}\left(U_i\right)$, retaining the base denominator $M$.
\end{lemma}
\begin{proof}
An observation identifier is the pair $\left(i,j\right)$. Expand the covariance of two raw summands and use conditional covariance plus covariance of conditional means. Their union has two, three, or four distinct observation identifiers. Each distinct time must fall in an interval of length $O\left(J_c^{-1}\right)$. Fixed spline order, bounded time density, and independence of the time variables therefore give factors $J_c^{-2}$, $J_c^{-3}$, and $J_c^{-4}$, respectively. We apply Lemma~\ref{lem:two-set} conditionally before integrating over the times.

With two identifiers, the two summands use the same unordered observation pair. The sum of their directed weights is bounded by $w_{ik}+w_{ki}$, giving $H_2$. With three identifiers there is a shared observation at some site $i$. The total incident partner weight per observation at site $i$ is $D_i/N_i$. Summing its square over the $N_i$ possible shared observations gives $D_i^2/N_i$, and a fixed number of ordering choices gives $H_3$.

With four identifiers, the conditional means are functions of disjoint collections of independent time variables; their covariance is zero. The conditional covariance is bounded by the sum of the four cross-site kernels in \eqref{eq:two-set}. Summing incident edge weights at each site bounds this contribution by
$$
 C J_c^{-4}\sum_{i,r}D_iD_r k_{ir}
 \le C J_c^{-4}\Theta_n\sum_iD_i^2.
$$
The last inequality follows from symmetry of $k$, $2D_iD_r\le D_i^2+D_r^2$, and the row-sum bound. The two- and three-identifier conditional-mean contributions are uniformly bounded and have the same support factors already counted. A pure Gram summand is a function only of its own times, so the four-identifier covariance vanishes entirely.

For a squared-residual score, apply the same conditional argument to $R_\alpha^2$ and $R_\gamma^2$; its covariance is bounded by $Ck_{ir}$. The other observation in the pair still appears in the spline support and its time is still integrated. Thus the same three support powers and the same upper load envelopes apply. Finally, spatial basis factors are deterministic, nonnegative weights. The localized weighted pair count is exactly
$$
 D_{i,a}=N_i\sum_{k\ne i}
 \left\{w_{ik}A_{a,J_s}\left(U_i\right)N_k+w_{ki}A_{a,J_s}\left(U_k\right)N_k\right\},
$$
where the incoming weight $w_{ki}$ uses the basis value $A_{a,J_s}\left(U_k\right)$.
\end{proof}

\begin{lemma}\label{cor:pair-collision-reduction}
Under balanced positive counts (allowing $N_i=1$),
\begin{align*}
a_{P,n}\left(J_c\right)
\le C\left(1+\frac{J_c}{\bar N_n}
             +\frac{J_c^2}{\bar N_n^2}\right).
\end{align*}
If
$\sum_i\left\{D_{i,a}\right\}^2\le
CJ_s^{-d}\sum_iD_i^2$ uniformly over spatial coordinates, then
\begin{align*}
a_{\mathrm{sp},n}\left(J_s,J_c\right)
\le CJ_s^d\left(1+\frac{J_c}{\bar N_n}
                  +\frac{J_c^2}{\bar N_n^2}\right).
\end{align*}
\end{lemma}
\begin{proof}
Nonnegative weights and count balance imply
$H_2\le C\bar N_n^{-2}\sum_iD_i^2$ and
$H_3\le C\bar N_n^{-1}\sum_iD_i^2$.
For the first inequality, expand each nonnegative row square in $D_i^2$
and retain the squared individual-edge terms. The second is immediate.
Insert these bounds into \eqref{eq:pair-collision-envelope}, use
$m_{P,n}=M^2/\left(\Theta_n\sum_iD_i^2\right)$, and recall
$a_{P,n}=m_{P,n}J_c^4v_{P,n}$.
The same calculation with $D_{i,a}$, the unchanged denominator $M$,
and the definition of $a_{\mathrm{sp},n}$ proves the spatial bound.

For the separated variance bound in \Cref{app:additional-theory}, retain
$\Theta_n$ only in $H_4$ in \eqref{eq:pair-collision-envelope}.
The preceding inequalities then give
$$
 J_c^4 V_P(J_c)\lesssim
 H_P^{-1}\left(\Theta_n+J_c/\bar N_n+J_c^2/\bar N_n^2\right).
$$
For spatial splines, the coordinate bound on the squared site totals
contributes $J_s^{-d}$ before Gram inversion.
For within-site scores use the separation following \Cref{lem:G-score-spatial}.
Substituting these bounds in \Cref{prop:block-max} leaves the block
remainders unchanged.
\end{proof}

\begin{lemma}\label{lem:residual-support-derived}
Write $\kappa=\varkappa_\iota$ as in \MainCref{tab:rate-components}. Let $V_{\mathrm{aux},n}$ be the
maximum of \eqref{eq:pair-collision-envelope} over its coordinates.
For within-site pairs use
\begin{align*}
V_{\mathrm{aux},n}
=\frac{C\Theta_n}{M_{2,n}^2}
\left(M_{2,n}J_c^{-2}+M_{3,n}J_c^{-3}+M_{4,n}J_c^{-4}\right).
\end{align*}
If the population Gram is stable and
\begin{align*}
\kappa\left\{
\sqrt{V_{\mathrm{aux},n}\log\left(\mathrm{e}+p_n\right)}
+B_n\left(p_n\right)\lambda_n\log\left(\mathrm{e}+p_n\right)+S_n^{-5}\right\}=O\left(1\right),
\end{align*}
where $\lambda_n$ is the maximum normalized anchor mass, then the
residual-support bound in \MainCref{ass:residual-mass} holds.
\end{lemma}
\begin{proof}
Define
\begin{align*}
T_{a,0}&=\frac{\kappa}{M}\sum_p w_pd_{p,a},\qquad
T_{a,r}=\frac{\kappa}{M}\sum_p w_pd_{p,a}R_{p,r}^2,\quad r=1,2.
\end{align*}
Partition of unity, bounded Gram row sparsity and its spectral upper
bound imply $\E T_{a,0}\le C$. Uniform conditional second moments
give $\E T_{a,r}\le C$.
The centered time-only and squared-residual coordinates satisfy
\Cref{lem:score-moments,lem:pair-collisions}.
For within-site pairs, enumeration of two, three and four distinct
time indices gives the stated factorial-count proxy.
\Cref{prop:block-max} therefore bounds
$\max_a\left(T_{a,0}+T_{a,1}+T_{a,2}\right)$ in probability.
Weighted Cauchy--Schwarz yields
\begin{align*}
\frac{\kappa}{M}\sum_p w_pd_{p,a}|R_{p,r}|
\le T_{a,0}^{1/2}T_{a,r}^{1/2},
\end{align*}
which proves the assertion for both observations in the pair.
\end{proof}

For fields with local approximations, we use the pooled, kernel-weighted and spatial--temporal spline fits described in \hyperref[par:additional-mean]{\textcolor{black}{\emph{Effect of estimating the mean}}}. We now give the conditions for the three rates stated there.

\begin{lemma}\label{lem:first-stage-rates}
Assume \MainCref{ass:balanced}. For the stationary fit suppose $m\in C^{q_m,\nu_m}[0,1]$, with $q_m^\ast=q_m+\nu_m$. In the locally stationary case suppose, for some $0<\gamma_\mu\le1$,
$$
 \sup_t\left|M\left(u,t\right)-M\left(v,t\right)\right| \le C\norm{u-v}_2^{\gamma_\mu},\quad \sup_{s,t}\left|m\left(s,t\right)-M\left\{U\left(s\right),t\right\}\right| \le CL_n^{-1},
$$
and let $M(u,\cdot)$ be uniformly $C^{q_m,\nu_m}$. For the spatial-spline mean assume spatial smoothness $q_{u,\mu}^\ast$. The fixed spline orders exceed the corresponding smoothness indices. Write
$$
 K_{\mu,i}\left(u\right)=\mathcal K_u\!\left\{\frac{U_i-u}{a_{\mu,n}}\right\},\quad M_{1,n}\left(u\right)=\sum_iK_{\mu,i}\left(u\right)N_i,\quad M_{\mu,2,n}\left(u\right)=\sum_iK_{\mu,i}\left(u\right)^2N_i^2.
$$
Uniformly on the fixed interior region $\mathcal U_\circ$, assume
$$
 M_{1,n}\left(u\right)\asymp m_na_{\mu,n}^d\bar N_n,\; \frac{M_{1,n}\left(u\right)^2}{\Theta_nM_{\mu,2,n}\left(u\right)} \asymp m_{\mathrm{eff},n}a_{\mu,n}^d,\; \frac{M_{1,n}\left(u\right)\max_i\left\{K_{\mu,i}\left(u\right)N_i\right\}} {M_{\mu,2,n}\left(u\right)}\le C.
$$
For the spatial-spline mean, the population spatial Gram has eigenvalues of
order $J_{s,\mu}^{-d}$, inverse row-sum norm $O\left(J_{s,\mu}^d\right)$,
and coordinate loads satisfying
\begin{align*}
\sum_iN_i^2A_{a,J_{s,\mu}}\left(U_i\right)^2
\le CJ_{s,\mu}^{-d}\sum_iN_i^2
\end{align*}
uniformly in $a$.

For the pooled, local and spatial mean fits, respectively, the normalized weights $w_{i\nu}$ and population inverse scales $\kappa_\mu$ are
$$
 \left(M_{1,n}^{-1},J_m\right),\qquad
 \left(K_{\mu,i}\left(u\right)/M_{1,n}\left(u\right),J_m\right),\qquad
 \left(A_{a,J_{s,\mu}}\left(U_i\right)/M_{1,n},J_{s,\mu}^dJ_m\right).
$$
The coordinate masses $C|w_{i\nu}|N_i$ sum to $O\left(1\right)$ uniformly and have maxima of orders at most $m_n^{-1}$, $\left(m_na_{\mu,n}^d\right)^{-1}$ and $m_n^{-1}$, respectively. These are the envelopes in \Cref{lem:score-moments,prop:block-max}; the Gram entries use independent times.

For the pooled, local and spatial fits, respectively, require
$$
 \frac{J_m\log K_m}{M_{1,n}}\to0,\qquad
 \frac{J_m\ell_{\mu,n}}{\inf_{u\in\mathcal U_\circ}M_{1,n}(u)}\to0,\qquad
 \frac{J_{s,\mu}^dJ_m\log(K_{s,\mu}K_m)}{M_{1,n}}\to0.
$$
Here $\mathcal U_\circ$ contains every site used in a positive-weight pair
of the local-kernel estimator. For
the target-centered local first stage, assume that every site used at
target $u_0$ lies within $C a_{\mu,n}$ of $u_0$.  For the local
covariance window this follows when $a_{\mu,n}\asymp a_n$ and $\Delta_{h,n}=O\left(a_n\right)$, where
\begin{align*}
\mathsf L_n&=\operatorname{diag}\left(L_{1,n},\ldots,L_{d,n}\right),&
\Delta_{h,n}&=\norm{\mathsf L_n^{-1}h_0}_2+C\rho_n\norm{\mathsf L_n^{-1}}_{\mathrm{op}}.
\end{align*}

Let $\hat m^{\rm st}$ and $\hat M^{\rm loc}$ be pooled and kernel-weighted time-spline least squares, and let $\hat M^{\rm sp}$ fit the spatial--temporal tensor basis. Their uniform errors for $m$, $M|_{\mathcal U_\circ\times\left[0,1\right]}$ and $M$, respectively, are $O_p\left(R_{\mu,n}^{\rm st}\right)$, $O_p\left(R_{\mu,n}^{\rm loc}\right)$ and $O_p\left(R_{\mu,n}^{\rm sp}\right)$, with the rates given in \hyperref[par:additional-mean]{\textcolor{black}{\emph{Effect of estimating the mean}}}.
\end{lemma}
\begin{proof}
For the pooled fit, use \Cref{lem:gram-pop} with $J=J_m$.
The variance of a score coordinate at site $i$ is at most
\begin{align*}
C\left\{N_iJ_m^{-1}+\left(N_i\right)_2J_m^{-2}\right\}.
\end{align*}
The first term comes from identical time indices and measurement error; the second comes from two observations on the same latent curve.  For distinct sites, the linear part of \Cref{lem:two-set},
followed by integration over the two time supports, gives
$Ck_{ir}N_iN_rJ_m^{-2}$.
Summation by $2N_iN_r\le N_i^2+N_r^2$, together with
$N_i^2=\left(N_i\right)_2+N_i$, multiplies the aggregate bound by
$\Theta_n$.  After division by $M_{1,n}^2$, a union bound over $K_m$ coordinates, multiplication by the inverse Gram, and addition of the spline bias, this gives the square-root part of $R_{\mu,n}^{\mathrm{st}}$.  The block envelope is $CB_n\left(K_m\right)/m_n$ before inversion and therefore gives its last term.  The first displayed perturbation condition makes the empirical inverse stable.

For the local fit, restrict this calculation to $\asymp m_na_{\mu,n}^d$
sites, giving effective size $m_{\mathrm{eff},n}a_{\mu,n}^d$.
The net in \Cref{app:additional-theory} has mesh
$\varepsilon_{\mu,n}=a_{\mu,n}^{2d+2}/J_m$ and size
$O(\varepsilon_{\mu,n}^{-d})$. Hence $\log p_{\mu,n}=O(\ell_{\mu,n})$;
the block bound uses $p_{\mu,n}$ itself.

For interpolation normalize the local Gram $\widetilde Q$ and response $\widetilde r$ by the same $M_{1,n}a_{\mu,n}^d$. Set $\bar Y_n=M_{1,n}^{-1}\sum_{ij}|Y_{ij}|=O_p\left(1\right)$ by the uniform first-moment bound. Kernel Lipschitz continuity and partition of unity give, for $\delta=\left\|u-v\right\|_2/a_{\mu,n}^{d+1}$,
$$
 \oinf{\widetilde Q\left(u\right)-\widetilde Q\left(v\right)}\le C\delta,\qquad
 \left\|\widetilde r\left(u\right)-\widetilde r\left(v\right)\right\|_\infty\le C\bar Y_n\delta .
$$
At a nearest net point $v$, the inverse has order $J_m$ by the stated perturbation condition, and $J_m\delta\le a_{\mu,n}^{d+1}=o\left(1\right)$ extends the bound to $u$. Subtracting the two normal equations gives
$$
 \hat\theta\left(u\right)-\hat\theta\left(v\right)=\widetilde Q\left(u\right)^{-1}
 \left[\widetilde r\left(u\right)-\widetilde r\left(v\right)-\left\{\widetilde Q\left(u\right)-\widetilde Q\left(v\right)\right\}\hat\theta\left(v\right)\right].
$$
Spline stability bounds the net coefficient norm by $O_p\left(1+R_{\mu,n}^{\rm loc}\right)$. The resulting interpolation error $O_p\left\{\left(1+R_{\mu,n}^{\rm loc}\right)a_{\mu,n}^{d+1}\right\}$ and the target's H\"older increment are absorbed by the local rate. For a target-centered fit, a positive-weight partner satisfies $U_k=U_i+\mathsf L_n^{-1}\left(h_0+e_{ik}\right)$ with $\left\|e_{ik}\right\|_2\le C\rho_n$. At either site add $O\left\{\left(Ca_n+\Delta_{h,n}\right)^{\gamma_\mu}+L_n^{-1}\right\}$ to the error at $u_0$, by spatial continuity and the mean approximation. This reduces to $O\left(a_{\mu,n}^{\gamma_\mu}+L_n^{-1}\right)$ under the stated spatial displacement condition.

For the spatial-spline fit, a fixed spatial basis coordinate is supported on a fraction $J_{s,\mu}^{-d}$ of the sites.  The tensor population inverse has row-sum order $J_{s,\mu}^dJ_m$.  Repeating the score calculation over $K_{s,\mu}K_m$ coordinates gives the stochastic and block terms in $R_{\mu,n}^{\mathrm{sp}}$, while anisotropic spline approximation gives the first three terms.  The last displayed perturbation condition controls the empirical inverse.
\end{proof}

\begin{lemma}\label{lem:pair-gram-derived}
Under \Cref{ass:process} and \Cref{ass:pair-reg},
\begin{equation}\label{eq:pair-gram}
\mnorm{\hat Q_{P,J_c}-Q_{G,J_c}}
=O_p\left[
\left\{\frac{\log K_c}{m_{P,n}J_c^2}\right\}^{1/2}
+\mathcal E_{P,n}\left(K_c^2\right)\log K_c\right].
\end{equation}
The empirical inverse has row-sum norm $O_p\left(J_c^2\right)$.
\end{lemma}
\begin{proof}
The coefficient mass per anchor is at most $CD_i^{\left(P\right)}/M_n^{(P)}$.  In \Cref{lem:pair-collisions}, the Gram has only two- and three-identifier terms.  Since positive counts are at least one, $H_2+H_3\le C\sum_i\left(D_i^{\left(P\right)}\right)^2$.  Thus its normalized covariance sum is at most $C/\left(m_{P,n}J_c^2\right)$.  Apply \Cref{prop:block-max} for the score bound and \Cref{app:within-scores} for inversion under the stated growth restriction.
\end{proof}

Centering the score in \eqref{eq:pair-score-definition} at its expectation gives, by the population normal equations,
\begin{equation}\label{eq:pair-centering}
\sum_i\E\Xi_i^{\left(P\right)}=0,
\qquad
\hat r_{P,J_c}^{\circ}-\hat Q_{P,J_c}\btheta_{P,J_c}
=\frac1{M_n^{(P)}}\sum_i\bar\Xi_i^{\left(P\right)}.
\end{equation}

The variance proxy $v_{P,n}$ and overlap factor $a_{P,n}$ are those in
\eqref{eq:pair-variance-proxy} and \eqref{eq:pair-overlap-factor}.

\begin{lemma}\label{lem:pair-score-max}
Under \Cref{ass:process}, \Cref{ass:time,ass:cov-smooth}, and \Cref{ass:pair-reg},
\begin{equation}\label{eq:pair-score}
\left\|\frac1{M_n^{(P)}}\sum_i\bar\Xi_i^{\left(P\right)}\right\|_\infty
=O_p\left[
J_c^{-2}\left\{\frac{a_{P,n}\left(J_c\right)\log K_c}
{m_{P,n}}\right\}^{1/2}
+\mathcal E_{P,n}\left(K_c^2\right)\log K_c
\right].
\end{equation}
\end{lemma}
\begin{proof}
Apply the common score argument in the proof of \Cref{lem:G-score}
with \eqref{eq:pair-variance-proxy}.
\end{proof}

\begin{lemma}\label{lem:endpoint-incidence}
Let $\mathcal Q_v$ be the directed weighted pairs incident to site $v$, with pair weight including $N_iN_k$.  The total product weight of two pairs sharing at least one site is bounded by
\begin{align*}
\sum_v\left(\sum_{p\in\mathcal Q_v}w_p\right)^2
=\sum_v\left\{D_v^{\left(P\right)}\right\}^2.
\end{align*}
If an exact-lag design has $\asymp m_n$ admissible anchors, uniformly bounded incoming and outgoing degrees, and balanced positive counts, then
\begin{align*}
M_n^{(P)}\asymp m_n\bar N_n^2,
\qquad
\sum_v\left\{D_v^{\left(P\right)}\right\}^2\asymp m_n\bar N_n^4,
\qquad
m_{P,n}\asymp m_{\mathrm{eff},n}.
\end{align*}
\end{lemma}
\begin{proof}
Assign every ordered pair of pair observations sharing a site to one shared site and bound its product weight by the square of the total incidence at that site.  The regular-design orders then follow from bounded incoming and outgoing degree and balanced counts.
\end{proof}

\begin{lemma}\label{lem:lag-bias}
Under stationary lag H\"older smoothness,
\begin{align*}
\norm{\bar C_n\left(h_0\right)-C\left(h_0\right)}_\infty\le C\rho_n^{\gamma_h},
\qquad
\norm{C_{h_0,J_c}-\bar C_n\left(h_0\right)}_\infty\le CJ_c^{-q_C^\ast}.
\end{align*}
\end{lemma}
\begin{proof}
Nonzero $W_{ik}\left(h_0\right)$ implies
$\norm{S_k-S_i-h_0}\le C\rho_n$; convex averaging and lag H\"older continuity give the first bound.  The second is the projection argument of \Cref{lem:G-proj-gram} with $G$ replaced by $\bar C_n$.
\end{proof}

For a positive-weight pair the bounded lag window gives $\left\|S_k-S_i-h_0\right\|=O(\rho_n)$. Hence the displacement lies in the fixed lag neighborhood in (C3) for all sufficiently large $n$. Applying (C3) and H\"older continuity in location and lag gives
\begin{equation}\label{eq:local-model-bias}
\sup_{t,t'}|C_{ik}\left(t,t'\right)-C_{\mathrm{loc}}\left(u_0,h_0,t,t'\right)|
\le C\left(a_n^{\gamma_u}+\rho_n^{\gamma_h}+L_n^{-1}\right).
\end{equation}
Use the local weighted target $\bar C_n\left(u_0,h_0,\cdot,\cdot\right)$ and its
projection $C_{u_0,h_0,J_c}$ from \Cref{app:projections}.

\begin{lemma}\label{lem:local-bias}
Uniformly over $t,t'$,
\begin{align*}
|C_{u_0,h_0,J_c}\left(t,t'\right)-C_{\mathrm{loc}}\left(u_0,h_0,t,t'\right)|
\le C\left\{J_c^{-q_L^\ast}+a_n^{\gamma_u}
       +\rho_n^{\gamma_h}+L_n^{-1}\right\}.
\end{align*}
\end{lemma}
\begin{proof}
By \eqref{eq:local-model-bias}, the weighted covariance differs from
the target by at most the sum of the three spatial and lag errors there.
Approximate the target in time to order $J_c^{-q_L^\ast}$ and apply
\Cref{lem:gram-pop,app:within-scores} with $\kappa=J_c^2$.
\end{proof}

\begin{lemma}\label{lem:sp-gram-derived}
Under \Cref{ass:process} and \Cref{ass:spatial-spline-cov-design},
\begin{equation}\label{eq:sp-gram}
\mnorm{\hat Q_{\mathrm{sp}}-Q_{\mathrm{sp}}}
=O_p\left[
\left\{\frac{J_s^{-d}\log p_n}
{m_{h_0,n}J_c^2}\right\}^{1/2}
+\mathcal E_{h_0,n}\left(p_n\right)\log p_n\right].
\end{equation}
The inverse of $\hat Q_{\mathrm{sp}}$ has row-sum norm $O_p\left(J_s^dJ_c^2\right)$.
\end{lemma}
\begin{proof}
Repeat the proof of \Cref{lem:pair-gram-derived} with weights
$W_{ik}(h_0)A_{a,J_s}(U_i)$. The spatial-load bound contributes
$J_s^{-d}$ to the variance, while the largest normalized mass remains
at most $C\max_i D_i/M_n(h_0)$. Apply \Cref{lem:spatial-inverse,app:within-scores}
under \eqref{eq:sp-gram-small}.
\end{proof}

For the spatial scores, use the variance proxy
$$
v_{\mathrm{sp},n}\left(J_s,J_c\right)
=\frac{a_{\mathrm{sp},n}\left(J_s,J_c\right)}{m_{h_0,n}J_s^{2d}J_c^4},
$$
where $a_{\mathrm{sp},n}$ is defined in \eqref{eq:sp-a}.

Using the population coefficient $\btheta_{h_0,J_s,J_c}^{\mathrm{sp}}$ from \Cref{app:projections}, write the projected surface as
\begin{align*}
C_{h_0,J_s,J_c}^{\mathrm{sp}}\left(u,t,t'\right)
=\left\{\bA_{J_s}\left(u\right)\otimes\bB_c^{\left(2\right)}\left(t,t'\right)\right\}^\top
\btheta_{h_0,J_s,J_c}^{\mathrm{sp}}.
\end{align*}
Use the spatial scores $\Omega_{i,abc}^{\mathrm{sp}}$ and their centered versions $\bar\Omega_{i,abc}^{\mathrm{sp}}$ introduced before \eqref{eq:sp-a}.  The population normal equations give
$\sum_i\E\Omega_i^{\mathrm{sp}}=0$, and the empirical normal equations give
\begin{equation}\label{eq:sp-centering}
\hat r_{\mathrm{sp}}^{\circ}-\hat Q_{\mathrm{sp}}
\btheta_{h_0,J_s,J_c}^{\mathrm{sp}}
=\frac1{M_n(h_0)}\sum_i\bar\Omega_i^{\mathrm{sp}}.
\end{equation}
\begin{lemma}\label{lem:sp-score}
Under \Cref{ass:process}, \Cref{ass:time,ass:spatial-spline-cov}, \Cref{ass:spatial-spline-cov-design}, and the local-stationarity approximation in part (d) of \MainCref{ass:cov-smooth},
\begin{equation}\label{eq:sp-score}
\left\|\frac1{M_n(h_0)}\sum_i\bar\Omega_i^{\mathrm{sp}}\right\|_\infty
=O_p\left[
J_s^{-d}J_c^{-2}
\left\{\frac{a_{\mathrm{sp},n}\left(J_s,J_c\right)\log p_n}
{m_{h_0,n}}\right\}^{1/2}
+\mathcal E_{h_0,n}\left(p_n\right)\log p_n
\right].
\end{equation}
\end{lemma}
\begin{proof}
Apply the common score argument in the proof of \Cref{lem:G-score}
with \eqref{eq:sp-a}.
\end{proof}

\begin{lemma}\label{lem:sp-bias-inverse}
Under \Cref{ass:spatial-spline-cov-design}, \Cref{ass:spatial-spline-cov,ass:time}, and the uniform local-stationarity approximation in part (d) of \MainCref{ass:cov-smooth},
\begin{align*}
\norm{C_{h_0,J_s,J_c}^{\mathrm{sp}}
      -C_{\mathrm{loc}}\left(\cdot,h_0,\cdot,\cdot\right)}_\infty
&\le C\left\{J_s^{-q_{u,C}^\ast}+J_c^{-q_L^\ast}
          +\rho_n^{\gamma_h}+L_n^{-1}\right\},\\
\oinf{\left(Q_s\otimes Q_{G,J_c}\right)^{-1}}
&\le CJ_s^dJ_c^2.
\end{align*}
\end{lemma}
\begin{proof}
Write $F\left(u,t,t'\right)=C_{\mathrm{loc}}\left(u,h_0,t,t'\right)$ and $\varepsilon_n=J_s^{-q_{u,C}^\ast}+J_c^{-q_L^\ast}+\rho_n^{\gamma_h}+L_n^{-1}$.  An anisotropic tensor spline $F_J$ approximates $F$ uniformly with error $C\left(J_s^{-q_{u,C}^\ast}+J_c^{-q_L^\ast}\right)$.  For $W_{ik}(h_0)>0$, bounded kernel support gives $\left\|S_k-S_i-h_0\right\|=O(\rho_n)$, so (C3) applies for all sufficiently large $n$. On these pairs, (C3) and uniform lag regularity give $\sup_{t,t'}\left|C_{ik}\left(t,t'\right)-F_J\left(U_i,t,t'\right)\right|\le C\varepsilon_n$.

By \Cref{lem:spatial-inverse}, for $Q=Q_s\otimes Q_{G,J_c}$, the inverse row norm is
$O\left(J_s^dJ_c^2\right)$. Nonnegativity, bounded row sparsity and the spectral
upper bound give coordinate mass $O\left(J_s^{-d}J_c^{-2}\right)$.
The population-bias argument in \Cref{app:within-scores}, with this inverse
scale and error $\varepsilon_n$, proves the claim.
\end{proof}

\section{Local-approximation bounds and proofs}\label{app:local-results}
\subsection{Process, design and score quantities}
In place of \MainCref{ass:direct-process}, we approximate each field value by a function of inputs near its site. Blocks with disjoint input neighborhoods are independent. Within blocks we retain the dependence between pair scores.

\begin{assumption}[Process conditions]\label{ass:process}
The field is jointly measurable and the noise scale $\sigma$ is uniformly bounded.  There are input sigma fields $\mathcal H_n\left(A\right)$, increasing in the Borel set $A\subset\mathbb R^d$, such that the fields associated with disjoint sets are mutually independent.  For every $r\ge0$, there is a centered, jointly measurable approximation $X_n^{\left[r\right]}\left(s,t\right)$, measurable with respect to $\mathcal H_n\left(B\left(s,r\right)\right)$, satisfying
\begin{equation}\label{eq:process-localization}
\sup_{n,s,t}\left\|X_n\left(s,t\right)-X_n^{\left[r\right]}\left(s,t\right)\right\|_4\le C\mathrm{e}^{-cr}
\end{equation}
for fixed $C,c>0$.  These inputs are independent of the time design and measurement errors.  In addition, one of the following holds:
\begin{enumerate}[label=(\roman*),leftmargin=2.2em]
\item The field and its approximations are deterministic linear combinations of a common family of independent centered unit-variance innovations, with $L^2$ limits allowed.  Each innovation is standard normal or bounded in absolute value by a common constant, and all coefficient rows have uniformly bounded $\ell^2$ norms.
\item The field and its approximations are uniformly bounded.
\end{enumerate}
The measurement errors are standard normal or uniformly bounded.  Alternatively, the entire observed site curves are mutually independent and satisfy (i) or (ii); no spatial approximation is then required.
\end{assumption}

Case (i) includes linear processes with bounded innovations; case (ii) includes centered bounded Lipschitz transformations of localizable fields.

For the local-input construction set $k_{ir}=\exp\left\{-c\left\|S_i-S_r\right\|_2/3\right\}$, using $c$ from \eqref{eq:process-localization}; for independent curves set $k_{ir}=\mathbf1\left\{i=r\right\}$.  Define
\begin{equation*}
\Theta_n=\sup_i\sum_r k_{ir},
\qquad m_{\mathrm{eff},n}=\frac{m_n}{\Theta_n}.
\end{equation*}
The factor $\Theta_n$ bounds spatial covariance sums.  Under \MainCref{ass:design}, $\Theta_n\lesssim1+\delta_n^{-d}$, so $m_{\mathrm{eff},n}\asymp m_n$ in sparse space.  For the local-input construction, \MainCref{ass:full-dimensional} gives $\Theta_n\asymp\delta_n^{-d}$ and $m_{\mathrm{eff},n}\asymp V_n$ in dense space.  Independent curves have $\Theta_n=1$ in either spatial regime.

For a score dimension $p_n$, write
$$
b_n\left(p_n\right)=8\left\{1+R_n+A\log S_n\left(p_n\right)\right\},
\qquad
B_n\left(p_n\right)=C\left[1+\left\{b_n\left(p_n\right)/\delta_n\right\}^d\right].
$$
Here $R_n$ bounds the positive-weight pair lengths, $R_n=0$ for single-site scores, and $A$ is a sufficiently large fixed constant.  The factor $B_n$ bounds the number of anchors in a block.  Approximation at radius $A\log S_n$ makes separated blocks independent; \Cref{prop:block-max} proves the resulting maximal inequality.  For independent curves, one may take $B_n=C$ when the graph joining anchors with intersecting anchor--partner sets has bounded chromatic number; otherwise take $B_n=C\left[1+\left\{\left(1+R_n\right)/\delta_n\right\}^d\right]$.

For the local-input branch, the dependence-adjusted effective size and block envelope are
\begin{equation}\label{eq:lag-meff}
m_{P,n}=\frac{H_P}{\Theta_n}
=\frac{\left\{M_n^{(P)}\right\}^2}{\Theta_n\sum_i\left(D_i^{\left(P\right)}\right)^2}.
\end{equation}
For score dimension $p_n$, put
$$
\mathcal E_{P,n}\left(p_n\right)=B_n\left(p_n\right)\max_i\frac{D_i^{\left(P\right)}}{M_n^{(P)}}.
$$
The subscript conventions in \MainCref{def:lag-meff} apply to both quantities.

\begin{assumption}\label{ass:pair-reg}
For each fixed-lag or local pair design $P$, require
$$
 J_c^2\left\{\sqrt{\frac{\log K_c}{m_{P,n}J_c^2}}
       +\mathcal E_{P,n}(K_c^2)\log K_c\right\}\to0.
$$
\end{assumption}

The square-root term requires $J_c^2\log K_c=o(m_{P,n})$, so the effective pair size diverges.

\begin{assumption}\label{ass:spatial-spline-cov-design}
Let $Q_s=M_n(h_0)^{-1}\sum_{i\ne k} W_{ik}(h_0)N_iN_k
\bA_{J_s}(U_i)\bA_{J_s}(U_i)^\top$. Its smallest and largest eigenvalues are of order $J_s^{-d}$.
For coordinate $a$, let $D_{i,a}(h_0)$ be the weighted pair count in \MainCref{def:lag-meff} with directed weight $w_{ik}=W_{ik}(h_0)A_{a,J_s}(U_i)$. Require $\sum_i\{D_{i,a}(h_0)\}^2\le C J_s^{-d}\sum_i D_i(h_0)^2$ uniformly in $a$. For $p_n=K_s K_c^2$, require
\begin{equation}\label{eq:sp-gram-small}
 J_s^dJ_c^2\left\{\sqrt{\frac{J_s^{-d}\log p_n}{m_{h_0,n}J_c^2}}
       +\mathcal E_{h_0,n}(p_n)\log p_n\right\}\to0.
\end{equation}
\end{assumption}

\begin{assumption}\label{ass:smoothing}
For the within-site estimator, define
\begin{equation}\label{eq:rQG}
r_{Q,G,n}\left(J_c\right)=
\left[
\frac{\Theta_n\log K_c}{m_n}
\frac{J_c^{-2}\bar N_{2,n}+J_c^{-3}\bar N_{3,n}}
{\bar N_{2,n}^2}
\right]^{1/2}
+\frac{B_n\left(K_c^2\right)\log K_c}{m_n}.
\end{equation}
Require $J_c\to\infty$ and
\begin{align*}
J_c^2r_{Q,G,n}\left(J_c\right)\to0.
\end{align*}
For pair estimators, the deterministic bias, variance proxy and block envelope vanish. The Gram perturbation satisfies \Cref{ass:pair-reg} and, for spatial splines, \eqref{eq:sp-gram-small}, with $J_s,J_c\to\infty$.
\end{assumption}

Define the time-overlap factor
\begin{equation}\label{eq:aG}
a_{G,n}\left(J_c\right)
:=
\frac{J_c^2\bar N_{2,n}+J_c\bar N_{3,n}+\bar N_{4,n}}
     {\bar N_{2,n}^2}.
\end{equation}
The three numerator terms in \eqref{eq:aG} correspond, respectively, to two, three, and four distinct time indices in the product of two within-site covariance scores.

For a directed weighted-pair design $P$ in the notation of
\MainCref{def:lag-meff}, let
$C_{P,J_c}$ be the tensor-spline projection of its actual weighted covariance target.  For a time-tensor coordinate $a$, define the anchor score
\begin{align}
\Xi_{i,a}^{\left(P\right)}
=\sum_{k\ne i}w_{ik}^{\left(P\right)}
\sum_{j=1}^{N_i}\sum_{\ell=1}^{N_k}
B_{a,J_c}^{\left(2\right)}\left(T_{ij},T_{k\ell}\right)
\left\{R_{ij}R_{k\ell}-C_{P,J_c}\left(T_{ij},T_{k\ell}\right)\right\},
\label{eq:pair-score-definition}
\end{align}
where $B_{a,J_c}^{\left(2\right)}$ is coordinate $a$ of
$\bB_c^{\left(2\right)}$, and set
$\bar\Xi_{i,a}^{\left(P\right)}=\Xi_{i,a}^{\left(P\right)}-\E\Xi_{i,a}^{\left(P\right)}$.  Exact aggregate centering gives $\sum_i\E\Xi_{i,a}^{\left(P\right)}=0$.  Put
\begin{align}
v_{P,n}\left(J_c\right)
&=\max_a\frac1{\left\{M_n^{(P)}\right\}^2}
\sum_{i,r}\left|\Cov\left\{\bar\Xi_{i,a}^{\left(P\right)},\bar\Xi_{r,a}^{\left(P\right)}\right\}\right|,
\label{eq:pair-variance-proxy}\\
a_{P,n}\left(J_c\right)
&=m_{P,n}J_c^4v_{P,n}\left(J_c\right).
\label{eq:pair-overlap-factor}
\end{align}
This pair-specific factor is defined even when every $N_i=1$; in contrast, $a_{G,n}$ is reserved for within-site pairs and requires $M_{2,n}>0$.
Following the weight convention in \MainCref{def:lag-meff}, write the factor in
\eqref{eq:pair-overlap-factor} as $a_{h_0,n}$ for fixed lag and
$a_{u_0,h_0,n}$ for the local kernel.

For the spatial-spline estimator, define $\Omega_{i,abc}^{\mathrm{sp}}$ by replacing the time basis in \eqref{eq:pair-score-definition} with
$A_{a,J_s}\left(U_i\right)B_{b,J_c}\left(T_{ij}\right)B_{c,J_c}\left(T_{k\ell}\right)$ and replacing $C_{P,J_c}$ by the population tensor surface.  Let $\bar\Omega_i^{\mathrm{sp}}=\Omega_i^{\mathrm{sp}}-\E\Omega_i^{\mathrm{sp}}$ and
\begin{equation}\label{eq:sp-a}
a_{\mathrm{sp},n}\left(J_s,J_c\right)
=m_{h_0,n}J_s^{2d}J_c^4
\max_{a,b,c}\frac1{M_n(h_0)^2}
\sum_{i,r}\left|\Cov\left(\bar\Omega_{i,abc}^{\mathrm{sp}},
\bar\Omega_{r,abc}^{\mathrm{sp}}\right)\right|.
\end{equation}
For balanced counts, \Cref{par:count-reductions,cor:pair-collision-reduction}
give the three overlap bounds, with the spatial-load condition for the spline fit.

\subsection{Process examples and regular designs}

\begin{proposition}\label{prop:process-models}
The Gaussian models (D0)--(D4) in \MainCref{sec:sim-results,sec:sim-local} satisfy both \MainCref{ass:direct-process} and \Cref{ass:process}.
With $\kappa_{ik}=\max_{1\le r\le4}\rho_{a,r}(S_k-S_i)$ in scenario (D$a$), the effective spatial sample sizes satisfy
$$
 \frac{m_n}{\Theta_2}\asymp m_{\mathrm{eff},n}\asymp
 \begin{cases}
 m_n, & \text{under (D0) or on the sparse grid},\\
 m_n^{1/2}, & \text{under (D1)--(D4) on the dense grid}.
 \end{cases}
$$
\end{proposition}
\begin{proof}
The field has uniformly bounded variance since the four basis functions and the coefficient variances are bounded.
Every finite vector of field values is Gaussian and hence has the distribution of $\Sigma^{1/2}\xi$, where $\Sigma$ is its covariance matrix and $\xi$ has independent standard normal entries.
The errors are independent standard normal variables and $\sigma=0.3$. This proves \MainCref{ass:direct-process}(ii).

Under (D0) the site curves are independent, as allowed by \Cref{ass:process}.
For (D1)--(D4), represent each standardized coefficient field as a convolution of an independent Gaussian white noise with a filter $g$.
For (D2) take the normalized filter
\begin{align*}
g\left(x\right)=c_\alpha\exp\left(-2\|x\|^2/\alpha^2\right).
\end{align*}
Its autocorrelation is $\exp\left(-\|h\|^2/\alpha^2\right)$, and its tails are Gaussian.  The exponential and Mat\'ern $3/2$ correlations have spectral densities \citep{LindgrenRueLindstrom2011}
\begin{align*}
f\left(\omega\right)=C\left(\kappa^2+\|\omega\|^2\right)^{-\left(\nu+d/2\right)},\qquad \nu=1/2\ \text{or}\ 3/2.
\end{align*}
Take $\widehat g=\sqrt f$ and $a=\left(\nu+d/2\right)/2$. The inverse Fourier transform is
$$
 g\left(x\right)=C\|x\|^{a-d/2}K_{a-d/2}\left(\kappa\|x\|\right),
$$
where
$K_\alpha$ is the modified Bessel function. Its integral representation
and large-argument expansion \citep[10.32.10 and 10.40.2]{DLMF}
give $|g\left(x\right)|\le C \mathrm{e}^{-\kappa\|x\|/2}$ for $\|x\|\ge1$;
Plancherel's identity gives $g\in L^2$.
Thus the required $L^2$ tail is exponential. The fixed invertible linear change of coordinates in (D4) preserves this property.
In the locally stationary models, the variance multiplier lies between $0.6$ and $1.4$. Its square root is Lipschitz, so replacing its value at the second site by that at the first incurs an error of order $L_n^{-1}$ at bounded lags.

For these Gaussian filters, the $L^4$ approximation error is a fixed
multiple of its $L^2$ error, so truncating each filter at radius $r$
gives \eqref{eq:process-localization}. The truncated fields depend only on the white noises within that radius.
Expanding the original and truncated filters in the same orthonormal basis gives the representation in \Cref{ass:process}(i), with uniformly bounded coefficient norms by Parseval's identity.

The covariance formulas give $\sup_{t,t'}|C_{ik}(t,t')|\le C\kappa_{ik}$.
Under (D0), $\Theta_2=\Theta_n=1$. Under (D1)--(D4), $\kappa_{ik}^2$ is bounded above by $C\exp\left(-c\left\|S_i-S_k\right\|_2\right)$ and bounded away from zero near the origin.
Applying \Cref{lem:shell-count} to this upper bound and counting sites in a fixed neighborhood for the lower bound gives $\Theta_2\asymp\Theta_n\asymp\delta_n^{-2}$.
The grid spacing is $\delta_n=1$ in sparse space and $\delta_n=m_n^{-1/4}$ in dense space.

Under (D0), the within-site scores need one color. Since $\rho_n/\delta_n$ is bounded, the incoming and outgoing degrees are bounded, so the graph of intersecting pairs needs only a bounded number of colors.
\end{proof}

The standardized uniform innovations in \Cref{app:simulations-meff} are bounded, so the representation $Z=L\xi$ also satisfies \MainCref{ass:direct-process}(ii), with covariance matrix $LL^\top$.

\Cref{ass:process} includes infinite-rank and non-Gaussian
examples.  For a linear series
$X_n\left(s,t\right)=\sum_\nu a_{\nu,n}\left(s,t\right)\xi_\nu$, locate innovation
$\xi_\nu$ at $z_\nu$ and suppose
$$
\sup_{n,s,t}\sum_\nu a_{\nu,n}\left(s,t\right)^2\le C,\qquad
\sup_{n,s,t}\sum_{\left\|z_\nu-s\right\|>r}a_{\nu,n}\left(s,t\right)^2\le C\mathrm{e}^{-2cr}.
$$
Independent bounded or normal innovations give
$\left\|X_n-X_n^{\left[r\right]}\right\|_4\le C\mathrm{e}^{-cr}$ by the sub-Gaussian linear-sum
bound.  For example, exponentially decaying spatial convolutions on a
lattice, combined with summable temporal coefficients, give such fields.

For a nonlinear infinite-rank example, let $W_\ell$, $\ell\ge1$, be
independent Gaussian white noises on $\mathbb R^d$, and set
$$
 g\left(z\right)=c_d \mathrm{e}^{-\|z\|_2^2},\qquad \int_{\mathbb R^d}g\left(z\right)^2\,dz=1,
 \qquad
 Z_\ell\left(s\right)=\int_{\mathbb R^d}g\left(s-z\right)\,W_\ell\left(dz\right).
$$
With $\phi_\ell\left(t\right)=\sqrt2\cos\left(2\pi\ell t\right)$, define
$$
 X\left(s,t\right)=\sum_{\ell\ge1}2^{-\ell}\phi_\ell\left(t\right)\tanh Z_\ell\left(s\right).
$$
Define $Z_\ell^{\left[r\right]}$ by restricting the stochastic integral to
$B\left(s,r\right)$, and define $X^{\left[r\right]}$ by the same series with
$Z_\ell^{\left[r\right]}$ in place of $Z_\ell$.
Symmetry gives $\E X\left(s,t\right)=\E X^{\left[r\right]}\left(s,t\right)=0$.  Both fields are
uniformly bounded.  Gaussian fourth moments, the filter tail bound,
and the Lipschitz property of $\tanh$ give
$$
 \sup_{s,t}\left\|X\left(s,t\right)-X^{\left[r\right]}\left(s,t\right)\right\|_4
 \le C\sum_{\ell\ge1}2^{-\ell}
       \left\{\int_{\|z\|_2>r}g\left(z\right)^2\,dz\right\}^{1/2}
 \le C'\mathrm{e}^{-cr}.
$$
The input sigma field on a Borel set is generated by the restrictions
of all the $W_\ell$ to that set; disjoint sets give mutually independent
sigma fields.  At each site, the temporal covariance has eigenfunctions
$\phi_\ell$ and eigenvalues $v4^{-\ell}$, where
$v=\Var\left\{\tanh Z_1\left(0\right)\right\}>0$.  Thus the field is non-Gaussian and has
infinite temporal rank.  Since
$\sum_{\ell\ge1}2^{-\ell}\ell^k<\infty$ for every fixed $k$,
the series has every fixed order of temporal smoothness.
Multiplication by a smooth bounded function $a\left\{U\left(s\right)\right\}$ preserves
the process condition.  In a full-dimensional design, its covariance
at bounded lags differs from
$a\left(u\right)^2\Cov\left\{X\left(0,t\right),X\left(h,t'\right)\right\}$ by $O\left(L_n^{-1}\right)$, with $u=U\left(s\right)$.

\begin{proposition}\label{prop:regular-design-verification}
Suppose the sites form a rectangular lattice, or a quasi-uniform
perturbation of one, with physical mesh $\delta_n$ in a
full-dimensional expanding rectangle.  Assume balanced positive counts.
Let $\mathcal I_n$ index the sites whose Euclidean distance from the boundary of $\mathcal S_n$ exceeds $R_n$.
Let $w_{ik}$ denote the global lag weights, including exact matching
when used, and write
$$
 d_i^{\rm out}=\sum_{k\ne i}w_{ik},\qquad
 d_i^{\rm in}=\sum_{k\ne i}w_{ki}.
$$
For some $d_{h,n}\ge1$, assume
$$
 d_i^{\rm out}+d_i^{\rm in}\le C d_{h,n}\quad\hbox{for every }i,
 \qquad
 \min\left(d_i^{\rm out},d_i^{\rm in}\right)\ge c d_{h,n}
       \quad\hbox{for }i\in\mathcal I_n.
$$
For kernel weights, the kernel is
bounded below on a fixed ball inside its compact support.
Exact matching at an admissible lag of an unperturbed lattice gives
$d_{h,n}=1$; exact-lag occupancy for a perturbed lattice is checked
separately.  For kernel windows with $\rho_n\gtrsim\delta_n$, the
degree conditions imply
\begin{equation}\label{eq:growing-lag-degree}
 d_{h,n}\asymp\left(\rho_n/\delta_n\right)^d.
\end{equation}
When $\rho_n/\delta_n\to\infty$, the degree lower bounds follow
from lattice counting on the inner kernel support.  When this ratio
is bounded, positive weighted occupancy must be checked directly;
mesh comparability alone does not ensure it.
Require
\begin{gather*}
 R_n=\norm{h_0}_2+O\left(\rho_n\right),\quad a_n\min_r\frac{L_{r,n}}{\delta_n}\to\infty,\quad \frac{\rho_n}{L_n}=O\left(a_n\right),\\
 J_s\max_r\frac{\delta_n}{L_{r,n}}\to0,\quad J_s\frac{\norm{h_0}_2+\rho_n}{L_n}\to0.
\end{gather*}
Suppose \Cref{ass:process} holds.  Then the following conclusions hold.
\begin{enumerate}[label=(\roman*),leftmargin=2.2em]
\item For the global lag design,
\begin{gather*}
 M_n(h_0)\asymp m_nd_{h,n}\bar N_n^2,\quad D_i\left(h_0\right)\lesssim d_{h,n}\bar N_n^2\quad\hbox{for every }i,\\
 D_i\left(h_0\right)\asymp d_{h,n}\bar N_n^2 \quad\hbox{for }i\in\mathcal I_n,\quad \sum_iD_i\left(h_0\right)^2\asymp m_nd_{h,n}^2\bar N_n^4,\quad m_{h_0,n}\asymp m_{\mathrm{eff},n}.
\end{gather*}
Moreover, $\max_iD_i\left(h_0\right)/M_n(h_0)\asymp m_n^{-1}$.
A growing kernel degree cancels from the effective pair size.
\item For the local-kernel design,
\begin{gather*}
 M_n(u_0,h_0)\asymp m_na_n^d d_{h,n}\bar N_n^2,\quad \sum_iD_i\left(u_0,h_0\right)^2\asymp m_na_n^d d_{h,n}^2\bar N_n^4,\\
 m_{u_0,h_0,n}\asymp m_{\mathrm{eff},n}a_n^d, \quad \max_i\frac{D_i\left(u_0,h_0\right)}{M_n(u_0,h_0)} \asymp\left(m_na_n^d\right)^{-1}.
\end{gather*}
\item The pair Gram obeys \eqref{eq:pair-gram}, the pair scores have the
envelope in \Cref{ass:pair-reg}, and
\Cref{cor:pair-collision-reduction} gives their temporal overlap bound.
Consequently, the inverse-Gram clause of \Cref{ass:pair-reg} follows whenever the right side of \eqref{eq:pair-gram}, multiplied by $J_c^2$, tends to zero.
\item For the spatial spline,
$$
 \lambda_{\min}\left(Q_s\right) \asymp\lambda_{\max}\left(Q_s\right)\asymp J_s^{-d},\quad \oinf{Q_s^{-1}}\lesssim J_s^d,
$$
and
$$
 \sum_i\left\{D_{i,a}\left(h_0\right)\right\}^2 \lesssim J_s^{-d}\sum_iD_i\left(h_0\right)^2,
$$
uniformly in $a$. The spatial Gram and score arrays satisfy the block
conditions and \eqref{eq:sp-gram}; their overlap bound is the spatial
conclusion of \Cref{cor:pair-collision-reduction}.
Hence (\ref{eq:sp-gram-small}) is the only additional inverse-growth restriction.
\end{enumerate}
\end{proposition}
\begin{proof}
The mesh and lag-boundary conditions imply $|\mathcal I_n|\asymp m_n$.
The degree bounds and count balance give
$M_n(h_0)\asymp m_nd_{h,n}\bar N_n^2$, the global upper bound on
$D_i\left(h_0\right)$, and its matching lower bound on $\mathcal I_n$.
Squaring and summing proves part (i).  If
$\rho_n/\delta_n\to\infty$, counting sites in an inner kernel ball
and in the outer support proves \eqref{eq:growing-lag-degree}.
If the ratio is bounded, the assumed positive degree lower bound
and the uniform packing upper bound prove the same order.
For a local window, kernel positivity on an inner neighborhood and
$a_n\min_r\left(L_{r,n}/\delta_n\right)\to\infty$ give
$M_n(u_0,h_0)\asymp m_na_n^d d_{h,n}\bar N_n^2$.
The squared-load calculation for its anchor and partner windows
is given below.  The factor $d_{h,n}$ cancels between $\left\{M_n^{(P)}\right\}^2$
and $\sum_i\left(D_i^{\left(P\right)}\right)^2$.

\Cref{lem:pair-gram-derived} gives the Gram bound, and the coefficient-mass bounds in \Cref{prop:block-max} give the score envelopes.  \Cref{cor:pair-collision-reduction} proves the pair overlap bound; the growing degree cancels through the ratio $\left\{M_n^{(P)}\right\}^2/\sum_i\left(D_i^{\left(P\right)}\right)^2$.

For the local design, the sites lie in the union of the anchor window and its translate by $\mathsf L_n^{-1}h_0$, each enlarged by $O\left(\rho_n/L_n\right)$.  This union has $O\left(m_na_n^d\right)$ sites under $\rho_n/L_n=O\left(a_n\right)$, even when the two windows are disjoint.  The total weighted pair count equals $2M_n^{(P)}$, while each load is $O\left(d_{h,n}\bar N_n^2\right)$.  Cauchy--Schwarz gives the lower squared-load bound $c\left\{M_n^{(P)}\right\}^2/\left(m_na_n^d\right)$; multiplying the maximum load by $2M_n^{(P)}$ gives the matching upper bound.  This proves part (ii).

For the spatial statements, compact support of $A_{a,J_s}$ selects
$\asymp m_nJ_s^{-d}$ quasi-uniform anchors. The spatial mesh conditions
make lattice sums uniformly equivalent to integration, including boundary
basis functions and the negligible lag boundary layer. Tensor-spline
stability gives the eigenvalue order, and \Cref{lem:spatial-inverse}
gives the inverse bound.

The incoming part of $D_{i,a}$ has an anchor displaced by
$O\{(\left\|h_0\right\|+\rho_n)/L_n\}=o\left(J_s^{-1}\right)$. The supports at both sites therefore
lie in a fixed enlargement of the same basis cell. Quasi-uniform counting
and comparable incidence give
$\sum_i\left\{D_{i,a}\right\}^2\lesssim J_s^{-d}\sum_iD_i^2$, including boundary
cells. The Gram argument on $K_sK_c^2$ coordinates proves
\eqref{eq:sp-gram}; the collision lemma with these coordinatewise loads gives
\begin{align*}
v_{\mathrm{sp},n}\left(J_s,J_c\right)
\lesssim\frac{J_s^{-d}}{m_{h_0,n}J_c^4}
\left(1+\frac{J_c}{\bar N_n}+\frac{J_c^2}{\bar N_n^2}\right).
\end{align*}
Multiplication by $m_{h_0,n}J_s^{2d}J_c^4$ proves the spatial overlap bound.  The empirical inverse follows by \Cref{app:within-scores} if the displayed Gram deviation times the population inverse order tends to zero.
\end{proof}

\begin{remark}
\label{rem:lag-occupancy-impossibility}
On a lattice with fixed spacing, a shrinking window around a lag
that is not a difference of distinct sites eventually contains no
pair. At zero lag, the same holds for any uniformly separated design.

In contrast, \MainCref{ass:design} allows sites in adjacent cubes to
approach their common face. Take $\delta_n=1$ and
$\mathcal S_n=[0,2n-1/4]^d$. Place one site in each unit cube at
$$
 (2b+1\pm\rho_n^2/2,\,l_2+1/2,\ldots,l_d+1/2),
 \qquad 0\le b<n,\quad 0\le l_r<2n,
$$
where the indices are integers. At zero lag only the two orientations
of each such pair contribute for large $n$, with weights tending to
$\mathcal K_h(0)>0$. For equal positive counts, the loads are equal,
so $H_0=m_n/4$ by \MainEqref{def:lag-meff}. For balanced counts and
$a_nL_n\to\infty$, the same counting argument as in
\Cref{prop:regular-design-verification}(i)--(ii) gives
$H_0\asymp m_n$ and $H_{u_0,0}\asymp m_na_n^d$: the local window
contains $O(m_na_n^d)$ sites, of which $\asymp m_na_n^d$ have
weights bounded away from zero.

For $J_s/L_n\to0$, the spatial Gram and load bounds in part (iv)
also follow. Indeed, after rescaling a knot cell to unit size, each
sampling cube has diameter $O(J_s/L_n)$. On the $L^2$ unit sphere
of the fixed-degree polynomial space, the functions and their first
derivatives are uniformly bounded. Thus the Riemann sums of their
squares converge uniformly for any choice of site in each cube;
cubes meeting the cell boundary contribute $O(J_s/L_n)$.
Since the pair weights summed at each site are comparable, spline
stability gives the same eigenvalue bounds. The inverse bound follows
as in part (iv), and each basis support and its paired sites contain
only $O(m_nJ_s^{-d})$ sites, giving the squared-load bound.
\end{remark}

\subsection{Stationary covariance}\label{sec:within-theory}
The four oracle theorems below use \Cref{ass:design,ass:time,ass:process,ass:cov-smooth,ass:smoothing}, with the smoothness conditions in the row of \MainCref{tab:rate-components} for the estimator in question. In particular, both local fits use part (d) of \MainCref{ass:cov-smooth}; the kernel uses part (c) as well, whereas the spatial spline uses \MainCref{ass:spatial-spline-cov}. The block dimension is $p_n=K_c^2$ for temporal fits and $p_n=K_sK_c^2$ for spatial splines.

\begin{theorem}[Within-site oracle bound]\label{thm:within}
Under \MainCref{ass:counts},
\begin{equation}\label{eq:within-rate}
 \left\|\hat G_{J_c}^{\circ}-G\right\|_\infty
 =O_p\left\{J_c^{-q_G^\ast}
 +\left(\frac{\Theta_n\log K_c}{m_n}a_{G,n}\left(J_c\right)\right)^{1/2}
 +\frac{J_c^2B_n\left(K_c^2\right)\log K_c}{m_n}\right\}.
\end{equation}
\end{theorem}
\begin{proof}
By \eqref{eq:G-orthogonality} the centered score is
$M_{2,n}^{-1}\sum_i\zeta_{i,J_c}$. Apply
\Cref{lem:G-proj-gram,app:within-scores} to \eqref{eq:G-score-max}
with $\kappa=J_c^2$. This cancels $J_c^{-2}$ in the square-root
term and multiplies the full block remainder.
\end{proof}

\begin{corollary}\label{cor:within-crossover}
Under the conditions of \Cref{thm:within}, suppose \MainCref{ass:balanced} holds and the block term satisfies \eqref{eq:within-block-feasibility}.  Suppressing logarithmic and block factors, the leading upper bound becomes
\begin{equation*}
J_c^{-q_G^\ast}
+m_{\mathrm{eff},n}^{-1/2}
\left(1+\frac{J_c}{\bar N_n}
       +\frac{J_c^2}{\bar N_n^2}\right)^{1/2}.
\end{equation*}
\end{corollary}
\begin{proof}
Substitute the bound for $a_{G,n}$ from \Cref{par:count-reductions}
into \eqref{eq:within-rate} and use \eqref{eq:within-block-feasibility}.
\end{proof}
For $J_c\gg\bar N_n$ the stochastic term is of order
$J_c/\left(\bar N_n\sqrt{m_{\mathrm{eff},n}}\right)$ up to logarithmic factors.
If $\bar N_n\ll m_{\mathrm{eff},n}^{1/\left(2q_G^\ast\right)}$, balancing the sparse branch gives
\begin{align*}
J_c\asymp\left(m_{\mathrm{eff},n}\bar N_n^2\right)^{1/\left(2q_G^\ast+2\right)},
\qquad
\norm{\hat G^\circ-G}_\infty
=O_p\left\{\left(m_{\mathrm{eff},n}\bar N_n^2\right)^{-q_G^\ast/\left(2q_G^\ast+2\right)}\right\},
\end{align*}
up to logarithmic and block factors.  If
$\bar N_n\gtrsim m_{\mathrm{eff},n}^{1/\left(2q_G^\ast\right)}$, a sufficiently rich basis makes the upper bound $m_{\mathrm{eff},n}^{-1/2}$ up to the same factors.  Thus
$$
\bar N_n\asymp m_{\mathrm{eff},n}^{1/\left(2q_G^\ast\right)}
$$
is the within-site transition for the coarse bound in \Cref{app:additional-theory}, up to logarithmic factors.

A sufficient condition for the block term to preserve the rate in \Cref{cor:within-crossover} is
\begin{equation}\label{eq:within-block-feasibility}
J_c^2B_n\left(K_c^2\right)\log K_c/m_n
=O\left\{J_c^{-q_G^\ast}
+m_{\mathrm{eff},n}^{-1/2}
\left(1+J_c/\bar N_n+J_c^2/\bar N_n^2\right)^{1/2}\right\}.
\end{equation}

Under the corresponding feasibility conditions, including \eqref{eq:within-block-feasibility}, the two time regimes and two spatial regimes give four leading rates, up to logarithmic and block factors.  In sparse space, $m_{\mathrm{eff},n}\asymp m_n$, so sparse and dense time give $\left(m_n\bar N_n^2\right)^{-q_G^\ast/\left(2q_G^\ast+2\right)}$ and $m_n^{-1/2}$.  Under \MainCref{ass:full-dimensional} and the local-input construction in dense space, $m_{\mathrm{eff},n}\asymp V_n$, giving $\left(V_n\bar N_n^2\right)^{-q_G^\ast/\left(2q_G^\ast+2\right)}$ and $V_n^{-1/2}$.

\label{sec:lag-theory}Fixed-lag estimation has the same types of temporal overlap, but pairs also share sites.  The size $m_{h_0,n}$ accounts for this reuse and for dependence between sites, while $a_{h_0,n}\left(J_c\right)$ records the covariance of the pair scores.

\begin{theorem}[Fixed-lag oracle bound]\label{thm:lag}
Under \Cref{ass:pair-reg} for the fixed-lag weights,
\begin{align}
 &\left\|\hat C_{h_0,J_c}^{\circ}-C\left(h_0,\cdot,\cdot\right)\right\|_\infty
 =O_p\Biggl\{J_c^{-q_C^\ast}+\rho_n^{\gamma_h}\nonumber\\
 &\qquad\quad{}+\left(\frac{a_{h_0,n}\left(J_c\right)\log K_c}
 {m_{h_0,n}}\right)^{1/2}
 +J_c^2\mathcal E_{h_0,n}\left(K_c^2\right)\log K_c\Biggr\}.
 \label{eq:lag-rate}
\end{align}
\end{theorem}
\begin{proof}
Take $w_{ik}^{\left(P\right)}=W_{ik}\left(h_0\right)$ in \eqref{eq:pair-centering}; the denominator and weighted pair counts are $M_n(h_0)$ and $D_i\left(h_0\right)$. Apply \Cref{lem:pair-gram-derived} and \eqref{eq:pair-score} with $\kappa=J_c^2$ as in \Cref{app:within-scores}. Add \Cref{lem:lag-bias} and, for the feasible estimate, \MainCref{prop:residual-replacement}.
\end{proof}
The incidence ratio in $\mathcal E_{h_0,n}$ increases when a small number of sites supply most of the pair weight.

\begin{proposition}\label{prop:exact-lag}
Suppose the lag kernel is replaced by exact matching on a regular
full-dimensional increasing-domain lattice. Suppose $\asymp m_n$ observed sites admit a partner at displacement $h_0$, and assume \MainCref{ass:balanced} with positive counts. Then
$$
 m_{h_0,n}\asymp m_{\mathrm{eff},n}.
$$
For the statistical conclusion, also assume
\Cref{ass:design,ass:time,ass:process}, the temporal covariance
smoothness and spline-order conditions with index $q_C^\ast$
in \MainCref{ass:cov-smooth}, and \Cref{ass:pair-reg} for the
exact-match weights.  The balanced upper-bound transition is
$\bar N_n\asymp m_{\mathrm{eff},n}^{1/\left(2q_C^\ast\right)}$,
subject to the corresponding inverse-Gram and block-remainder
restrictions.  There is no lag-smoothing bias.
\end{proposition}
\begin{proof}
There are $\asymp m_n$ admissible anchors, with bounded incoming and outgoing lag degrees. By \Cref{lem:endpoint-incidence},
$m_{h_0,n}\asymp m_n/\Theta_n$.
Apply the proof of \Cref{thm:lag} to the exact weights.  Exact matching removes $\rho_n^{\gamma_h}$, and \Cref{cor:pair-collision-reduction} gives the temporal factor.  The transition calculation is the within-site calculation with $q_G^\ast$ replaced by $q_C^\ast$, retaining the full block remainder.

\end{proof}

\subsection{Locally stationary covariance}\label{sec:local-theory}
Local covariance adds spatial nonparametric bias to the fixed-lag problem.  The kernel estimator estimates one interior location at a time and uses a local effective sample size reduced by a factor $a_n^d$; the spatial-spline estimator estimates the complete rescaled surface and allocates the available lag-pair information across $J_s^d$ spatial degrees of freedom.
The local block envelope $\mathcal E_{u_0,h_0,n}$ uses the same weight convention in \MainCref{def:lag-meff}.
\begin{theorem}[Local-kernel oracle bound]\label{thm:local-kernel}
Under \Cref{ass:pair-reg} for the local weights,
\begin{align}
&\left\|\hat C_{u_0,h_0,J_c}^{\circ}-C_{\mathrm{loc}}\left(u_0,h_0,\cdot,\cdot\right)\right\|_\infty=O_p\Biggl\{
J_c^{-q_L^\ast}+a_n^{\gamma_u}+\rho_n^{\gamma_h}+L_n^{-1}
\nonumber\\
&\qquad\quad{}+\left(\frac{a_{u_0,h_0,n}\left(J_c\right)\log K_c}
{m_{u_0,h_0,n}}\right)^{1/2}
+J_c^2\mathcal E_{u_0,h_0,n}\left(K_c^2\right)\log K_c
\Biggr\}.
\label{eq:local-kernel-rate}
\end{align}
\end{theorem}
\begin{proof}
Proceed as in \Cref{thm:lag} with $w_{ik}^{(P)}=W_i(u_0)W_{ik}(h_0)$,
using \Cref{lem:local-bias} in place of \Cref{lem:lag-bias}.
\end{proof}
For the regular design, assume
$a_n\min_r\left(L_{r,n}/\delta_n\right)\to\infty$,
$\#\left\{i:\norm{U_i-u_0}\le Ca_n\right\}\asymp m_na_n^d$, and the regular incidence conditions on the anchor window and its translated partner window in \Cref{prop:regular-design-verification}.
By \eqref{eq:lag-meff} and the load calculation in part (ii) of
\Cref{prop:regular-design-verification},
$m_{u_0,h_0,n}\asymp m_{\mathrm{eff},n}a_n^d$. For balanced positive
counts, the calculation in \Cref{cor:within-crossover} with this effective
size and smoothness $q_L^\ast$ gives the temporal boundary, apart from
the deterministic localization biases and logarithmic and block factors,
\begin{equation}\label{eq:kernel-crossover}
\bar N_n\asymp
\left\{m_{\mathrm{eff},n}a_n^d\right\}^{1/\left(2q_L^\ast\right)}.
\end{equation}

\begin{samepage}
\begin{theorem}[Spatial-spline oracle bound]\label{thm:local-spline}
Under \MainCref{ass:spatial-spline-cov} and \Cref{ass:pair-reg,ass:spatial-spline-cov-design} for the spatial-spline fit,
\begin{align}
&\left\|\hat C_{h_0,J_s,J_c}^{\mathrm{sp},\circ}-C_{\mathrm{loc}}\left(\cdot,h_0,\cdot,\cdot\right)\right\|_\infty
=O_p\Biggl\{
J_s^{-q_{u,C}^\ast}+J_c^{-q_L^\ast}
+\rho_n^{\gamma_h}+L_n^{-1}
\nonumber\\
&\qquad\quad{}+\left(
\frac{a_{\mathrm{sp},n}\left(J_s,J_c\right)\log p_n}
{m_{h_0,n}}
\right)^{1/2}
+J_s^dJ_c^2\mathcal E_{h_0,n}\left(p_n\right)\log p_n
\Biggr\}.
\label{eq:local-spline-rate}
\end{align}
\end{theorem}
\end{samepage}
\begin{proof}
Apply the score-to-fit bound of \Cref{app:within-scores} to \eqref{eq:sp-centering} with $\kappa=J_s^dJ_c^2$. Condition (\ref{eq:sp-gram-small}) controls the inverse, so $\kappa$ multiplies both terms in \eqref{eq:sp-score}. Add the bias from \Cref{lem:sp-bias-inverse} and the feasible correction from \MainCref{prop:residual-replacement}.
\end{proof}
By \Cref{cor:pair-collision-reduction}, under its spatial-load condition
the effective size at fixed $J_s$ is $m_{h_0,n}/J_s^d$. Replacing the local effective
size in \eqref{eq:kernel-crossover} by this quantity gives
\begin{equation*}
\bar N_n\asymp
\left(\frac{m_{h_0,n}}{J_s^d}\right)^{1/\left(2q_L^\ast\right)}.
\end{equation*}

Joint optimization is given by
equations~(\textcolor{blue}{\ref{eq:common-space-rate}})--(\textcolor{blue}{\ref{eq:common-space-transition}})
with the substitutions for the coarse bound in \Cref{app:additional-theory},
$s=q_{u,C}^\ast$ and $q=q_L^\ast$, retaining the lag and
local-stationarity biases.
Equivalently, the polynomial orders are
$\left(m_{h_0,n}\bar N_n^2\right)^{-sq/\left(2sq+dq+2s\right)}$
and $m_{h_0,n}^{-s/\left(2s+d\right)}$.
Their boundary is
$\bar N_n\asymp m_{h_0,n}^{s/\left\{q\left(2s+d\right)\right\}}$.

The block term preserves the order of the other terms in \eqref{eq:local-spline-rate} if
\begin{equation}\label{eq:sp-block-feasibility}
J_s^dJ_c^2\mathcal E_{h_0,n}\left(K_sK_c^2\right)\log\left(K_sK_c^2\right)
=O\left(R_n^{\mathrm{lead}}\right),
\end{equation}
where $R_n^{\mathrm{lead}}$ is the sum of the approximation and square-root
terms in \eqref{eq:local-spline-rate}. For $q_L^\ast=2$,
$s=q_{u,C}^\ast$ and $M=m_{h_0,n}$, \Cref{prop:log-rate-balances}
verifies this condition at
\begin{equation}\label{eq:sp-dense-block-feasibility}
J_s\asymp\left(M/T_n\right)^{1/\left(2s+d\right)},\qquad
J_c\asymp\left(M/T_n\right)^{s/\left\{2\left(2s+d\right)\right\}},\qquad
\bar N_n\gtrsim J_c.
\end{equation}
In regular designs, $a_n\asymp J_s^{-1}$ gives the two methods the same order of local effective size.  Their approximation errors differ: the local-constant kernel contributes $a_n^{\gamma_u}$, while the spline exploits spatial smoothness through $J_s^{-q_{u,C}^\ast}$.

\paragraph*{Dependence factors}\label{sec:local-input}
The coarse bound uses $\Theta_n$ for all products.
Separating products that share at least one observation from those involving
four distinct observations removes this factor from the time-sampling terms.
For the within-site estimator this follows from the proof of
\Cref{lem:G-score-spatial}. For pairs, use
\Cref{lem:pair-collisions,cor:pair-collision-reduction}
with the localization in \Cref{prop:whole-unit-block}.
\Cref{prop:regular-design-verification} verifies the design conditions
for regular lattices. For weighted input graphs and for the effect of
estimating the mean, see \Cref{prop:whole-unit-graph,cor:whole-unit-feasible}.

\subsection{Rate calculations and estimated means}\label{app:main-proofs}\label{par:rate-balance}
At a candidate error $r$, choose $J\asymp r^{-1/q}$ for temporal smoothness $q$. For spatial smoothness $s$ set $S=J_s^d\asymp r^{-d/s}$ or $S=a^{-d}\asymp r^{-d/s}$; for a pooled fit set $S=1$. A term $A J^bS^c$ is $O\left(r\right)$ precisely when $A\lesssim r^{1+b/q+cd/s}$ (omit $cd/s$ for a pooled fit). Logs in $A$ may be replaced by a common deterministic upper bound at these resolutions.

For the temporal balance, take $H=H_\iota$ and use the variance factors
in \Cref{app:additional-theory}. Since $\theta_{\rm s}\le\theta_{\rm d}$, we have
$\theta_{\rm s}J/\bar N_n\le
\left\{\theta_{\rm d}+\theta_{\rm s}\left(J/\bar N_n\right)^2\right\}/2$.
Thus only the constant and squared sampling terms need balancing.
Substituting $J\asymp r^{-1/q}$ gives
$r\gtrsim\left(\theta_{\rm d}\ell/H\right)^{1/2}$ and
$r\gtrsim\left(\theta_{\rm s}\ell/\left(H\bar N_n^2\right)\right)^{q/\left(2q+2\right)}$.
For joint smoothing take $H=H_{h_0}$ and replace the temporal effective size by $H/S$. With $S\asymp r^{-d/s}$ the same inequalities give the two
orders in \MainEqref{eq:common-space-rate} with the substitutions in
\Cref{app:additional-theory}. Equating the two terms in each rate and
taking $(\theta_{\rm d},\theta_{\rm s})=(\Theta_2,1)$ gives
\MainEqref{eq:common-time-transition} and \MainEqref{eq:common-space-transition}.

\begin{corollary}[Explicit feasible covariance rates]\label{cor:feasible-rates}
Let $R_{\iota,n}$ be the full oracle bound in \eqref{eq:within-rate}, \eqref{eq:lag-rate}, \eqref{eq:local-kernel-rate}, or \eqref{eq:local-spline-rate}, for the corresponding target $C_\iota$. Assume its oracle conditions, \MainCref{ass:residual-mass}, and the applicable first-stage score, design and inverse-Gram conditions in \Cref{lem:first-stage-rates}. For within-site and fixed-lag estimation take $r_\mu=R_{\mu,n}^{\rm st}$; for local-kernel and spatial-spline estimation take $r_\mu=R_{\mu,n}^{\rm loc}$ and $R_{\mu,n}^{\rm sp}$, respectively. If $r_\mu\to0$, then
$$
 \left\|\hat C_\iota-C_\iota\right\|_\infty=O_p\left(R_{\iota,n}+r_\mu+r_\mu^2\right).
$$
If $r_\mu=o\left(R_{\iota,n}\right)$, replacing the oracle residuals changes the fit by $o_p\left(R_{\iota,n}\right)$.
\end{corollary}
\begin{proof}
Substitute the corresponding mean bound from \Cref{lem:first-stage-rates}
into \MainCref{prop:residual-replacement}.
\end{proof}

For a local mean fitted at $u_0$ and reused at both sites, the displacement correction is given in \hyperref[par:additional-mean]{\textcolor{black}{\emph{Effect of estimating the mean}}}.
The following balances use the coarse bound and the effective sizes $H_\iota$ defined in \hyperref[app:additional-theory]{\textcolor{black}{\emph{Additional theoretical discussion}}}.
Each simplification retains the complete envelope restriction in \eqref{eq:within-block-feasibility} or \eqref{eq:sp-block-feasibility}.  For local kernels the corresponding term is $J_c^2B_n\left(K_c^2\right)\log K_c/\left(m_na_n^d\right)$.  The first-stage balances likewise require their displayed envelope and inverse-Gram terms to be no larger than the reported order.

\begin{proposition}\label{prop:log-rate-balances}
Consider regular full-dimensional designs with bounded pair lengths and balanced counts.  In the dependent case assume $\Theta_n\asymp\delta_n^{-d}$; in the independent-site case use the bounded-color alternative.  Put $T_n=\left\{\log S_n\left(p_n\right)\right\}^d\log\left(\mathrm{e}+p_n\right)$, and suppose $T_n=o\left(M\right)$.  With temporal covariance smoothness two and $\bar N_n\gtrsim J_c$:
\begin{enumerate}[label=(\roman*),leftmargin=2.2em]
\item for within-site or regular exact-lag covariance, $M=m_{\mathrm{eff},n}$ and $J_c\asymp\left(M/T_n\right)^{1/4}$ give order $\left(T_n/M\right)^{1/2}$;
\item for spatial splines of spatial smoothness $s$, $M=m_{h_0,n}$ and the choices in \eqref{eq:sp-dense-block-feasibility} give order $\left(T_n/M\right)^{s/\left(2s+d\right)}$.
\end{enumerate}
For the spatial-spline statement require its deterministic design conditions and $\rho_n^{\gamma_h}+L_n^{-1}=O\left\{\left(T_n/M\right)^{s/\left(2s+d\right)}\right\}$.  A non-exact lag adds its displayed lag bias to (i).
\end{proposition}
\begin{proof}
By regular incidence and bounded pair lengths,
$$
B_n\left(p_n\right)/m_n\lesssim \left\{\log S_n\left(p_n\right)\right\}^d/M,
$$
with the smaller bound $C/m_n$ in the independent case.  The dense within-site bound is at most
$$
C\left\{J_c^{-2}+\sqrt{\log\left(\mathrm{e}+p_n\right)/M}+J_c^2T_n/M\right\}.
$$
The stated choice balances the first and third terms and bounds the middle one.  Its inverse-Gram perturbation is $o\left(1\right)$ because $T_n/M\to0$.
For spatial splines the three relevant orders are
$J_s^{-s}+J_c^{-2}$, $\sqrt{J_s^d\log\left(\mathrm{e}+p_n\right)/M}$, and $J_s^dJ_c^2T_n/M$.  Substitution gives the asserted rate for all three.  With $\bar N_n\gtrsim J_c$, the Gram collision bound in \Cref{lem:pair-collisions} is sharper than the count-free bound: its inverse-scaled square-root term is $O\left\{\sqrt{J_s^d\log\left(\mathrm{e}+p_n\right)/M}\right\}$.  The count-free restriction (\ref{eq:sp-gram-small}) is also $o\left(1\right)$ at these resolutions, and the envelope term has the asserted vanishing order.  This proves inverse stability.
\end{proof}

For the local-kernel and spatial-spline means set $s=\gamma_\mu$ and $s=q_{u,\mu}^\ast$, respectively, and $q=q_m^\ast$. Balancing gives $\left(m_{\rm eff,n}\bar N_n\right)^{-sq/\left(2sq+s+dq\right)}$ in sparse time and $m_{\rm eff,n}^{-s/\left(2s+d\right)}$ in dense time. The complete criterion is \Cref{cor:feasible-rates}.

\begin{corollary}
\label{cor:oracle-equivalence-branches}
Assume the balanced regular-design reductions, and suppose the approximation,
logarithmic, blocking, and lag-localization terms not named below are of smaller
order. Put $M=m_{\mathrm{eff},n}$. For covariance of temporal smoothness $q$ the principal order is $\left(M\bar N_n^2\right)^{-q/\left(2q+2\right)}$ in sparse time, and for the pooled mean it is $\left(M\bar N_n\right)^{-q/\left(2q+1\right)}$ with $q=q_m^\ast$. Each becomes $M^{-1/2}$ at $\bar N_n\gtrsim M^{1/\left(2q\right)}$.
With $\bar N_n=M^\kappa$ and $q=q_G^\ast$ or $q_C^\ast$, a sparse mean is lower order than a sparse covariance bound if
$$
 \kappa<\min\left\{1/\left(2q_m^\ast\right),1/\left(2q\right)\right\},\qquad
 \frac{q_m^\ast\left(1+\kappa\right)}{2q_m^\ast+1}>
 \frac{q\left(1+2\kappa\right)}{2q+2}.
$$
A dense mean is lower order than a sparse covariance bound, but two dense stages have the same polynomial order. For matched local windows $a_{\mu,n}\asymp a_n$, use the same inequalities with $M=m_{\mathrm{eff},n}a_n^d$, $\bar N_n=M^\kappa$ and $q=q_L^\ast$, and require $a_{\mu,n}^{\gamma_\mu}+L_n^{-1}$ to be of smaller order than the leading local-kernel bound in \eqref{eq:local-kernel-rate}.

For jointly optimized global spatial splines, define
\begin{align*}
\eta_C&=\frac{q_{u,C}^\ast q_L^\ast}
{2q_{u,C}^\ast q_L^\ast+dq_L^\ast+2q_{u,C}^\ast},
&
\eta_\mu&=\frac{q_{u,\mu}^\ast q_m^\ast}
{2q_{u,\mu}^\ast q_m^\ast+dq_m^\ast+q_{u,\mu}^\ast},\\
\kappa_C^\dagger&=\frac{q_{u,C}^\ast}
{q_L^\ast\left(2q_{u,C}^\ast+d\right)},
&
\kappa_\mu^\dagger&=\frac{q_{u,\mu}^\ast}
{q_m^\ast\left(2q_{u,\mu}^\ast+d\right)}.
\end{align*}
For $\bar N_n=m_{\rm eff,n}^{\kappa}$ the mean is strictly lower order if its exponent exceeds the covariance exponent:
$$
 \begin{array}{c|cc}
 &\kappa<\kappa_j^\dagger&\kappa\ge\kappa_j^\dagger\\ \hline
 j=\mu&\eta_\mu\left(1+\kappa\right)&q_{u,\mu}^\ast/\left(2q_{u,\mu}^\ast+d\right)\\
 j=C&\eta_C\left(1+2\kappa\right)&q_{u,C}^\ast/\left(2q_{u,C}^\ast+d\right)
 \end{array}
$$
In particular two dense stages require $q_{u,\mu}^\ast>q_{u,C}^\ast$.
When the exponents agree, the two rates have the same polynomial order.
In this case, compare the full rates in \Cref{cor:feasible-rates}.
\end{corollary}

\subsection{Sub-Gaussian fields and errors}
\begin{proposition}\label{prop:subgaussian-extension}
Retain the local-input approximation in \Cref{ass:process}, or its
independent-curve alternative, but replace (i)--(ii) and the
bounded-or-normal error restriction by
$$
\sup_{n,s,t}\left\|X_n\left(s,t\right)\right\|_{\psi_2}
+\sup_{i,j}\left\|\veps_{ij}\right\|_{\psi_2}\le C,
\qquad
\|Z\|_{\psi_2}:=\inf\left\{a>0:\E \mathrm{e}^{Z^2/a^2}\le2\right\}.
$$
Then the four oracle bounds and the feasible-rate corollary remain valid
after multiplying each quadratic-score block term by $\log S_n\left(p_n\right)$
and each first-stage linear-score block term by
$\sqrt{\log S_n\left(p_n\right)}$, with the corresponding score dimension.
The residual-support and rate-balance conditions use these same
multipliers.  Time-only Gram bounds are unchanged.
\end{proposition}
\begin{proof}
Let $c_\tau\left(x\right)=\max\left\{-\tau,\min\left(x,\tau\right)\right\}$ and replace a residual only
in the proof by
$\widetilde R_{ij}=c_\tau\left\{X_n^{\left[r\right]}\left(S_i,T_{ij}\right)
+\sigma\left(S_i,T_{ij}\right)\veps_{ij}\right\}$.
The Lipschitz property of $c_\tau$, the approximation bound, and
sub-Gaussian tail integration give
$$
\left\|R_{ij}-\widetilde R_{ij}\right\|_4
\le C\left(\mathrm{e}^{-cr}+\mathrm{e}^{-c'\tau^2}\right).
$$
Indeed, first compare the residual to its own clipped value, then compare
the two clipped values.  Uniform fourth moments and the product
identity in \Cref{lem:score-localization} give the same error bound
in $L^2$ for a product or square.  Thus that lemma applies with
$\mathrm{e}^{-cr}$ replaced by $\mathrm{e}^{-cr}+\mathrm{e}^{-c'\tau^2}$.
A centered clipped score of degree $q=1$ or $2$ and coefficient
mass $h$ is bounded by $Ch\left(1+\tau\right)^q$.  Its moments consequently
satisfy
$$
\E|S|^k\le\left\{Ch\left(1+\tau\right)^q\right\}^{k-2}\Var\left(S\right).
$$
Apply \Cref{prop:block-max} with
$r=A\log S_n\left(p_n\right)$ and $\tau=A'\sqrt{\log S_n\left(p_n\right)}$.
For sufficiently large $A,A'$, both approximation errors are negligible.
The block term acquires
$\left(1+\tau\right)^q$, while its variance term is unchanged.
The untruncated two-set covariance bound follows from the original
$L^4$ approximation exactly as in \Cref{lem:two-set}.
Hence the calculations of temporal overlaps and weighted pair counts are
unchanged.  Gram scores contain no residuals and need no clipping.
Applying this bound to the linear first-stage scores and quadratic
squared-residual scores proves the stated first-stage and support
modifications.
For independent curves use the original field in place of $X_n^{\left[r\right]}$
and the independent-curve block construction.
\end{proof}

\section{Proofs of the main results}\label{app:direct}
Throughout this section, \MainCref{ass:time} holds, the centered field
is jointly measurable, the noise scale is uniformly bounded, and
the errors are uniformly sub-Gaussian. For the quadratic bounds we use the covariance
envelope and proxies from \MainCref{sec:direct}. For all four proofs we write $J=J_c$,
$m=m_n$ and $M_r=M_{r,n}$, and suppress $n$ in the deterministic
weights and loads. Use the collision sums $H_2,H_3$ of \Cref{lem:pair-collisions} and write $a_i=(N_i)_2$.
All norms without a probability subscript are Euclidean or matrix norms;
$\|\cdot\|_r$ denotes an $L^r$ norm.

\subsection{Proof of Theorem~\ref{thm:direct-oracles}}\label{app:direct-rates}\label{app:direct-models}
\begin{lemma}\label{lem:direct-quadratic}
Under \MainCref{ass:direct-process}, a finite centered field vector
$Z$ with covariance $\Sigma$ satisfies, for every symmetric $A$ and $r\geq2$,
\begin{equation}\label{eq:direct-HW}
 \left\|Z^\top AZ-\mathbb E\left(Z^\top AZ\right)\right\|_r
 \leq C\left\{\sqrt r\,\left\|\Sigma^{1/2}A\Sigma^{1/2}\right\|_F
       +r\,\left\|\Sigma^{1/2}A\Sigma^{1/2}\right\|_{\rm op}\right\}.
\end{equation}
The same inequality holds for the vector of observed oracle residuals
conditional on any deterministic observation times. The constants are
independent of the number of observations, covariance rank, and times.
\end{lemma}
\begin{proof}
On the covariance range write $Z=\Sigma^{1/2}U$, with $\operatorname{Cov}\left(U\right)=I$; null directions vanish almost surely. Under convex concentration, integrating the quadratic tail inequality of \citet[Theorem~2.5]{Adamczak2015} for $U$ and $\Sigma^{1/2}A\Sigma^{1/2}$ gives \eqref{eq:direct-HW}.

In the independent-innovation case use Theorem 1.1 of
\citet{RudelsonVershynin2013} for $\xi^\top L^\top AL\xi$.
Since $LL^\top=\Sigma$, polar decomposition gives
$$
 \left\|L^\top AL\right\|_F=\left\|\Sigma^{1/2}A\Sigma^{1/2}\right\|_F,\quad
 \left\|L^\top AL\right\|_{\rm op}=\left\|\Sigma^{1/2}A\Sigma^{1/2}\right\|_{\rm op}.
$$
Both identities hold also for indefinite symmetric $A$: the two matrices
are related by a partial isometry on the covariance range. Infinite
expansions are limits of finite expansions in every fixed $L^r$, by the
independent sub-Gaussian linear-sum inequality. The covariance matrices
converge, so the same bound passes to the limit.

Both primitive alternatives also imply
$\mathbb E\exp\left(v^\top Z\right)\leq\exp\left(Cv^\top\Sigma v\right)$.
On the covariance range the whitened vector has a uniformly sub-Gaussian linear MGF. Applying the positive-semidefinite upper-tail inequality of \citet{HsuKakadeZhang2012} to its image under $B\Sigma^{1/2}$ and integrating yields
\begin{equation*}
 \left\lVert\left\lVert BZ\right\rVert_2\right\rVert_r
 \leq C\left\{\left\|B\Sigma^{1/2}\right\|_F+
                   \sqrt r\left\|B\Sigma^{1/2}\right\|_{\rm op}\right\}.
\end{equation*}

Let $\varepsilon$ be an independent centered unit-variance sub-Gaussian
vector with independent coordinates. A quadratic form of $\left(Z,\varepsilon\right)$
splits into its field part, error part, and $2Z^\top B\varepsilon$.
Conditional on $Z$,
$$
 \left\|Z^\top B\varepsilon\right\|_r
 \leq C\sqrt r\,\left\lVert\left\lVert B^\top Z\right\rVert_2\right\rVert_r
 \leq C\left\{\sqrt r\left\|\Sigma^{1/2}B\right\|_F
                   +r\left\|\Sigma^{1/2}B\right\|_{\rm op}\right\}.
$$
The field part satisfies \eqref{eq:direct-HW}, and the error part satisfies
independent-coordinate Hanson--Wright. Each block norm is at most the
corresponding full norm after conjugation by
$\operatorname{diag}\left(\Sigma^{1/2},I\right)$. The triangle inequality proves the
claim for the concatenated vector. A deterministic linear transformation
preserves its quadratic bound, again by polar decomposition. Conditional
on the times, multiplication by the bounded error scales and addition to
the field values is exactly such a transformation. The independent time
design leaves the field and error laws unchanged, completing the proof.
\end{proof}

\begin{lemma}\label{lem:direct-positive}
Let $I_1,\ldots,I_N$ be independent Bernoulli variables. Suppose
$$
 F\left(I\right)=\sum_{A:|A|\leq h}c_A\prod_{v\in A}I_v,
 \qquad c_A\geq0,
$$
where $h$ is fixed. Let $F_v$ be $F$ with its $v$th argument set to zero. If
$0\leq F-F_v\leq D$ for every $v$, then for $r\geq1$,
$$
 \|F\|_r\leq 2\mathbb EF+C_hDr.
$$
\end{lemma}
\begin{proof}
For $D>0$, deleting coordinate $v$ in $F/D$ decreases it by at most one, and the sum of these decreases is at most $hF/D$, since each monomial is counted at most $h$ times. Corollary~1 of \citet{BBLM2005} applies to this nonnegative function of independent indicators, giving $\|F\|_r\le \E F+C_hD\lceil r\rceil$ by monotonicity. When $D=0$, $F$ is constant.
\end{proof}

An observation identifier is $\alpha=\left(i,j\right)$, with site $s\left(\alpha\right)=i$.
Consider a finite collection of directed observation edges
$f=\left(\alpha,\beta\right)$ with $\alpha\ne\beta$. Repeated directed edges can be
combined. For one score coordinate, let $c_f\geq0$ be its deterministic
normalized coefficient; spatial basis factors, when present, are included
in $c_f$. Write
$$
 l_\alpha=\sum_{f:\alpha\in f}c_f,\qquad
 \Lambda_i=\sum_{\alpha:s\left(\alpha\right)=i}l_\alpha,\qquad
 \lambda_s=\max_i\Lambda_i,\qquad\lambda_o=\max_\alpha l_\alpha.
$$
Let $b_1,b_2$ be bounded functions, each supported on a set of time-design
probability at most $C/J$. All temporal factors below are products of
these functions or of a bounded fixed number of overlapping B-splines.
For $f'=\left(\gamma,\delta\right)$ put
\begin{gather*}
 K_{ff'}=\kappa_{s\left(\alpha\right),s\left(\gamma\right)}\kappa_{s\left(\beta\right),s\left(\delta\right)} +\kappa_{s\left(\alpha\right),s\left(\delta\right)}\kappa_{s\left(\beta\right),s\left(\gamma\right)},\quad \nu\left(f,f'\right)=|\left\{\alpha,\beta,\gamma,\delta\right\}|,\\
 a_{\alpha\beta}=c_{\left(\alpha,\beta\right)}+c_{\left(\beta,\alpha\right)},\quad W=\sum_{f,f'}c_f c_{f'}K_{ff'}J^{-\nu\left(f,f'\right)},\quad T_0=J^{-2}\sum_{\alpha\ne\beta}a_{\alpha\beta}^2 +J^{-3}\sum_\alpha l_\alpha^2.
\end{gather*}
Absent directed edges have coefficient zero. The sum $T_0$ is deterministic.

\begin{lemma}\label{lem:direct-max}
Let $R_\alpha=X\left(S_{s\left(\alpha\right)},T_\alpha\right)+
\sigma_{s\left(\alpha\right)}\left(T_\alpha\right)\varepsilon_\alpha$. For deterministic uniformly
bounded functions $g_f$, define
$$
 S=\sum_{f=\left(\alpha,\beta\right)}c_f b_1\left(T_\alpha\right)b_2\left(T_\beta\right)
       \left\{R_\alpha R_\beta-g_f\left(T_\alpha,T_\beta\right)\right\},
 \qquad \mathbb ES=0.
$$
The functions may vary with the coordinate. Under
\MainCref{ass:direct-process}, for every $r\geq2$,
\begin{equation}\label{eq:direct-score-moment}
 \|S\|_r\leq C\left\{\sqrt{r\left(W+T_0\right)}+\Theta_1\lambda_s r\right\}.
\end{equation}
For $p$ such coordinates, using the maxima of $W+T_0$ and $\lambda_s$,
\begin{equation*}
 \max_{q\leq p}|S_q|
 =O_p\left\{\sqrt{\ell\max_q\left(W_q+T_{0,q}\right)}
                     +\Theta_1\max_q\lambda_{s,q}\ell\right\},
 \qquad\ell=\log\left(\mathrm{e}+p\right).
\end{equation*}
A bounded time-only score has instead the bound
$O_p\left\{\sqrt{\ell\max_qT_{0,q}}+\max_q\lambda_{o,q}\ell\right\}$.
\end{lemma}
\begin{proof}
Let
$I_\alpha$ indicate that $T_\alpha$ is in the union of the finitely many
temporal supports used by this coordinate. These indicators are independent
and $\pi_\alpha=\mathbb EI_\alpha\leq C/J$.

Conditional on the complete time array, the raw product sum is $R^\top A R$,
where
$$
 A=\tfrac12\sum_{f=\left(\alpha,\beta\right)}c_f b_1\left(T_\alpha\right)b_2\left(T_\beta\right)
            \left(e_\alpha e_\beta^\top+e_\beta e_\alpha^\top\right).
$$
Let $\Sigma_T=\operatorname{Cov}\left(R\mid T\right)$. Its entries satisfy
$|\Sigma_{T,\alpha\gamma}|\leq C\kappa_{s\left(\alpha\right),s\left(\gamma\right)}$,
including equal identifiers. Expansion of the squared Frobenius norm gives
\begin{equation*}
 \left\|\Sigma_T^{1/2}A\Sigma_T^{1/2}\right\|_F^2\leq C F\left(I\right),\qquad
 F\left(I\right)=\sum_{f,f'}c_f c_{f'}K_{ff'}\prod_{v\in f\cup f'}I_v.
\end{equation*}
All coefficients of $F$ are nonnegative and its degree is at most four.
Independence of distinct time identifiers, not of sites, gives
$\mathbb EF\leq CW$.
For any fixed edge $f$, discard one factor in each product defining
$K_{ff'}$ and sum over the weighted pair counts of $f'$. This gives
$$
 \sum_{f'} c_{f'} K_{ff'}\leq C\sum_j\kappa_{s\left(\alpha\right),j}\Lambda_j
                      \leq C\Theta_1\lambda_s.
$$
Since $K_{ff'}=K_{f'f}$, removing $I_v$ changes $F$ by at most
$C l_v\Theta_1\lambda_s\leq C\Theta_1\lambda_s^2$.
Lemma~\ref{lem:direct-positive} therefore yields
\begin{equation}\label{eq:direct-Fmoment}
 \|F\|_u\leq CW+C\Theta_1\lambda_s^2u,\qquad u\geq1.
\end{equation}

For the operator norm, set $d_\alpha=\sum_\beta|A_{\alpha\beta}|$ and
$D=\operatorname{diag}\left(d_\alpha\right)$. Symmetry and $2|xy|\leq x^2+y^2$
give $-D\preceq A\preceq D$. Moreover $d_\alpha\leq C l_\alpha$.
For any vector $x$, sitewise Cauchy--Schwarz gives
$$
 |x^\top D^{1/2}\Sigma_TD^{1/2}x|
 \leq C\sum_{i,k}\kappa_{ik}\sqrt{\Lambda_i\Lambda_k}
          \left\|x_i\right\|_2\left\|x_k\right\|_2
 \leq C\Theta_1\lambda_s\|x\|_2^2.
$$
The last inequality is the row-sum bound for the symmetric nonnegative
matrix $\kappa$. Thus
\begin{equation}\label{eq:direct-op}
 \left\|\Sigma_T^{1/2}A\Sigma_T^{1/2}\right\|_{\rm op}
                       \leq C\Theta_1\lambda_s.
\end{equation}

Apply Lemma~\ref{lem:direct-quadratic} conditionally on $T$ and then take
$L^r$ norms over $T$. Equations \eqref{eq:direct-Fmoment}--\eqref{eq:direct-op}
yield
$$
 \left\|S-\mathbb E\left(S\mid T\right)\right\|_r
 \leq C\left\{\sqrt{rW}+\sqrt{\Theta_1}\lambda_s r
                         +\Theta_1\lambda_s r\right\}
 \leq C\left\{\sqrt{rW}+\Theta_1\lambda_s r\right\}.
$$

Put $H\left(T\right)=\mathbb E\left(S\mid T\right)$. Every edge contribution is a bounded
function supported on $I_\alpha I_\beta$. Replace $T_\alpha$ by an
independent copy and denote the resulting value by $H^{\left(\alpha\right)}$.
Then
$$
 |H-H^{\left(\alpha\right)}|
 \leq C\left(I_\alpha+I'_\alpha\right)
                   \sum_{\beta\ne\alpha}a_{\alpha\beta}I_\beta.
$$
Consequently its resampling variance proxy is at most a constant times
$$
 G\left(I\right)=\sum_\alpha\left(I_\alpha+\pi_\alpha\right)
             \left(\sum_{\beta\ne\alpha}a_{\alpha\beta}I_\beta\right)^2.
$$
After replacing powers of a Bernoulli variable by itself, $G$ is a
nonnegative polynomial of degree at most three. Its expectation obeys
$$
 \mathbb EG\leq C\left\{J^{-2}\sum_{\alpha\ne\beta}a_{\alpha\beta}^2
                         +J^{-3}\sum_\alpha l_\alpha^2\right\}=CT_0.
$$
Indeed, equal partner identifiers give two distinct support variables;
distinct partners give three.
Removing $I_v$ from its leading factor costs at most $Cl_v^2$.
Removing it from the squares costs at most
$C\sum_\alpha a_{\alpha v}l_\alpha\leq C\lambda_o^2$.
Thus Lemma~\ref{lem:direct-positive} gives
$\|G\|_u\leq CT_0+C\lambda_o^2u$.
The two one-sided inequalities in Theorem 2 of \cite{BBLM2005}, applied
to this independent time array, now imply
$$
 \left\|H-\mathbb EH\right\|_r
 \leq C\sqrt{r\|G\|_{r/2}}
 \leq C\left\{\sqrt{rT_0}+\lambda_or\right\}.
$$
Here $H$ is bounded, so all moment hypotheses are satisfied. Combining the
two parts and using $\lambda_o\leq\lambda_s$ proves
\eqref{eq:direct-score-moment}. For a time-only score just the second
part is needed. For the maximum, take
$r=\max\left\{2,c\log\left(\mathrm{e}+p\right)+x\right\}$, apply Markov's inequality to each coordinate
at $\mathrm{e}$ times its $L^r$ bound, and sum the probabilities. This proves the
asserted $O_p$ bounds, including bounded $p$ by varying $x$.
\end{proof}

\begin{lemma}\label{lem:direct-collisions}
The proxy $W+T_0$ in Lemma~\ref{lem:direct-max} is bounded by a constant
times $V_G$, $V_P$, or $V_{\rm sp}$ for the respective score coordinates.
The time-only proxy is bounded by the corresponding $V_{\iota,0}$.
The same coarse collision bounds hold for support scores in which
$R_\alpha R_\beta$ is replaced by $R_\alpha^2$ or $R_\beta^2$ while both
temporal basis factors are retained.
\end{lemma}
\begin{proof}
Within a site use the counts and support integrals in the proof of \Cref{lem:G-proj-gram}. Across two sites all four identifiers are distinct: the Frobenius majorant contributes $\kappa_{ik}^2$ for each covariance product, with weight $a_i a_k$.
This proves the definition of $V_G$. Conditional means of disjoint time
collections are independent; their contribution has only the first two
collision orders. In particular, no spatial factor is needed on the
$M_2J^{-2}$ and $M_3J^{-3}$ terms.

For cross-site scores the two- and three-identifier weight sums from \Cref{lem:pair-collisions} contribute at most $CH_2J^{-2}/M^2$ and $CH_3J^{-3}/M^2$.
For four distinct identifiers on edges $(i,k)$ and $(r,s)$, apply
$2ab\leq a^2+b^2$ to the products $\kappa_{ir}\kappa_{ks}$ and
$\kappa_{is}\kappa_{kr}$. Sum the nonnegative edge weights over the
two unused indices in each squared term. Each marginal is bounded by
the corresponding total incident weight, so the contribution is at most
$$
 \frac{CJ^{-4}}{M^2}\sum_{i,r}D_iD_r\kappa_{ir}^2
 \leq \frac{CJ^{-4}\Theta_2}{M^2}\sum_i D_i^2 .
$$
The last inequality uses symmetry and $2D_iD_r\leq D_i^2+D_r^2$.
Since $\sum_iD_i^2/M^2=H_P^{-1}$, the four-observation term is at most $CJ^{-4}\Theta_2/H_P$. Adding the contributions from shared observations gives $CV_P$. Here $V_P$ bounds the variance of the full quadratic score, whereas \eqref{eq:pair-variance-proxy} sums the covariances between anchor scores. The conditional mean depends only on the observation times, so four distinct observations contribute nothing to its variance.
For spatial splines, including the nonnegative factor $A_{a,J_s}(U_i)$
in the weight of $(i,k)$ gives $D_{i,a}(h_0)$ in \MainEqref{det7}
at site $i$, with the incoming weight evaluated at the first site
of each incoming pair. The denominator remains $M_n(h_0)$.
The operator norm, in contrast, is bounded using $\max_i\sum_r\kappa_{ir}=\Theta_1$.

For a squared-residual support score the conditional quadratic matrix is
diagonal. Its Frobenius expansion has kernel
$\kappa_{s\left(\alpha\right),s\left(\gamma\right)}^2$ for squared residuals at
$\alpha,\gamma$. The two other observation times remain in the support
polynomial. The same two-, three-, and four-identifier count therefore
applies. The four-identifier term is bounded by
$J^{-4}\Theta_2\sum_i D_i^2/M^2$ by the same symmetry argument.
The support polynomial still has degree at
most four and removing an indicator costs at most
$C\Theta_1\lambda_s^2$. The operator bound uses the diagonal coefficient
loads and is unchanged. Its conditional mean is a bounded time-only edge
score. For within-site support scores use the same argument with $a_i$;
its cross-site kernel is again $\kappa_{ik}^2$.
\end{proof}

The population projections in \Cref{app:projections} are bounded by Gram stability and spline approximation. Apply \Cref{lem:direct-max,lem:direct-collisions} to their centered scores and the time-only part of \Cref{lem:direct-max} to the Gram. Since $\varkappa_\iota \left\{\sqrt{V_{\iota,0}\ell}+\lambda_{o,\iota}\ell\right\}=o\left(1\right)$, the score-to-fit bound in \Cref{app:within-scores} gives \MainEqref{eq:direct-oracle} with the four projection biases of \MainCref{tab:rate-components}.

Apply \Cref{par:count-reductions} with $a_i=\left(N_i\right)_2$.
The off-site covariance envelope gives
$$
 \sum_{i\ne k}a_i a_k\kappa_{ik}^2
 \le\left(\Theta_2-1\right)\left(M_4+4M_3+2M_2\right).
$$
Together with the collision terms in $V_G$, this yields
$J^4V_G\le C m^{-1}\left(\Theta_2+J/\bar N_n+J^2/\bar N_n^2\right)$.
The remaining term in \MainEqref{eq:direct-oracle} is controlled by $\Theta_1$ and the largest weight assigned to a site. For pair scores, the bounds for
$H_2,H_3$ in the proof of \Cref{cor:pair-collision-reduction} give
$$
 J^4V_P\lesssim H_P^{-1}
 \left(\Theta_2+J/\bar N_n+J^2/\bar N_n^2\right).
$$
For a spatial coordinate, the bound on $\sum_i D_{i,a}^2(h_0)$
gives an additional factor $J_s^{-d}$ before Gram inversion.
The incidence calculation in \Cref{prop:regular-design-verification} gives nominal effective size of order
$m$ globally and $ma^d$ locally; the degree cancels. Its local support
count includes both anchor and translated partner windows.
At $h_0=0$, both orientations of a pair may contribute. The factors
$(w_{ik}+w_{ki})^2$ in $H_2$ and the loads $D_i$ in $H_3$ already
account for this overlap. The four-index bound requires distinct
observations, not distinct sites. Since $\left\|S_k-S_i\right\|=O(\rho_n)$
on the kernel support, (C3) and lag smoothness at zero give the
same bias $O(\rho_n^{\gamma_h}+L_n^{-1})$ in the projection argument.

For temporal smoothing on regular balanced designs, put $M=H_\iota/\Theta_2$, with $H_\iota$ as defined in \hyperref[app:additional-theory]{\textcolor{black}{\emph{Additional theoretical discussion}}}.
Write $q$ for temporal smoothness. By \Cref{app:main-proofs}, only the constant and squared sampling terms need balancing. Suppose that $\lambda_\iota=O(H_\iota^{-1})$ for temporal fits and $J_s^d\lambda_{\rm sp}=O(H_\iota^{-1})$ for spatial splines at the prescribed resolution. The operator term is then of order at most $J_c^2\Theta_1\ell/H_\iota$. This gives the complete temporal order
$$
 r_t=\left(\Theta_2\ell/H_\iota\right)^{1/2}
     +\left\{\ell/\left(H_\iota\bar N_n^2\right)\right\}^{q/\left(2q+2\right)}
     +\left(\Theta_1\ell/H_\iota\right)^{q/\left(q+2\right)},\qquad J_c\asymp r_t^{-1/q}.
$$
Without the operator term, the sparse and dense resolutions are $\left(H_\iota\bar N_n^2/\ell\right)^{1/\left(2q+2\right)}$ and $\left(M/\ell\right)^{1/\left(2q\right)}$; their boundary is $\bar N_n\asymp\left(M/\ell\right)^{1/\left(2q\right)}/\sqrt{\Theta_2}$. At the dense resolution the operator term equals $\left(\Theta_1/\Theta_2\right)\left(\ell/M\right)^{1-1/q}$; at the sparse resolution it must also be retained unless absorbed.
The dense principal rate absorbs the remainder when
$\left(\Theta_1/\Theta_2\right)\left(\ell/M\right)^{1/2-1/q}=O\left(1\right)$;
the sparse principal rate does so when
$$
 \frac{\Theta_1\ell}{H_\iota}
       \left(\frac{H_\iota\bar N_n^2}{\ell}\right)^{\left(q+2\right)/\left(2q+2\right)}=O\left(1\right).
$$

For joint smoothing, $H_{h_0}$ is the pair scale before spatial smoothing. Under the regular pair designs described in \MainCref{sec:direct}, the local kernel uses $H_{u_0,h_0}\asymp H_{h_0}a_n^d$. The corresponding scale for spatial splines is $H_{h_0}/J_s^d$. With $M=H_{h_0}/\Theta_2$ and spatial smoothness $s$, the resulting upper rate including the operator term is
$$
 \left(\frac{\Theta_2\ell}{H_{h_0}}\right)^{s/\left(2s+d\right)}
 +\left(\frac{\ell}{H_{h_0}\bar N_n^2}\right)^{sq/\left(2sq+dq+2s\right)}
 +\left(\frac{\Theta_1\ell}{H_{h_0}}\right)^{sq/\left(sq+dq+2s\right)}.
$$
Denote this rate by $r$ and take $J_s\asymp r^{-1/s}$ and $J_c\asymp r^{-1/q}$. In the same balance the dense and sampling terms acquire $J_s^{d/2}$ and the operator term acquires $J_s^d$. The principal sparse and dense orders are the second and first terms; their boundary, suppressing logarithms, is $\bar N_n\asymp M^{s/\left\{q\left(2s+d\right)\right\}}/\sqrt{\Theta_2}$. For $q=2$, $\Theta_2\asymp\Theta_1$, and $\lambda_{\rm sp}=O\left(H_{h_0}^{-1}\right)$, choosing $J_s\asymp\left(M/\ell\right)^{1/\left(2s+d\right)}$ and $J_c\asymp\left(M/\ell\right)^{s/\left\{2\left(2s+d\right)\right\}}$ bounds all terms by $O\left\{\left(\ell/M\right)^{s/\left(2s+d\right)}\right\}$, subject to the stated temporal-density, Gram, occupancy and target-bias conditions.

The applicable lag and local-stationarity biases and
$e_{\mu,\iota,n}+e_{\mu,\iota,n}^2$ are added to both optimized rates.
Thus the feasible estimator retains an oracle rate $R_{\iota,n}\to0$ when
$e_{\mu,\iota,n}=O_p\left(R_{\iota,n}\right)$.

\begin{proposition}\label{prop:direct-model}
There are unbounded, non-Gaussian fields of infinite temporal rank satisfying
\MainCref{ass:direct-process} with polynomially decaying pairwise whole-curve
beta coefficients. They need not admit the exponential local approximation
in \Cref{ass:process}.
\end{proposition}
\begin{proof}
On a fixed-spacing lattice $\mathbb Z^d$, let all $Z_{i,r},G_{i,r}$
be independent standard normal variables. For $a>5d/2$, put
$$
 a_z=\left(1+\|z\|\right)^{-a},\;
 Y_{i,r}=Z_{i,r}+2^{-r}\tanh\!\left(\sum_z a_zG_{i-z,r}\right),\;
 X_i\left(t\right)=\sum_{r\ge1}2^{-r}\phi_r\left(t\right)Y_{i,r},
$$
where $\phi_r$ are uniformly bounded trigonometric basis functions.
Since $a\in\ell^1$ and the temporal coefficients decay geometrically,
the series and each fixed-order temporal derivative converge absolutely
almost surely and in every fixed $L^p$. The independent $Z$ part gives
positive variance in every temporal mode.

For a finite evaluation vector write $X_F=LY$. Its covariance obeys
$\Sigma_F\succeq LL^*$, and therefore
$\left\|\Sigma_F^{\dagger/2}L\right\|_{\rm op}\le1$ on its covariance range.
Young's convolution inequality shows that the map
$\left(z,g\right)\mapsto z+\left\{2^{-r}\tanh\left(\left(a*g_r\right)_i\right)\right\}_{i,r}$ is Lipschitz with
constant at most $\left(1+\|a\|_1^2\right)^{1/2}$.
Gaussian Lipschitz concentration, also used in \citet{Adamczak2015},
then proves condition (i), uniformly in all finite truncations.
Keeping the final whitening matrix fixed and passing in $L^2$ proves
the statement for the infinite expansion. The first temporal coefficient
is a Gaussian plus an independent nonconstant bounded variable, so is
not Gaussian.

For sites at distance $h>3$, truncate each convolution to radius $h/3$.
The two truncated site sequences are independent.
For the first $R$ modes, the untruncated and truncated sequences are
standard Gaussian vectors plus coupled independent random shifts.
The total-variation distance between $N\left(u,I\right)$ and $N\left(v,I\right)$ is at most
$C\left\|u-v\right\|$; this follows by integrating the directional derivative
of the Gaussian density. The joint and marginal approximation errors are
therefore at most
$$
 C\left\{\sum_{r\le R}4^{-r}\sum_{\|z\|>h/3}a_z^2\right\}^{1/2}
 \le C\left(1+h\right)^{d/2-a}.
$$
The triangle inequality against the product of truncated marginals,
followed by increasing finite-mode sigma fields, proves the same bound
for the whole-curve beta coefficient.

Write $c_h=\sum_z a_za_{z+h}$. Positivity and a split at $\|h\|/2$
give $c_h\asymp\left(1+\|h\|\right)^{-a}$.
For equal-variance Gaussian $U,V$ with covariance $c\ge0$,
$\frac{d}{dc}\E\left(\tanh U\tanh V\right)
=\E\left(\operatorname{sech}^2U\operatorname{sech}^2V\right)$.
This derivative is bounded above and below by positive constants:
for the lower bound restrict both variables to a sufficiently large
fixed interval. Thus at any $t$ with $\phi_1\left(t\right)\ne0$, the equal-time
spatial covariance has a positive polynomial lower bound.
Exponential $L^4$ approximation by disjoint independent inputs would
imply exponential covariance decay by Cauchy--Schwarz, a contradiction.
The construction supplies the stationary observation-site identities on
a lattice; for exact integer lags their covariance sequence has a smooth
extension in a neighborhood of the target lag.
\end{proof}

For pairwise whole-curve beta mixing, the covariance inequality with
uniform fourth moments gives
$|\Cov\left\{X_i\left(t\right),X_k\left(t'\right)\right\}|\le C\beta_X\left(\left\|S_i-S_k\right\|\right)^{1/2}$.
This proves the choice of $\kappa$ in \MainCref{sec:direct}.
For independent curves take $\kappa_{ik}=\mathbf1\left\{i=k\right\}$.
Suppose \MainCref{ass:design} holds and
$\kappa_{ik}=k\left(\left\|S_i-S_k\right\|_2\right)$, where
$k:\left[0,\infty\right)\to\left[0,1\right]$ is fixed, $k\left(0\right)=1$, and
$$
 \sum_{j=0}^{\infty}\left(1+j\right)^{d-1}
              \sup_{j\le r<j+1}k\left(r\right)<\infty.
$$
This condition holds for every nonincreasing radial envelope satisfying
$\int_0^\infty r^{d-1}k\left(r\right)\,dr<\infty$.
Then $\Theta_1,\Theta_2=O\left(1\right)$ on fixed-spacing designs.
If additionally \MainCref{ass:full-dimensional} holds,
$\delta_n\to0$, and $k\left(r\right)\ge c_0>0$ for $0\le r\le r_0$,
then
$$
 \Theta_1\asymp\Theta_2\asymp\delta_n^{-d},\qquad
 m_n/\Theta_1\asymp m_n/\Theta_2\asymp V_n.
$$
Apply \Cref{lem:shell-count} to $k$ and $k^2$.
For nonincreasing $k$, comparison on $\left[j-1,j\right]$, $j\ge2$, verifies
the sufficient integral condition.

\subsection{Proof of Corollary~\ref{cor:direct-support}}\label{app:support-rates}\label{app:capped-support}
The following argument uses the complete time-pair sums of the four
estimators. It reduces their remainder when the temporal supports contain
enough observations.

\begin{lemma}\label{lem:direct-capped-support}
For each score, nonzero Gram entry, or squared-residual support coordinate
$\nu$, let $I_{\alpha,\nu}$ indicate the union of its finitely many
temporal spline supports. Thus $\Pr\left(I_{\alpha,\nu}=1\right)\le c_0/J$.
There are $P\le Cp$ coordinates by bounded spline overlap.
Let $b_{ik,\nu}=b_{ki,\nu}\ge0$ be a normalized site-pair majorant.
For within-site scores take $b_{ii,\nu}=M_2^{-1}$ on $N_i\ge2$
and zero otherwise. For pair scores take
$b_{ik,\nu}=\left(w_{ik}^{\left(\nu\right)}+w_{ki}^{\left(\nu\right)}\right)/M$, $i\ne k$,
where spatial coordinates use $w_{ik}^{\left(\nu\right)}=w_{ik}A_a\left(U_i\right)$;
all other entries are zero. These majorants also bound nonzero Gram
entries and squared-residual scores up to fixed constants.
For $0<\zeta<1$, put
$$
 L=\log\left(CmP/\zeta\right),\quad k_i=\min\left\{N_i,\left\lceil C_1N_i/J+L\right\rceil\right\},\quad r_{i,\nu}=\sum_k b_{ik,\nu}k_k,\quad e_{i,\nu}=k_i r_{i,\nu},
$$
where $C_1$ is sufficiently large, and define
$$
 v_\nu=\sum_i\left(k_i+c_0N_i/J\right)r_{i,\nu}^2,\quad \omega_\nu=\max_i\sum_k\kappa_{ik}e_{k,\nu}+\max_i r_{i,\nu},\quad \phi_\nu=\sum_{i,k}\kappa_{ik}^2e_{i,\nu}e_{k,\nu}.
$$
Under \MainCref{ass:direct-process}, for $r\ge2$,
$$
 \Pr\left\{\max_\nu|S_\nu-\E S_\nu|>
 C\left[\sqrt{r\max_\nu\left(\phi_\nu+v_\nu\right)}
           +r\max_\nu\omega_\nu+\zeta\right]\right\}
 \le CP \mathrm{e}^{-r}+\zeta.
$$
For time-only scores the threshold is
$C\left\{\sqrt{r\max_\nu v_\nu}+\zeta\right\}$.
The weighted conditions sufficient for \MainCref{cor:direct-support} are
$$
 \max_\nu\left(\phi_\nu+v_\nu\right)\le CV_\iota,\qquad
 \max_\nu v_\nu\le CV_{\iota,0},\qquad
 \max_\nu\omega_\nu
 \le C\left(\Theta_1\lambda_\iota/J^2+\lambda_{o,\iota}/J\right),
$$
over all the coordinate families needed by that estimator.
\end{lemma}
\begin{proof}
Write $K_{i,\nu}=\sum_j I_{ij,\nu}$.
Since $\E \mathrm{e}^{K_{i,\nu}}\le\exp\left\{\left(\mathrm{e}-1\right)c_0N_i/J\right\}$,
a union bound gives
$\Pr\left(\mathcal E^c\right)\le\zeta$ for
$\mathcal E=\left\{K_{i,\nu}\le k_i\text{ for all }i,\nu\right\}$.

For a residual-product coordinate, its symmetric matrix satisfies
$$
 |A_{\alpha\beta}|\le Cb_{s\left(\alpha\right)s\left(\beta\right),\nu}
 I_{\alpha,\nu}I_{\beta,\nu}.
$$
A diagonal squared-residual matrix instead satisfies
$$
 |A_{\alpha\alpha}|\le CI_{\alpha,\nu}
      \sum_\beta b_{s\left(\alpha\right)s\left(\beta\right),\nu}I_{\beta,\nu}.
$$
On $\mathcal E$, the sum of absolute row loads at site $i$ is at
most $Ce_{i,\nu}$, and any single observation-row load is at most
$Cr_{i,\nu}$.
For $\Sigma_T=\Cov\left(R\mid T\right)$, the symmetric matrix
$\Sigma_T^{1/2}A\Sigma_T^{1/2}$ and $\Sigma_TA$ have the same nonzero
eigenvalues, even for singular $\Sigma_T$ and indefinite $A$. The covariance-envelope bound, with the independent-noise
diagonal separated, therefore gives
$$
 \left\|\Sigma_T^{1/2}A\Sigma_T^{1/2}\right\|_{\rm op}
 \le \left\|\Sigma_TA\right\|_\infty
 \le C\left\{\max_i\sum_k\kappa_{ik}e_{k,\nu}+\max_i r_{i,\nu}\right\}.
$$

Expansion of $\operatorname{tr}\left(A\Sigma_T A\Sigma_T\right)$ and entrywise
absolute values give on $\mathcal E$
$$
 \left\|\Sigma_T^{1/2}A\Sigma_T^{1/2}\right\|_F^2
 \le C\sum_{i,k,u,v}b_{ik,\nu}b_{uv,\nu}
             k_i k_k k_u k_v\kappa_{ku}\kappa_{vi}.
$$
The count includes repeated observation identifiers.
Use $2\kappa_{ku}\kappa_{vi}\le\kappa_{ku}^2+\kappa_{vi}^2$.
For the first square, sum over $i,v$, and for the second, over $k,u$.
By symmetry of $b$, both sums are bounded by $C\phi_\nu$.
For within-site scores $i=k$ and $u=v$, so the product is already
$\kappa_{iu}^2$. The diagonal matrix for squared residuals gives the
same bound directly.

It remains to control the conditional mean $H_\nu\left(T\right)=\E\left(S_\nu\mid T\right)$.
Both this quantity and a time-only score are sums of bounded supported
two-time kernels. The population-projection subtraction is bounded by
the same majorant, since its projection function is uniformly bounded.
Define $H_\nu^{\rm cap}$ on the full independent-time product space
by retaining the first $k_i$ active labels at each site in fixed label
order, deleting edge terms incident to excluded labels.
It agrees with $H_\nu$ on $\mathcal E$.
Replacing $T_\alpha$, at site $i$, by an independent copy changes
at most two retained labels, so changes the capped score by at most
$Cr_{i,\nu}$. It has no effect if the old label is unselected and
the replacement time is outside the support. Consequently
$$
 \sum_\alpha \E\left[
  \left\{H_\nu^{\rm cap}\left(T\right)-H_\nu^{\rm cap}\left(T^{\left(\alpha\right)}\right)\right\}^2\mid T\right]
 \le C\sum_i\left(k_i+c_0N_i/J\right)r_{i,\nu}^2=Cv_\nu .
$$
The two-sided moment bound used in \Cref{lem:direct-max} now gives
$\left\|H_\nu^{\rm cap}-\E H_\nu^{\rm cap}\right\|_r\le C\sqrt{rv_\nu}$
under the original product law.
Normalization gives $\sum_{i,k}b_{ik,\nu}N_iN_k\le C$;
within-site scores use $N_i^2\le2\left(N_i\right)_2$ for $N_i\ge2$.
Thus both capped and original scores are uniformly bounded, and their
expectations differ by at most $C\zeta$.
Markov's inequality at an enlarged threshold and a union bound prove
the time-only assertion.

Finally, apply \Cref{lem:direct-quadratic} conditional on each deterministic
time array. On $\mathcal E$ its Frobenius and operator terms have the
bounds just proved. Conditional Markov's inequality, integration over
the time array and the time-only bound give the asserted probability.
\end{proof}

Since $P\lesssim p$ and $\zeta=(\mathrm e+m+p)^{-4}$, $L+1=O(\log(\mathrm e+m+p))$. The minimum-count condition thus gives $k_i\le C_1N_i/J+L+1=O(N_i/J)$ uniformly at contributing sites.
For pairs,
$$
 r_{i,\nu}\le C D_i^{\left(\nu\right)}/\left(N_iMJ\right),\qquad
 e_{i,\nu}\le C D_i^{\left(\nu\right)}/\left(MJ^2\right).
$$
Hence
$$
 v_\nu\le \frac{CJ^{-3}}{M^2}\sum_{i:N_i>0}\left(D_i^{\left(\nu\right)}\right)^2/N_i
 \le CV_{\iota,0},\qquad
 \phi_\nu\le\frac{CJ^{-4}\Theta_2}{M^2}\sum_i\left(D_i^{\left(\nu\right)}\right)^2\le CV_\iota.
$$
The last inequality follows from $2xy\le x^2+y^2$ and the row sums
of $(\kappa_{ik}^2)_{i,k}$. The operator norm instead gives
$\omega_\nu\le C\left(\Theta_1\lambda_\iota/J^2+\lambda_{o,\iota}/J\right)$.
For within-site scores,
$$
r_{i,\nu}\le C\left(N_i-1\right)/\left(M_2J\right),\qquad e_{i,\nu}\le C\left(N_i\right)_2/\left(M_2J^2\right).
$$
It follows that
$v_\nu\le CJ^{-3}\left(M_3+M_2\right)/M_2^2\le CV_{G,0}$.
The identity
$$
\left(N\right)_2^2=\left(N\right)_4+4\left(N\right)_3+2\left(N\right)_2
$$
and $J\ge1$ give $\phi_\nu\le CV_G$, with the same operator reduction.
Thus all weighted conditions in \Cref{lem:direct-capped-support} hold.

Take $\zeta=\zeta_n$ and $r=C_\eta\log\left(\mathrm{e}+p\right)$.
The Gram maximum-entry error is
$O_p\left\{\sqrt{V_{\iota,0}\ell}+\zeta_n\right\}$.
The score-to-fit bound in \Cref{app:within-scores} and the stated Gram condition give \MainEqref{eq:direct-support} under the weighted conditions as well.

The weighted conditions permit sparsely sampled sites with small weights.
For example, for independent curves, $m-1$ sites with
$N\gtrsim J\log\left(\mathrm{e}+m+p\right)$ and one site with two observations have
$M_2\asymp mN^2$. The sparse site contributes $O\left(M_2^{-2}\right)$ to
$v_\nu,\phi_\nu$ and $O\left(M_2^{-1}\right)$ to its row load, all dominated by
the dense-site bounds. A minimum count of two is therefore compatible
with the weighted conditions.

For regular balanced designs with
$\lambda_\iota\lesssim H^{-1}$ and
$\lambda_{o,\iota}\lesssim\left(H\bar N_n\right)^{-1}$, let $S_\iota=1$ for temporal fits
and $S_\iota=J_s^d$ for spatial splines. Under the count condition in
\MainCref{cor:direct-support}, its complete feasible upper bound is
\begin{equation}\label{eq:dense-complete}
 b_\iota+
 \sqrt{\frac{S_\iota\ell}{H}
       \left(\Theta_2+\frac{J}{\bar N_n}+\frac{J^2}{\bar N_n^2}\right)}
 +\frac{S_\iota\ell}{H}\left(\Theta_1+\frac{J}{\bar N_n}\right)
 +S_\iota J^2\zeta_n+e_{\mu,\iota,n}+e_{\mu,\iota,n}^2 .
\end{equation}
In \eqref{eq:dense-complete}, $H=m_n$ for within-site estimation, $H=H_P$ for fixed-lag and local-kernel estimation, and $H=H_{h_0}$ for spatial splines, where $S_\iota$ already accounts for spatial smoothing. We impose the coordinate-load condition for spatial splines.
The approximation term $b_\iota$ is the corresponding bias in \MainCref{tab:rate-components}.
The empirical Gram condition is
$$
 \sqrt{\frac{S_\iota\ell}{H}\left(\frac{J}{\bar N_n}+\frac{J^2}{\bar N_n^2}\right)}
       +S_\iota J^2\zeta_n=o\left(1\right).
$$
We assume the leverage inequalities for the given design.
For the three temporal fits, $J=J_c$, $S_\iota=1$ and $p\asymp J_c^2$.
The count condition gives $J_c/\bar N_n=O\{1/\log(\mathrm e+m_n+p)\}$,
and $J_c^2\zeta_n=O\{(m_n+p)^{-3}\}$. Thus if
$\Theta_1\asymp\Theta_2\asymp\theta$ and $\theta\ell/H\to0$,
the Gram condition holds and both remainder terms in the oracle bound
are $o\{(\theta\ell/H)^{1/2}\}$.

Take common upper bounds on the logarithmic factors at the proposed resolutions and $L_{\rm occ}\asymp\log\left(\mathrm{e}+m+p\right)$. The constraint $J\lesssim \bar N_n/L_{\rm occ}$ bounds the sampling fluctuation by the curve-level term. Applying the balance in \Cref{app:main-proofs} to that term and $S_\iota\Theta_1\ell/H$ gives, before lag and local-stationarity biases,
\begin{align*}
 r_t&=\left(\Theta_2\ell/H\right)^{1/2}+\Theta_1\ell/H+\left(L_{\rm occ}/\bar N_n\right)^q,\\
 r_s&=\left(\Theta_2\ell/H\right)^{s/\left(2s+d\right)}+\left(\Theta_1\ell/H\right)^{s/\left(s+d\right)}+\left(L_{\rm occ}/\bar N_n\right)^q .
\end{align*}
For $r=r_t$ or $r_s$, respectively, take $J\asymp r^{-1/q}$ with small enough constant; the last term enforces the count constraint. If $\Theta_1\asymp\Theta_2$ and $\Theta_2\ell/H\to0$, the temporal root order holds for $\bar N_n\gtrsim L_{\rm occ}\left(H/\left(\Theta_2\ell\right)\right)^{1/\left(2q\right)}$, a factor $L_{\rm occ}\sqrt{\Theta_2}$ above the principal boundary in \Cref{app:direct-rates}. In this regime the operator-bias term $\left(\Theta_1\ell/H\right)^{q/\left(q+2\right)}$ disappears even for $0<q<2$.
For a local kernel use $s=\gamma_u$, $a\asymp r^{1/s}$, and let
$H$ in this display denote the global pair scale before localization.
Its actual site-weight and spatial-mass conditions must hold at this bandwidth.
For all four estimators the temporal operator term $\Theta_1\ell/H$
is of smaller order than $\sqrt{\Theta_2\ell/H}$ if and only if
$\Theta_1^2\ell/(H\Theta_2)\to0$.
Add the applicable lag and local-stationarity biases in both cases.

Under the separate count and Gram conditions in \Cref{secS5.4}, the pooled mean
has constrained rate
$$
 \left(\frac{\Theta_1\ell_\mu}{m}\right)^{1/2}
       +\left(\frac{L_{{\rm occ},\mu}}{\bar N_n}\right)^{q_m^*}.
$$
For spatial mean smoothness $s_\mu$, the analogous rate is
$$
 \left(\frac{\Theta_1\ell_\mu}{m}\right)^{s_\mu/\left(2s_\mu+d\right)}
       +\left(\frac{L_{{\rm occ},\mu}}{\bar N_n}\right)^{q_m^*}+L_n^{-1}.
$$
For local fits, use the mean adjustments in \MainCref{sec:feasible}.
The general first-stage bound remains an
alternative when dense sampling is unavailable.
In particular, a within-site oracle rate governed by $\Theta_2$
need not be the feasible rate if the mean error governed by $\Theta_1$
is larger.

\begin{proposition}\label{prop:support-inputs}
Suppose the centered curves have uniformly bounded marginal
sub-Gaussian norms and admit representations
$X_i\left(t\right)=F_i\left(t,\left(\xi_v\right)_{v\in I_i}\right)$, where the inputs are mutually
independent and the input sets $I_i$ are deterministic.
Keep the independent observation-time and error conditions.
Combine the two directed orientations of each site pair into one unit;
within-site scores have one unit per site.
Join units whose field-input sets or measurement-error inputs intersect,
and let $\chi$ be a proper coloring number of this graph.
On the support event of \Cref{lem:direct-capped-support}, let $h_{u,\nu}$
bound the absolute coefficient mass of unit $u$.
The lemma remains valid with
$$
 \phi_\nu=\chi\sum_u h_{u,\nu}^2,\qquad
 \omega_\nu=\chi\max_u h_{u,\nu},
$$
and its unchanged $v_\nu$. The population-design and empirical-Gram
conditions and the feasible residual-transfer step are retained.
For mutually independent whole curves and balanced dense counts,
$$
 \left\|\hat G^\circ-G\right\|_\infty
 =O_p\left\{J^{-q_G^*}+\sqrt{\ell/m}+\ell/m+J^2\zeta\right\}.
$$
The corresponding pooled mean has error
$O_p\left\{J_m^{-q_m^*}+\sqrt{\ell_\mu/m}+J_m\zeta_\mu\right\}$
under its separate count and Gram conditions.
\end{proposition}
\begin{proof}
Conditional on the times, each centered unit contribution $Z_u$ satisfies
$\left\|Z_u\right\|_r\le Cr h_u$, $r\ge2$: apply Hölder's inequality to each
residual product and sum its absolute coefficients. Expansion of the centered MGF,
using $\left(Crh\right)^r\le r!\left(C'h\right)^r$, shows that independent unit sums have
log MGF at most $Ct^2\sum_u h_u^2/\left(1-C|t|\max_u h_u\right)$.
Units in each color class are conditionally independent. Hölder's
inequality across colors gives the full log MGF bound
$$
 \log \E\exp\left(t\sum_u Z_u\right)
 \le \frac{C\chi t^2\sum_u h_u^2}
              {1-C\chi|t|\max_u h_u}.
$$
The resulting deviation bound is
$$
 C\left\{\sqrt{\chi r\sum_u h_u^2}+\chi r\max_u h_u\right\},
$$
with failure probability $2\mathrm{e}^{-r}$.
The conditional-mean, time-only, Gram and residual-support arguments of
\Cref{lem:direct-capped-support} then apply without change.

For independent curves the within-site units are independent, and
$$
 h_i\le Ck_i^2/M_2\le C\left(N_i\right)_2/\left(M_2J^2\right).
$$
Thus $\sum_i h_i^2\lesssim\left(mJ^4\right)^{-1}$ and
$\max_i h_i\lesssim\left(mJ^2\right)^{-1}$ for balanced dense counts.
The time-only term after inversion is
$O_p\left\{\sqrt{J\ell/\left(mN\right)}+J^2\zeta\right\}$, absorbed by the displayed rate.
For a linear mean score, the triangle inequality for the sub-Gaussian
norm bounds the site contribution by $C|w_i|k_i$.
Independence across sites gives the mean bound, with the same capped
time-only and Gram arguments. Feasible covariance estimation adds
the applicable complete mean rate and its square.

For independent curves and a site-pair graph of maximum degree
$\Delta$, the unit graph is its line graph and
$\chi\le2\Delta-1$. For comparable weights on a regular degree-$\Delta$
design, $\sum_u h_u^2\lesssim\left(m\Delta J^4\right)^{-1}$ and
$\max_u h_u\lesssim\left(m\Delta J^2\right)^{-1}$.
Consequently the same dense polynomial orders hold for pair scores.
For nonlinear inputs use the actual unit graph and weighted quantities
above, rather than identifying its coloring number with a covariance
row sum. Linear first-stage scores are handled by coloring the site-input
graph and applying Hölder's inequality to their sub-Gaussian MGFs.
\end{proof}

Uniform marginal tails allow more within-curve distributions than
covariance-relative joint linear sub-Gaussianity. For example, let
$\varphi_k$ be disjoint smooth bumps accumulating at zero and let
$a_k$ decrease fast enough that all derivatives of
$X_i\left(t\right)=\sum_k a_k\xi_{ik}\varphi_k\left(t\right)$ are uniformly bounded.
Take independent coefficients with
$\Pr\left(\xi_{ik}=\pm1\right)=\varepsilon_k/2$,
$\Pr\left(\xi_{ik}=0\right)=1-\varepsilon_k$, and $\varepsilon_k\downarrow0$.
These are bounded independent whole curves of unrestricted temporal rank.
At a bump center the ratio of the sub-Gaussian norm to the standard
deviation is
$$
 \left\{\varepsilon_k\log\left(1+1/\varepsilon_k\right)\right\}^{-1/2}\longrightarrow\infty.
$$
They satisfy \Cref{prop:support-inputs} but not a uniform
covariance-relative linear tail condition.

\subsection{Proof of Corollary~\ref{cor:whole-unit-support}}\label{app:whole-unit}
A unit comprises all terms associated with one site or one unordered site pair; for local approximations, these units are grouped into blocks.
Use the relevant smoothness and spline orders in \MainCref{ass:cov-smooth}. For spatial splines also use \MainCref{ass:spatial-spline-cov} and the spatial eigenvalue and coordinate-load clauses of \Cref{ass:spatial-spline-cov-design}.
The stochastic conditions in this subsection replace
\Cref{ass:smoothing}, the inverse-growth clause of
\Cref{ass:pair-reg}, and (\ref{eq:sp-gram-small}) for these results.

Let $P$ count all score, nonzero Gram and squared-residual coordinates.
Fixed spline order gives $P\le Cp$. For $0<\eta,\zeta<1/4$, put
$$
 \ell=\log\left(CP/\eta\right),\qquad L_c=\log\left(CmP/\zeta\right),\quad L_y=\log\left\{C\left(\mathrm{e}+M_1+m+P\right)/\zeta\right\}.
$$
For a sufficiently large fixed $C_0$, set
$$
 k_i=\min\left\{N_i,\left\lceil C_0N_i/J+L_c\right\rceil\right\}.
$$
Here $k_i$ is a count cap; $k_{ik}$ below remains the spatial
approximation kernel. In the covariance bounds below, set $D=1$ for independent
curves and for the input graph in \Cref{prop:whole-unit-graph}, and
$D=1+L_y$ for the local approximations in \Cref{prop:whole-unit-block}.

All constants below are uniform in the counts and resolutions. Spatial
dimension, spline orders, tail bounds, density bounds, and population
inverse-Gram constants are fixed. Counts, weights, and resolutions are
deterministic. A simultaneous finite collection of resolutions can be
included by enlarging the coordinate count $P$.

\begin{lemma}
\label{lem:whole-unit-clip}
Let $Z_{u\nu}$, $\nu\le P$, be square-integrable unit contributions. Suppose a
proper $\chi$-coloring makes the units within each color jointly
independent. Let $\tau_{u\nu}$ be deterministic, and assume
$$
 \Pr\left\{\exists u,\nu:|Z_{u\nu}|>\tau_{u\nu}\right\}\le\zeta.
$$
Put
$$
 V=\chi\max_\nu\sum_u\operatorname{Var}\left(Z_{u\nu}\right),\quad
 T=\chi\max_{u,\nu}\tau_{u\nu},\quad
 \beta=\max_\nu\sum_u
 E\left\{|Z_{u\nu}|1_{\left\{|Z_{u\nu}|>\tau_{u\nu}\right\}}\right\}.
$$
Then, for $x\ge1$,
$$
 \Pr\left\{\max_{\nu\le P}\left|\sum_u\left(Z_{u\nu}-EZ_{u\nu}\right)\right|
 >C\left(\sqrt{Vx}+Tx\right)+\beta\right\}\le2P\mathrm{e}^{-x}+\zeta.
$$
If $\delta_{u\nu}=\Pr\left(|Z_{u\nu}|>\tau_{u\nu}\right)$, then
$\beta\le\max_\nu\sum_u\left\|Z_{u\nu}\right\|_2\sqrt{\delta_{u\nu}}$.
\end{lemma}
\begin{proof}
Clip each $Z_{u\nu}$ to the interval $[-\tau_{u\nu},\tau_{u\nu}]$.
For an independent copy $Z'$, the contraction property gives
$$
 2\operatorname{Var}\left\{\operatorname{clip}\left(Z\right)
 \right\}=E|\operatorname{clip}\left(Z\right)-\operatorname{clip}\left(Z'\right)|^2
 \le E|Z-Z'|^2=2\operatorname{Var}\left(Z\right).
$$
Within each color the centered clipped variables satisfy the bounded-variable Bernstein moment condition with their original variances and scale $2\max_u\tau_{u\nu}$. The color-wise MGF argument in the proof of \Cref{prop:support-inputs} multiplies both proxies by $\chi$. Apply the two-sided tail bound and a union bound over coordinates. On the stated event the raw and clipped sums coincide, but their expectations differ by at most $\beta$; the last assertion follows by Cauchy--Schwarz.
\end{proof}

\begin{theorem}
\label{thm:whole-unit-within}
Suppose the curves are mutually independent, jointly measurable and satisfy $\sup_{i,t}\left\|X(S_i,t)\right\|_{\psi_2}\le K$.
For a score coordinate use the complete site unit
$$
 Z_{i,ab}=M_2^{-1}\sum_{j\ne k}B_a\left(T_{ij}\right)B_b\left(T_{ik}\right)
 \left\{R_{ij}R_{ik}-G_J\left(T_{ij},T_{ik}\right)\right\}.
$$
Use the same normalization for Gram entries and for squared-residual
support scores, retaining both temporal factors. Define
$$
 v_G=\frac{2M_2J^{-2}+4M_3J^{-3}+M_4J^{-4}}{M_2^2},\;
 v_{G,0}=\frac{2M_2J^{-2}+4M_3J^{-3}}{M_2^2},\;
 c_G=\frac{\max_i\left(k_i\right)_2}{M_2}.
$$
For the second moments put
$$
 A_i=2\left(N_i\right)_2J^{-2}+4\left(N_i\right)_3J^{-3}+\left(N_i\right)_4J^{-4}.
$$
Increasing the fixed constants in the logarithms and caps if necessary,
the score and squared-residual deviations are bounded by
$$
 f_G=C\left\{\sqrt{v_G\ell}+c_G\ell\right\}+\beta_G,\qquad
 \beta_G\le\frac{C\mathrm{e}^{-L_c/2}}{M_2}\sum_i\sqrt{A_i}\le C\sqrt\zeta,
$$
and the Gram deviations by
$$
 g_G=C\left\{\sqrt{v_{G,0}\ell}+c_G\ell\right\}+\beta_{G,0},\qquad
 \beta_{G,0}\le C \mathrm{e}^{-L_c}\le C\zeta.
$$
These assertions hold jointly with probability at least
$1-C\eta-C\zeta$. If $C J^2g_G\le1/2$, then
$\oinf{\hat Q_G^{-1}}\le C J^2$ and
$$
 \left\|\hat G^\circ-G\right\|_\infty\le C\left(J^{-q_G^*}+J^2 f_G\right).
$$
If $J^2 f_G=O\left(1\right)$, the residual-mass condition follows.
\end{theorem}
\begin{proof}
For a fixed coordinate $(a,b)$, let $K_i$ count the observation times
at site $i$ in the union of the two spline supports.
This count is binomial with success probability at most $C/J$.
The exponential moment bound gives
$\Pr(K_i>k_i)\le C\mathrm{e}^{-L_c}$. Thus with probability at least
$1-C\zeta$ all counts satisfy their bounds simultaneously.

Write $Z_i=Z_{i,ab}$ and put
$W_i=(K_i)_2/M_2$ and $Z_i^*=Z_i1_{\{K_i\le k_i\}}$.
As in the proof of \Cref{prop:support-inputs}, conditional H\"older
and the marginal sub-Gaussian bound give $\left\|Z_i\right\|_{r\mid T}\le CrW_i$
for $r\ge2$, also for either squared-residual score. Here $G_J$ is
bounded by \Cref{app:within-scores}. Only the count is truncated.
Since $W_i\le c_G$ on $\{K_i\le k_i\}$, integration over $T$ yields
$$
 E|Z_i^*-EZ_i^*|^r
 \le (2Cr)^r c_G^{r-2} EW_i^2
 \le r! C_1^r c_G^{r-2} EW_i^2 .
$$
The identity $(K_i)_2^2=2(K_i)_2+4(K_i)_3+(K_i)_4$ gives
$EW_i^2\le C A_i/M_2^2$, so $\sum_i EW_i^2\le C v_G$.
Bernstein's inequality for the independent centered variables and a
union bound over the coordinates give $C\left(\sqrt{v_G\ell}+c_G\ell\right)$
with failure probability at most $C\eta$. The population normal
equations center the original score. By Cauchy--Schwarz,
$$
 \sum_i |E(Z_i-Z_i^*)|
 \le C M_2^{-1}\mathrm{e}^{-L_c/2}\sum_i\sqrt{A_i}
 \le C\sqrt{\zeta},
$$
since $\mathrm{e}^{-L_c}\le C\zeta$ and $\sqrt{A_i}\le C(N_i)_2$.
On the simultaneous count event the original and truncated sums agree.

For Gram entries, disjoint observation pairs have zero covariance,
giving $v_{G,0}$ by the count in \Cref{lem:G-proj-gram}.
Apply \Cref{lem:whole-unit-clip} with caps $C(k_i)_2/M_2$.
Each untruncated entry at site $i$ is bounded by $C(N_i)_2/M_2$,
so the total change in expectation is at most $C\mathrm{e}^{-L_c}$.

Apply the deterministic transfer in \Cref{app:within-scores} on the stated Gram event with $\kappa=J^2$. The support and both squared-residual bounds verify the residual-mass condition by the weighted Cauchy--Schwarz step in \Cref{lem:residual-support-derived}.
\end{proof}

For \MainCref{cor:whole-unit-support},
apply the deterministic reductions in \Cref{par:count-reductions}.
Consequently,
$$
 J^4v_G\lesssim m^{-1}\left(1+J/\bar N_n+J^2/\bar N_n^2\right),\qquad
 J^4v_{G,0}\lesssim m^{-1}\left(J/\bar N_n+J^2/\bar N_n^2\right),
$$
and $J^2c_G\lesssim m^{-1}\left(1+JL_c/\bar N_n\right)^2$.
Take $\zeta=S_n\left(K_c^2\right)^{-20}$ and
$\eta=S_n\left(K_c^2\right)^{-4}$; then $J^2\lesssim S_n\left(K_c^2\right)$
makes the post-inversion expectation shifts $O\left(S_n\left(K_c^2\right)^{-8}\right)$.
Both $\ell$ and $L_c$ are of order $\log S_n(K_c^2)$.
The score and Gram bounds now have the same term $J^2c_G\ell$.
The condition in \MainCref{cor:whole-unit-support} implies
$J^2g_G=o(1)$ and $\ell/m=o(1)$, hence also $J^2 f_G=o(1)$.
Substitution gives the asserted rate and, when $J\to\infty$, uniform consistency.

\begin{proposition}
\label{prop:whole-unit-graph}
Suppose $X_i\left(t\right)=F_i\left(t,\left(\xi_v\right)_{v\in I_i}\right)$ with independent primitive
inputs, deterministic input sets, joint measurability, and uniform
marginal sub-Gaussian tails. Include all observation times and all
measurement errors of each site among its unit inputs. Combine the
two directed orientations of an unordered pair $f=\left\{i,k\right\}$ into one
unit, but do not change their anchor factors. A valid coloring joins
any units with intersecting primitive inputs.

For temporal estimators let $a_{i\nu}=1$; for spatial coordinate $a$ let
$a_{i\nu}=A_a\left(U_i\right)$. Local anchor kernels are already included in $w$.
Suppress the design index on $M_P$ and $D_i^{(P)}$.
Put
$$
 b_{f\nu}=w_{ik}a_{i\nu}+w_{ki}a_{k\nu},\;
 A_{ik}=N_iN_kJ^{-2}
 +\left\{\left(N_i\right)_2N_k+N_i\left(N_k\right)_2\right\}J^{-3}
 +\left(N_i\right)_2\left(N_k\right)_2J^{-4},
$$
and let $A_{ik,0}$ omit the last term. Then valid score and Gram bounds are
\begin{align*}
 f_P&=C\left[\sqrt{\ell\chi\max_\nu\sum_f b_{f\nu}^2 A_{ik}/M^2}
 +\ell\chi\max_{f,\nu} b_{f\nu}k_i k_k/M\right]+\beta_P,\\
 g_P&=C\left[\sqrt{\ell\chi_0\max_\nu\sum_f b_{f\nu}^2 A_{ik,0}/M^2}
 +\ell\chi_0\max_{f,\nu} b_{f\nu}k_i k_k/M\right]+\beta_{P,0},
\end{align*}
where $\chi_0$ need only color shared time inputs,
$$
 \beta_P\le C\mathrm{e}^{-L_c/2}\max_\nu\sum_f\frac{b_{f\nu}\sqrt{A_{ik}}}{M}
 \le C\sqrt\zeta,\qquad
 \beta_{P,0}\le C\mathrm{e}^{-L_c}.
$$
The within-site graph analogue multiplies the within-site variance and
maximum cap by its site-color count. If $C\varkappa_\iota g_\iota\le1/2$, the
oracle error is at most $C(b_\iota+\varkappa_\iota f_\iota)$, with $b_\iota,\varkappa_\iota$ from \MainCref{tab:rate-components}.
The same $f_P$ bounds the centered squared-residual masses.
\end{proposition}
\begin{proof}
For each pair and coordinate, let $K_i,K_k$ count observations in the
union of the temporal supports for both orientations. With
$W_f=b_{f\nu}K_iK_k/M$, the conditional $L^r$ norm of the score
contribution is at most $CrW_f$ as in \Cref{thm:whole-unit-within}:
the population fit is bounded by the same argument, since the spatial
coordinate mass and inverse norm have cancelling factors $J_s^{-d}$ and $J_s^d$.
This includes the incoming weight $A_a(U_k)$ for spatial splines.
Independence of the observation times across sites gives
$EW_f^2\le C b_{f\nu}^2 A_{ik}/M^2$ by expanding
$K_i^2K_k^2=\{(K_i)_2+K_i\}\{(K_k)_2+K_k\}$.
Set each contribution to zero if $K_i>k_i$ or $K_k>k_k$.
This preserves independence within each color. Center the truncated
contributions individually, since only the sum of the original scores
has mean zero. The preceding moment argument with cap
$b_{f\nu}k_i k_k/M$ and the color-wise MGF bound in
\Cref{lem:whole-unit-clip} give $f_P$ for scores and squared-residual
masses. Cauchy--Schwarz gives $\beta_P$ using the two count failure
probabilities. For the Gram entries, disjoint time indices give zero
covariance, so the last term of $A_{ik}$ drops out. Apply
\Cref{lem:whole-unit-clip} with the same caps and the time-only coloring,
then use the inverse bound as in \Cref{thm:whole-unit-within}.

For independent whole curves the unit graph is the line graph of the
active undirected site graph. If its maximum degree is $\Delta\ge1$,
its maximum line-graph degree is at most $2\Delta-2$, so greedy coloring
gives $\chi\le2\Delta-1$. If the site input-overlap graph has maximum
degree $D_X$, the same counting gives $\chi\le2\left(D_X+1\right)\Delta$.
Use these bounds for $\chi$ in the weighted unit inequalities above.
\end{proof}

\begin{proposition}
\label{prop:whole-unit-block}
Retain the independent-input localization in \Cref{ass:process},
but require only
uniform marginal sub-Gaussian tails for the original field and errors.
Write $\epsilon_r=\sup_{i,t}\left\|X_i\left(t\right)-X_i^{\left[r\right]}\left(t\right)\right\|_4$ and choose $r$ with $\epsilon_r\le1$.
Assign each unordered pair to one of its sites, chosen deterministically, and partition
owner sites into cubes of side $8\left(1+R+r\right)$, with a fixed $4^d$ coloring.
Let $c_B$ be the maximum, over blocks and coordinates, of the sums of
$\left(k_i\right)_2/M_2$ for within-site units, or of
$b_{f\nu}k_i k_k/M$ for pair units assigned to that block.

Let $v$ bound the sum of absolute covariances of the original
units. Valid choices for within-site and pair scores are, respectively,
$$
 v_G^{\rm loc}=C M_2^{-2}\left[
 M_2J^{-2}+M_3J^{-3}+M_4J^{-4}
 +J^{-4}\sum_{i\ne k}\left(N_i\right)_2\left(N_k\right)_2 k_{ik}\right],
$$
$$
 v_P^{\rm loc}=C M^{-2}\left[
 H_2J^{-2}+H_3J^{-3}+J^{-4}\sum_{i,k}D_iD_k k_{ik}\right],
$$
with $H_2,H_3$ as in \Cref{lem:pair-collisions}.
Spatial coordinates use their actual anchor
weights and incoming loads, always with denominator $M$.
Here $k_{ik}$ is the two-set kernel from the local-$L^4$ approximation.
For \eqref{eq:process-localization} it is a constant
multiple of $\exp\left(-c\left\|S_i-S_k\right\|/3\right)$, capped at one.
Then, with failure probability at most
$C\eta+C\zeta+C M_1\epsilon_r^4$, all score coordinates satisfy
$$
 |S_\nu|\le C\left[
 \sqrt{\ell\left(v+\epsilon_r\right)}+D\ell c_B
 +\sqrt{\zeta+M_1\epsilon_r^4}
 +\epsilon_r\sqrt{P/\eta}\right].
$$
For the empirical Gram use $g_P$ in
\Cref{prop:whole-unit-graph}, with the graph joining shared time inputs,
regardless of the field-input graph. For within-site fitting use $g_G$
in \Cref{thm:whole-unit-within}. These time-only bounds require no field
localization. The oracle bound is $C\left(b_\iota+\varkappa_\iota f_\iota\right)$ when
$C\varkappa_\iota g_\iota\le1/2$, where $f_\iota$ is the displayed score bound.
\end{proposition}
\begin{proof}
The proofs of \Cref{lem:score-localization,lem:two-set} use only uniform
fourth moments, independent local inputs and an $L^4$ approximation
bound. They therefore apply here, with $\epsilon_r$ replacing the
exponential approximation error. The collision counts in
\Cref{lem:G-score-spatial,lem:pair-collisions} then give the stated
variance proxies, including all four cross-site kernels. In particular,
$\sum_{i,k}D_iD_k k_{ik}\le\Theta\sum_iD_i^2$.

By the same localization bounds, the sum of approximated block variances
is at most $C\left(v+\epsilon_r\right)$, and the maximum aggregate approximation
error is at most $C\epsilon_r\sqrt{P/\eta}$ with failure $C\eta$.
The marginal tail bound gives
$\Pr\left(\max_{ij}|R_{ij}|>C\sqrt{L_y}\right)\le CM_1\mathrm{e}^{-L_y}$.
With failure at most $C M_1\epsilon_r^4$, every sampled approximation
error is at most one. Intersecting this with the original sampled-value
and support events bounds each approximate block by $CDc_B$.
The sum of its raw $L^2$ norms is bounded, so its clipping expectation
shift is at most $C\sqrt{\zeta+M_1\epsilon_r^4}$.
Separated same-color blocks have disjoint enlarged input regions,
including the observation times and errors at their sites. Apply
\Cref{lem:whole-unit-clip} to complete blocks, then undo localization.
For Gram units disjoint observation identifiers are independent, so
only the first two collision orders remain.
\end{proof}

\begin{lemma}
\label{lem:whole-unit-mean}
Use the mean regularity, population design, weights $w_{i\nu}$, inverse scale $\kappa_\mu$ and coordinate-mass bounds of \Cref{lem:first-stage-rates}. Assume a uniformly bounded mean and population-projection discrepancy, and the process conditions of \Cref{prop:whole-unit-graph} or \Cref{prop:whole-unit-block}.
Use $J_m$ and define $\ell_\mu,L_c^\mu,L_y^\mu$
as above at mean resolution and coordinate count $P_\mu$.
For the mean fit let $\delta_i^\mu=C\mathrm{e}^{-L_c^\mu}+CN_i\mathrm{e}^{-L_y^\mu}$.
Put
$$
 A_i^\mu=N_i/J_m+\left(N_i\right)_2/J_m^2,\quad
 k_i^\mu=\min\left\{N_i,\left\lceil C_0N_i/J_m+L_c^\mu\right\rceil\right\},\quad
 D_\mu=1+\sqrt{L_y^\mu}.
$$
For a proper site-input coloring,
$$
 f_\mu=C\left[\sqrt{\ell_\mu\chi_\mu
 \max_\nu\sum_i w_{i\nu}^2 A_i^\mu}
 +D_\mu\ell_\mu\chi_\mu\max_{i,\nu}|w_{i\nu}|k_i^\mu\right]
 +\beta_\mu,
$$
where
$\beta_\mu\le C\max_\nu\sum_i|w_{i\nu}|
\sqrt{A_i^\mu\delta_i^\mu}\le C\sqrt{\zeta_\mu}$
when $\sup_\nu\sum_i|w_{i\nu}|N_i\le C$.
Independence of all observation times gives the separate Gram bound
$$
 g_\mu=C\left[
 \sqrt{\ell_\mu\max_\nu\sum_iw_{i\nu}^2N_i/J_m}
 +\ell_\mu\max_{i,\nu}|w_{i\nu}|\right].
$$
If $C\kappa_\mu g_\mu\le1/2$, then the mean error is bounded by
$C(b_\mu+\kappa_\mu f_\mu)$.
For local-$L^4$ fields, replace the score coloring bound by the block
argument, using variance
$$
 C\max_\nu\left[
 \sum_i w_{i\nu}^2 A_i^\mu+
 J_m^{-2}\sum_{i\ne k}|w_{i\nu}w_{k\nu}|N_iN_k k_{ik}\right]
$$
and block caps $D_\mu\sum_{i\in B}|w_{i\nu}|k_i^\mu$, with the
localization and clipping shifts in \Cref{prop:whole-unit-block}.
\end{lemma}
\begin{proof}
A complete site mean score is
$w_{i\nu}\sum_j B_\nu\left(T_{ij}\right)\left\{R_{ij}+d_{i\nu}\left(T_{ij}\right)\right\}$,
where $d_{i\nu}$ is the bounded population-projection discrepancy.
Its raw second moment is bounded by $Cw_{i\nu}^2 A_i^\mu$,
by counting identical and distinct observation identifiers. Its cap is
$CD_\mu|w_{i\nu}|k_i^\mu$. The total population score is centered,
so \Cref{lem:whole-unit-clip} applies. A mean Gram entry is a sum over
independent individual times, with variance bounded by
$C\sum_iw_{i\nu}^2N_i/J_m$ and summand bound
$C\max_i|w_{i\nu}|$; scalar Bernstein proves its bound.
The population inverse, approximation, and perturbation arguments then
apply at the stated mean resolution. The two-set linear covariance
bound gives the displayed local-input variance and the complete-block
argument gives its concentration.

Include the $a_\mu^{2d+2}/J_m$-net of the region containing the sampled sites in $P_\mu$.
Its cardinality is
$$
 O\left\{\left(J_m a_\mu^{-\left(2d+2\right)}\right)^d\right\}.
$$
Use the interpolation bound in \Cref{lem:first-stage-rates} with
$R_\mu=b_\mu+\kappa_\mu f_\mu$. On the sampled-tail event
$\bar Y\le C\left(1+\sqrt{L_y^\mu}\right)$, giving error at most
$C\left(1+\sqrt{L_y^\mu}+R_\mu\right)a_\mu^{d+1}$. Since $\bar Y=O_p(1)$,
this error is $O_p(a_\mu^{d+1})$ when $R_\mu\to0$, hence absorbed by
$a_\mu^{\gamma_\mu}$. For a single target-centered fit retain the
displacement term of \Cref{lem:first-stage-rates}.
\end{proof}

\begin{corollary}
\label{cor:whole-unit-feasible}
Use any proved unit or block score bound $f_\iota$ above and its corresponding
Gram bound $g_\iota$. Require $C\varkappa_\iota g_\iota\le1/2$ and apply the score bound
also to both squared-residual masses. If $\varkappa_\iota f_\iota=O\left(1\right)$ for these
auxiliary masses, and the applicable complete first-stage rate tends to
zero, the four feasible errors are bounded in probability by
\begin{gather*}
 J_c^{-q_G^*}+J_c^2f_G+R_\mu^{\rm st}+\left(R_\mu^{\rm st}\right)^2,\quad J_c^{-q_C^*}+\rho^{\gamma_h}+J_c^2f_h +R_\mu^{\rm st}+\left(R_\mu^{\rm st}\right)^2,\\
 J_c^{-q_L^*}+a^{\gamma_u}+\rho^{\gamma_h}+L^{-1}+J_c^2f_{\rm loc} +R_\mu^{\rm loc}+\left(R_\mu^{\rm loc}\right)^2,\\
 J_s^{-q_{u,C}^*}+J_c^{-q_L^*}+\rho^{\gamma_h}+L^{-1} +J_s^dJ_c^2f_{\rm sp}+R_\mu^{\rm sp}+\left(R_\mu^{\rm sp}\right)^2.
\end{gather*}
Here the mean rates are the complete rates in
\Cref{lem:whole-unit-mean}, including any spatial displacement.
\end{corollary}
\begin{proof}
As in \Cref{lem:residual-support-derived}, the weighted population Gram row sums bound expected support and squared-residual masses by $C/\varkappa_\iota$. Here the assumed unit or block bounds control their fluctuations on that scale, so \MainCref{prop:residual-replacement} applies with the mean rate in \Cref{lem:whole-unit-mean}.
\end{proof}

\begin{corollary}
\label{cor:whole-unit-rates}
Take $H=m$ for within-site estimation and $H=H_{h_0}$ for pair estimation before spatial smoothing. For local kernels require $H_{u_0,h_0}\asymp Ha^d$. Set $S_\iota=1$ for pooled temporal fits, $S_\iota=a^{-d}$ for local kernels and $S_\iota=J_s^d$ for spatial splines. Assume $N_i\asymp\bar N_n$, $1\le\theta_{\rm s}\le\theta_{\rm d}$ and
$$
 \varkappa_\iota^2 v_\iota\lesssim\frac{S_\iota}{H}
 \left\{\theta_{\rm d}+\theta_{\rm s}\left(J/\bar N_n+J^2/\bar N_n^2\right)\right\},\qquad
 \varkappa_\iota c_\iota\lesssim\frac{S_\iota\mathfrak b}{H}
                    \left(1+JL_c/\bar N_n\right)^2.
$$
For graphs $c_\iota$ includes the number of colors; for blocks $c_\iota=c_B$. The preceding bounds give
$$
 b_\iota+\sqrt{\frac{S_\iota\ell}{H}
 \left\{\theta_{\rm d}+\theta_{\rm s}\left(\frac{J}{\bar N_n}+\frac{J^2}{\bar N_n^2}\right)\right\}}
 +\frac{S_\iota\mathfrak b D\ell}{H}
       \left(1+\frac{JL_c}{\bar N_n}\right)^2+\Gamma_\iota
 +e_{\mu,\iota}+e_{\mu,\iota}^2.
$$
Here $\Gamma_\iota$ is the remainder from clipping and localization after Gram inversion. Independent within-site units have
$\theta_{\rm d}=\theta_{\rm s}=\mathfrak b=O\left(1\right)$ when $M_2\asymp m\bar N_n^2$,
as ensured by \MainCref{ass:counts} and \MainCref{ass:balanced}.
Other count arrays retain the factorial-count proxies of
\Cref{thm:whole-unit-within}. With a site input-overlap graph of
maximum degree $D_X$, regular pair incidence gives these parameters
$O\left(D_X+1\right)$. For geometric blocks, balanced site and spatial-coordinate weights
give $\left(\theta_{\rm d},\theta_{\rm s},\mathfrak b\right)=\left(\Theta,1,B\right)$;
the coarser $\left(\Theta,\Theta,B\right)$ is also valid.
For example, for pooled and spatial pair graphs put
$l_{f\nu}=b_{f\nu}N_iN_k/M_P$. Sufficient graph load checks are
$$
 \chi H_P S_\iota\max_\nu\sum_f l_{f\nu}^2\lesssim\theta_{\rm s},\qquad
 \chi H_P\max_{f,\nu}l_{f\nu}\lesssim\mathfrak b .
$$
Regular degree-$\Delta$ graphs with comparable weights have
$|E|\asymp m\Delta$, $M_P\asymp m\Delta \bar N_n^2$ and
$H_P\asymp m$; the factor $\Delta$ in the coloring cancels
against these masses. Spatial fits also require the coordinate
square-load reduction. For local fits apply these checks with their
actual localized $H_P$ and with $S_\iota=1$, using the translated
anchor and partner windows; the comparison $H_P\asymp Ha^d$
then gives the displayed unlocalized reduction. For blocks the second check is instead
$H_P\max_{B,\nu}\sum_{f\ {\rm owned\ in}\ B}l_{f\nu}\lesssim B$.
Arbitrary weights use the original unit and block formulas.

Use deterministic common upper bounds on the logarithmic factors at the chosen resolutions,
and set
$$
 A_d=\theta_{\rm d}\ell/H,\quad A_s=\theta_{\rm s}\ell/\left(H\bar N_n^2\right),\quad
 E_0=\mathfrak b D\ell/H,\quad
 E_2=\mathfrak b D L_c^2\ell/\left(H\bar N_n^2\right).
$$
For temporal smoothness $q>0$, the complete optimized temporal upper
rate is
$$
 r_t=A_d^{1/2}+A_s^{q/\left(2q+2\right)}+E_0+E_2^{q/\left(q+2\right)}.
$$
For spatial smoothness $s>0$, the corresponding joint upper rate is
$$
 r_s=A_d^{s/\left(2s+d\right)}
 +A_s^{sq/\left(2sq+dq+2s\right)}
 +E_0^{s/\left(s+d\right)}
 +E_2^{sq/\left(sq+dq+2s\right)}.
$$
Use $q=q_G^*$ or $q_C^*$ for the first two estimators. For the local
kernel use $s=\gamma_u$, $q=q_L^*$ and $a\asymp r_s^{1/s}$; for the
spatial spline use $s=q_{u,C}^*$ and $q=q_L^*$.
Under the same empirical Gram and geometric conditions, add the lag and
local-stationarity biases where applicable, $\Gamma_\iota$, and the
complete mean error and its square.
\end{corollary}
\begin{proof}
The intermediate square-root term is bounded by the sum of the dense
and quadratic sampling terms, since $x\le\left(1+x^2\right)/2$ and
$\theta_{\rm s}\le\theta_{\rm d}$. The clipping term is bounded by
$CS_\iota\left(E_0+E_2J^2\right)$. The four terms to balance are therefore $\sqrt{A_dS_\iota}$, $\sqrt{A_sS_\iota}J$, $S_\iota E_0$, and $S_\iota E_2J^2$. The substitution at the start of \Cref{app:main-proofs} gives $r_t$ for $S_\iota=1$ and $r_s$ for $S_\iota\asymp r_s^{-d/s}$, for every fixed $q>0$.
If $r_0$ denotes the first two terms only, a sufficient condition for
both clipping terms to be absorbed is
$$
 \frac{\mathfrak b}{\min\left(\theta_{\rm d},\theta_{\rm s}\right)}D L_c^2 r_0=O\left(1\right);
$$
replace $O\left(1\right)$ by $o\left(1\right)$ for a negligible remainder. The exact weaker
condition is the displayed clipping term evaluated at the principal
resolutions being $O\left(r_0\right)$ or $o\left(r_0\right)$.
\end{proof}

The first two terms of $r_t$ meet at
$$
 \bar N_n\asymp\sqrt{\theta_{\rm s}/\theta_{\rm d}}
       \left\{H/\left(\theta_{\rm d}\ell\right)\right\}^{1/\left(2q\right)};
$$
for $r_s$ the exponent $1/\left(2q\right)$ is replaced by
$s/\left\{q\left(2s+d\right)\right\}$. For bounded dependence this is $\bar N_n\asymp J$.
If the logarithms are $O\left(\log\mathcal S\right)$, where
$\mathcal S=\mathrm{e}+m+M_1+P+P_\mu+\varkappa_\iota+\kappa_\mu$, the sufficient
remainder condition for independent curves or bounded input degree
is $r_0\log^2\mathcal S=o\left(1\right)$, since $D=1$. For exponential local approximation
with fixed pair reach, $B/\Theta=O\left(\log^d\mathcal S\right)$ on the
full-dimensional design. The coarser choice
$\left(\Theta,\Theta,B\right)$ consequently needs
$r_0\log^{d+3}\mathcal S=o\left(1\right)$; the sharper sampling reduction
$\left(\Theta,1,B\right)$ retains $BDL_c^2r_0=o\left(1\right)$.

The expectation and localization errors can be made explicit uniformly
in the resolutions. Choose $\zeta=\zeta_\mu=\mathcal S^{-20}$,
$\eta=\mathcal S^{-4}$, and, in the local-input case,
$\epsilon_r\le\mathcal S^{-40}$.
The post-inversion shifts
$$
 \varkappa_\iota\sqrt{\ell\epsilon_r},\quad
 \varkappa_\iota\sqrt{\zeta+M_1\epsilon_r^4},\quad
 \varkappa_\iota\epsilon_r\sqrt{P/\eta}
$$
and their mean counterparts are $O\left(\mathcal S^{-8}\right)$.
Independent and exact graph bounds have only their clipping shifts.

The regular first-stage bound, at its own resolution,
is
$$
 b_\mu+\sqrt{\frac{S_\mu\ell_\mu}{H_\mu}
       \left(\theta_{\mu d}+\theta_{\mu s}J_m/\bar N_n\right)}
 +\frac{S_\mu\mathfrak b_\mu D_\mu\ell_\mu}{H_\mu}
       \left(1+J_m L_c^\mu/\bar N_n\right)+\Gamma_\mu .
$$
Here $S_\mu=1$ or $J_{s,\mu}^d$; a local fit uses its actual
local mass, comparable to $m a_\mu^d$ in a regular design.
Define
$$
 A_{\mu d}=\frac{\theta_{\mu d}\ell_\mu}{H_\mu},\quad
 A_{\mu s}=\frac{\theta_{\mu s}\ell_\mu}{H_\mu \bar N_n},\quad
 E_{\mu0}=\frac{\mathfrak b_\mu D_\mu\ell_\mu}{H_\mu},\quad
 E_{\mu1}=\frac{\mathfrak b_\mu D_\mu L_c^\mu\ell_\mu}{H_\mu \bar N_n}.
$$
For pooled fitting the upper rate is
$$
 A_{\mu d}^{1/2}+A_{\mu s}^{q_m^*/\left(2q_m^*+1\right)}
 +E_{\mu0}+E_{\mu1}^{q_m^*/\left(q_m^*+1\right)}+\Gamma_\mu .
$$
For local or spatial fitting with spatial smoothness $s_\mu$,
the corresponding rate is
$$
 A_{\mu d}^{s_\mu/\left(2s_\mu+d\right)}
 +A_{\mu s}^{s_\mu q_m^*/\left(2s_\mu q_m^*+dq_m^*+s_\mu\right)}
 +E_{\mu0}^{s_\mu/\left(s_\mu+d\right)}
 +E_{\mu1}^{s_\mu q_m^*/\left(s_\mu q_m^*+dq_m^*+s_\mu\right)}
 +\Gamma_\mu+L_n^{-1}.
$$
For local optimization use $H_\mu=m$ before introducing
$a_\mu^{-d}$, and $s_\mu=\gamma_\mu$; for spatial splines use
$s_\mu=q_{u,\mu}^*$. The proof is the substitution argument of
\Cref{cor:whole-unit-rates}, with linear rather than quadratic powers
of $J_m$, applied to the mean bound in \Cref{lem:whole-unit-mean}.
A sufficient condition to absorb the mean clipping remainder is
$$
 \frac{\mathfrak b_\mu}{\min\left(\theta_{\mu d},\theta_{\mu s}\right)}
 D_\mu L_c^\mu r_{\mu,0}=O\left(1\right),
$$
where $r_{\mu,0}$ contains the first two mean terms.
The oracle covariance order is preserved when the complete mean rate
is of that order; a smaller complete mean rate guarantees oracle equivalence.

\subsection{Proof of Proposition~\ref{prop:residual-replacement}}\label{secS5.4}
Write $\Delta_\alpha=\hat m_\alpha-m_\alpha$ at each observation. On the observed data,
$$
 \hat R_\alpha\hat R_\beta-R_\alpha R_\beta
 =-\Delta_\alpha R_\beta-\Delta_\beta R_\alpha+\Delta_\alpha\Delta_\beta .
$$
Both errors are bounded by $e_{\mu,\iota,n}$. Thus \MainCref{ass:residual-mass} bounds the change in each normal-equation coordinate by $O_p\left\{\varkappa_\iota^{-1}\left(e_{\mu,\iota,n}+e_{\mu,\iota,n}^2\right)\right\}$. The empirical inverse cancels $\varkappa_\iota^{-1}$, and partition of unity gives the asserted uniform error.

To verify \MainCref{ass:residual-mass}, consider the three masses in
\Cref{lem:residual-support-derived}: the basis mass and the two
corresponding masses weighted by squared residuals. Their expectations
are $O(\varkappa_\iota^{-1})$ by bounded second moments and the
population Gram row sums. For \MainCref{thm:direct-oracles}, apply
\Cref{lem:direct-max,lem:direct-collisions} to each mass;
for \MainCref{cor:direct-support}, use \Cref{lem:direct-capped-support}
instead. In either case the fluctuations are $O_p(\varkappa_\iota^{-1})$
when the stochastic part of the corresponding oracle bound is $O(1)$.
Weighted Cauchy--Schwarz gives the claim.

Under \MainCref{ass:direct-process}, fix an estimator and a covariance target.
Suppose each observation has a single fitted mean in its pair criterion.
Write the vector of fitted means as $SY$, with $S$ and its tuning determined by the design.
Let $Z=Y-\mu$, where $\mu$ is the true mean vector, and let
$\Sigma=\Cov(Z\mid T)$, including measurement error.
With $L=I-S$ and $b=L\mu$, the fitted residual vector is $LZ+b$.
For any symmetric coordinate matrix $A$ of the normalized covariance
score, put $D=L^\top A L-A$. The difference of feasible and oracle
coordinates is exactly
$$
 Z^\top DZ+2 b^\top A L Z+b^\top A b .
$$
Its conditional mean is $\operatorname{tr}(D\Sigma)+b^\top A b$.
With $\ell=\log(\mathrm e+p)$, the maximum centered difference over
the $p$ coordinates is bounded in probability by a constant times
$$
 \max_A\left[\sqrt{\ell}
 \left\{\left\|\Sigma^{1/2}D\Sigma^{1/2}\right\|_F+
              \left\|\Sigma^{1/2}L^\top A b\right\|_2\right\}
 +\ell\left\|\Sigma^{1/2}D\Sigma^{1/2}\right\|_{\rm op}\right].
$$
This follows from \Cref{lem:direct-quadratic} and the corresponding
linear sub-Gaussian bound at moment order $\max(2,2\ell)$.
Adding the maximum absolute conditional mean and multiplying by the
row-sum norm of the empirical Gram inverse bounds the change in the fit.

For a mean-score coordinate let $w_{iq}$ be its normalized deterministic
site weight, and put
$$
 H_q^\mu=\sum_iw_{iq}^2N_i,\quad F_q^\mu=\sum_iw_{iq}^2N_i^2,\quad
 V_q^\mu=\frac{H_q^\mu}{J_m}
        +\frac{\Theta_1F_q^\mu-H_q^\mu}{J_m^2}.
$$
Also set $\lambda_\mu=\max_{i,q}|w_{iq}|N_i$,
$E_*^\mu=\max_{i,q}w_{iq}^2N_i$, $w_*^\mu=\max_{i,q}|w_{iq}|$.
The logarithmic factors are $L_\mu=\sqrt{\log\left(\mathrm{e}+M_1+p_\mu\right)}$
and $\ell_\mu=\log\left(\mathrm{e}+p_\mu\right)$.

\begin{lemma}\label{lem:direct-linear}
Suppose the field satisfies the covariance-relative joint linear
sub-Gaussian bound and covariance envelope implied by
\MainCref{ass:direct-process}. Let
$$
 S_q^\mu=\sum_iw_{iq}\sum_{j=1}^{N_i}b_q\left(T_{ij}\right)
 \left\{X_i\left(T_{ij}\right)+\sigma_i\left(T_{ij}\right)\varepsilon_{ij}+d_{iq}\left(T_{ij}\right)\right\}
 -\E\sum_iw_{iq}\sum_jb_q\left(T_{ij}\right)d_{iq}\left(T_{ij}\right),
$$
where $d_{iq}$ is uniformly bounded and $b_q$ is bounded with support
probability $O\left(J_m^{-1}\right)$. Then
\begin{equation}\label{eq:direct-mean-score}
 \max_q|S_q^\mu|
 =O_p\left\{\sqrt{\ell_\mu\max_qV_q^\mu}
              +\sqrt{\Theta_1}\lambda_\mu\ell_\mu\right\}.
\end{equation}
An alternative bound, using integrated linear functionals, gives
\begin{equation}\label{eq:direct-mean-min}
 \max_q|S_q^\mu|=O_p\left[
 \sqrt{\ell_\mu\max_qV_q^\mu}
 +\ell_\mu\min\left\{\sqrt{\Theta_1}\lambda_\mu,\,
       \sqrt{\Theta_1E_*^\mu/J_m}+w_*^\mu L_\mu\right\}\right].
\end{equation}
\end{lemma}
\begin{proof}
Set $c_{ij}=|w_{iq}|$, let $I_{ij}$ indicate the support of $b_q$, and
note that $\max_i\sum_jc_{ij}\le\lambda_\mu$. Conditional on the times, the
centered field-plus-error sum is sub-Gaussian with variance proxy at most
$$
 F_\mu=C\left\{\sum_\alpha c_\alpha^2 I_\alpha
       +\sum_{\alpha\ne\beta}c_\alpha c_\beta
                   \kappa_{s\left(\alpha\right),s\left(\beta\right)}I_\alpha I_\beta\right\}.
$$
Its expectation is bounded by $CV_q^\mu$: equal identifiers give
$H_q^\mu/J_m$, distinct identifiers at the same site give
$\left(F_q^\mu-H_q^\mu\right)/J_m^2$, and different sites are bounded by
$\left(\Theta_1-1\right)F_q^\mu/J_m^2$ using symmetry and $2xy\leq x^2+y^2$.
This positive polynomial has degree at most two. Removing an indicator
changes it by at most $C\Theta_1\lambda_\mu^2$, so
Lemma~\ref{lem:direct-positive} gives
$\left\|F_\mu\right\|_{r/2}\leq CV_q^\mu+C\Theta_1\lambda_\mu^2r$.
Conditional sub-Gaussian moments now give
$$
 \left\|S_{q,\mathrm{field+error}}^\mu\right\|_r
 \leq C\left\{\sqrt{rV_q^\mu}+\sqrt{\Theta_1}\lambda_\mu r\right\}.
$$
The deterministic residual part is a sum of independent centered bounded
time variables. Its variance is at most $CH_q^\mu/J_m$ and its maximal
coefficient is at most $C\lambda_\mu$. Scalar Bernstein therefore gives
an absorbed bound of the same form. A union bound with $r\asymp\log\left(\mathrm{e}+p\right)$
proves the result. The argument is valid for signed weights after taking
absolute values in the covariance majorant, since the final bounds use
$w_{iq}^2$ and $\max_i|w_{iq}|N_i$.

Apply Lemma~S.2.9 of \citet{DetteHu2026mean} with
$J=J_m$, $\Theta=\Theta_1$, $B_q=b_q$, and the weights $w_{iq}$ used here.
Its quantities $H_q,F_q,V_q$ equal $H_q^\mu,F_q^\mu,V_q^\mu$, and
$\max_q E_q=E_*^\mu$. Boundedness of $b_q$ and its support probability
give both required integral bounds of order $J_m^{-1}$.
The covariance-relative linear bound, joint measurability, independent
observation times, and sub-Gaussian measurement errors are precisely
the conditions of that lemma. Sites with zero weight can be omitted.
It gives the second remainder in \eqref{eq:direct-mean-min}; combining
it with \eqref{eq:direct-mean-score} gives the stated minimum.
This holds for fixed and growing $p_\mu$.
\end{proof}

For each mean fit in \Cref{lem:first-stage-rates}, add its approximation bias to $\kappa_\mu$ times \eqref{eq:direct-mean-min}. Use its normalized weights for the independent-time Gram and require the inverse-scaled perturbation to be $o_p\left(1\right)$; for the pooled mean this is $J_m\left\{\sqrt{\ell_\mu/\left(M_1J_m\right)}+\ell_\mu/M_1\right\}=o\left(1\right)$. Local and spatial fits use the minimum local mass and coordinate loads, respectively. For uniform local fits the same net gives $\ell_\mu=O\left\{\log\left(\mathrm{e}+K_m\right)+\log\left(a_{\mu,n}^{-1}\right)\right\}$; apply the lemma's interpolation and spatial displacement bounds at this mean resolution.

For the mean fit in \Cref{lem:direct-linear}, suppose that
$N_i\ge CJ_m\log(\mathrm{e}+m+p_\mu)$ at each active site.
For a uniform local fit, $p_\mu$ here counts the basis coordinates
and the spatial net used in \Cref{lem:first-stage-rates}.
Set $\zeta_\mu=\left(\mathrm{e}+m+p_\mu\right)^{-4}$, and construct the caps using $J_m$.
The conditional variance proxy of a linear score is at most
$$
 C\left\{\sum_{i,k}\kappa_{ik}|w_{i\nu}|k_i|w_{k\nu}|k_k
           +\sum_iw_{i\nu}^2k_i\right\}
 \le C\left\{\Theta_1F_\nu^\mu/J_m^2+H_\nu^\mu/J_m\right\}
 \le CV_\nu^\mu.
$$
The first inequality includes measurement noise; the second uses the
symmetric covariance-envelope row sum. Conditional linear sub-Gaussianity
then gives the square-root moment term.
For the bounded deterministic part of the mean score, retaining the
first $k_i$ active labels gives resampling-square sum
$C\sum_i\left(k_i+cN_i/J_m\right)w_{i\nu}^2\le CH_\nu^\mu/J_m$.
The same argument applies to its Gram entries. Therefore
$$
 \max_\nu|S_\nu^\mu|
 =O_p\left\{\sqrt{\ell_\mu\max_\nu V_\nu^\mu}+\zeta_\mu\right\}.
$$
The mean Gram perturbation is
$O_p\left\{\sqrt{\ell_\mu\max_\nu H_\nu^\mu/J_m}+\zeta_\mu\right\}$;
its product with the mean inverse scale must be $o\left(1\right)$.
Use the mean weights, inverse scales, approximation biases and spatial interpolation in \Cref{lem:first-stage-rates}. Without the additional count condition one may use \eqref{eq:direct-mean-min}.

\end{document}